\documentclass[11pt,a4paper]{amsart}

\usepackage[T1]{fontenc}
\usepackage[utf8]{inputenc}
\usepackage{lmodern}
\usepackage{microtype}
\usepackage[a4paper,margin=2.5cm]{geometry}
\usepackage{amsmath,amssymb,amsthm}
\usepackage{mathrsfs}
\usepackage{enumitem}
\usepackage{xcolor}
\usepackage{hyperref}

\hypersetup{
  colorlinks=true,
  linkcolor=blue!55!black,
  citecolor=blue!55!black,
  urlcolor=blue!55!black,
  pdftitle={High-contrast homogenization of Riesz fractional-gradient operators: fractional double porosity and soft Bloch bands},
  pdfauthor={Hermann Douanla and Jean Louis Woukeng}
}

\allowdisplaybreaks
\setlist[enumerate]{leftmargin=2.2em,itemsep=0.25em,topsep=0.35em}
\setlist[itemize]{leftmargin=2.0em,itemsep=0.25em,topsep=0.35em}
\numberwithin{equation}{section}

\newtheorem{theorem}{Theorem}[section]
\newtheorem{proposition}[theorem]{Proposition}
\newtheorem{lemma}[theorem]{Lemma}
\newtheorem{corollary}[theorem]{Corollary}
\theoremstyle{definition}
\newtheorem{definition}[theorem]{Definition}
\newtheorem{remark}[theorem]{Remark}
\theoremstyle{plain}
\newtheorem{mainthm}{Theorem}

\newcommand{\R}{\mathbb R}
\newcommand{\Z}{\mathbb Z}
\newcommand{\T}{\mathbb T}
\newcommand{\eps}{\varepsilon}
\newcommand{\weakto}{\rightharpoonup}
\newcommand{\twoweak}{\overset{2}{\rightharpoonup}}
\newcommand{\twostrong}{\overset{2}{\longrightarrow}}
\newcommand{\mean}[1]{\langle #1\rangle_Y}
\newcommand{\supp}{\operatorname{supp}}
\newcommand{\dist}{\operatorname{dist}}
\newcommand{\divs}{\operatorname{div}^{s}}
\newcommand{\Ds}{(-\Delta)^{(1-s)/2}}
\renewcommand{\div}{\operatorname{div}}
\newcommand{\gradtwo}{\boldsymbol{\nabla}^{\,s}_{2}}

\title[Fractional double porosity and Bloch bands]
{High-contrast homogenization of Riesz fractional-gradient operators: fractional double porosity and soft Bloch bands}

\author[H. Douanla]{Hermann Douanla}
\address{Department of Mathematics, Faculty of Science, University of Yaound\'e I, P.O. Box 812, Yaound\'e, Cameroon}
\email{hermann.douanla@facsciences-uy1.cm}

\author[J. L. Woukeng]{Jean Louis Woukeng}
\address{Department of Mathematics and Computer Science, University of Dschang, P.O. Box 67, Dschang, Cameroon}
\email{jeanlouis.woukeng@univ-dschang.org}



\begin{document}

\begin{abstract}
We study the homogenization of periodic divergence-form operators involving the Riesz fractional gradient $\nabla^s$, $0<s<1$, in a double-porosity geometry whose soft inclusions carry the coefficient $\varepsilon^{2s}$. The Riesz potential recovers a local $H^1$ structure on the stiff phase, while the physical state remains nonlocal. On this basis, we prove high-contrast two-scale compactness, identify the space of soft states, and derive the coupled macroscopic--microscopic limit problem together with strong two-scale resolvent convergence. In contrast with classical double porosity, the soft states have zero cell average, so they do not contribute to the weak limit on which the macroscopic stiffness acts; consequently, for constant density and every $s<1$, the cell resonances decouple from the macroscopic field. We describe the spectrum of the limit operator through a fractional Zhikov-type function. We show that the limit of the microscopic spectra also contains soft Bloch bands, generated by the nonlocal tails of the soft states, and that it strictly contains the spectrum of the limit operator for every $s\in(0,1)$ when the density does not couple the scales, for instance when it is constant. Conversely, every other limit point of the microscopic eigenvalues comes from eigenfunctions whose $L^2$-mass vanishes outside boundary layers of every width $h\gg\varepsilon^{1-s}$. Finally, we determine the limits for the contrasts $\varepsilon^\alpha$, $\alpha>0$, $\alpha\ne2s$.

\end{abstract}

\maketitle

\section{Introduction}
\label{sec:introduction}

\subsection{Problem and motivation}
\label{subsec:intro-problem}

Fractional gradients defined through Riesz potentials provide a nonlocal calculus with a divergence structure: the Riesz fractional gradient $\nabla^s$ is invariant under translations and rotations, homogeneous of order $s$, and $-\divs(\nabla^s\cdot)$ is the fractional Laplacian $(-\Delta)^s$ \cite{ComiStefani2019,ShiehSpector2015,Silhavy2020}. The homogenization of the associated divergence-form operators has so far been studied for uniformly elliptic coefficients \cite{BruscaEtAl2026,BuchingerEtAl2026,CaponiCarbottiMaione2025}. In composites with strongly contrasting phases, local models lead instead to the double-porosity limit, in which resonances of the soft inclusions produce frequency-dependent effective behavior and spectral gaps \cite{ArbogastDouglasHornung1990,Zhikov2000}. This paper studies the corresponding high-contrast regime for Riesz fractional-gradient operators.

Let $N\ge2$, let $\Omega\subset\R^N$ be a bounded Lipschitz domain, and set $Y=(0,1)^N$. Choose an open Lipschitz set $Y_0\Subset Y$, set $Y_1:=Y\setminus\overline{Y_0}$, and assume that $Y_1$ is connected. For $0<\eps<1$, define
\[
\mathcal I_\eps:=\{k\in\Z^N:\eps(k+\overline{Y_0})\subset\Omega\},\qquad
\Omega_{0,\eps}:=\bigcup_{k\in\mathcal I_\eps}\eps(k+Y_0),\qquad
\Omega_{1,\eps}:=\Omega\setminus\overline{\Omega_{0,\eps}}.
\]
Only inclusions fully contained in $\Omega$ are retained, so the layer adjacent to $\partial\Omega$ belongs to the stiff phase; the corresponding global stiff set is $\mathcal D_\eps:=\R^N\setminus\overline{\Omega_{0,\eps}}$.

For $0<s<1$, let $\nabla^s$ and $\divs$ denote the Riesz fractional gradient and divergence, normalized by $\nabla^s u=\nabla I_{1-s}u$, where $I_{1-s}$ is the Riesz potential. Let $A_0$ and $A_1$ be bounded, symmetric, uniformly elliptic $Y$-periodic matrix fields (only $A_0|_{Y_0}$ and $A_1|_{Y_1}$ enter the limit problems), let $A_{\rm ext}^\eps$ be bounded, symmetric matrix fields on $\R^N\setminus\Omega$, uniformly elliptic uniformly in $\eps$ and converging weakly-$*$ to $A_{\rm ext}$ (assumption $(\mathrm H_{\rm ext})$), and let $\rho$ be a $Y$-periodic density with $0<\rho_*\le\rho\le\rho^*$. We consider the coefficient
\begin{equation}
A_\eps(x)
=
\begin{cases}
A_1(x/\eps),&x\in\Omega_{1,\eps},\\
\eps^{2s}A_0(x/\eps),&x\in\Omega_{0,\eps},\\
A_{\rm ext}^\eps(x),&x\in\R^N\setminus\Omega.
\end{cases}
\label{eq:intro-coeff}
\end{equation}

Following the fractional-divergence framework of Shieh--Spector \cite{ShiehSpector2015,ShiehSpector2018} and Comi--Stefani \cite{ComiStefani2019,ComiStefani2022}, we work with the whole-space exterior Dirichlet space
\[
H^s_0(\Omega)
:=
\left\{
 u\in H^s(\R^N):
 u=0\ \text{a.e. in }\R^N\setminus\Omega
\right\}.
\]
For $f\in L^2(\Omega)$, with $\rho^\eps(x)=\rho(x/\eps)$ and $A_i^\eps(x)=A_i(x/\eps)$, the microscopic problem reads
\begin{equation}
\left\{
\begin{aligned}
-\divs\bigl(A_\eps\nabla^su_\eps\bigr)+\rho^\eps u_\eps&=f&&\text{in }\Omega,\\
u_\eps&=0&&\text{in }\R^N\setminus\Omega,
\end{aligned}
\right.
\label{eq:intro-strong}
\end{equation}
where $A_\eps$ is the coefficient \eqref{eq:intro-coeff} on the whole of $\R^N$. Although $u_\eps$ vanishes outside $\Omega$, its Riesz fractional gradient does not, so the exterior flux $A_{\rm ext}^\eps\nabla^su_\eps$ contributes to the equation inside $\Omega$, which is understood in $\mathcal D'(\Omega)$. Since $C_c^\infty(\Omega)$ is dense in $H^s_0(\Omega)$ (see Section~\ref{subsec:riesz-setting}), \eqref{eq:intro-strong} is equivalent to the variational formulation
\begin{equation}
u_\eps\in H^s_0(\Omega):\qquad
\mathfrak a_\eps(u_\eps,\varphi)
+
\int_\Omega \rho^\eps u_\eps\varphi\,dx
=
\int_\Omega f\varphi\,dx
\quad
\forall\varphi\in H^s_0(\Omega),
\label{eq:intro-micro}
\end{equation}
where
\begin{equation}
\mathfrak a_\eps(u,\varphi)
=\int_{\Omega_{1,\eps}}A_1^\eps\nabla^s u\cdot\nabla^s\varphi\,dx
+\eps^{2s}\int_{\Omega_{0,\eps}}A_0^\eps\nabla^s u\cdot\nabla^s\varphi\,dx
+\int_{\R^N\setminus\Omega}A_{\rm ext}^\eps\nabla^su\cdot\nabla^s\varphi\,dx.
\label{eq:intro-form}
\end{equation}
The function spaces are complex. In \eqref{eq:intro-micro} and in Sections~\ref{sec:soft-compactness}, \ref{sec:homogenization} and~\ref{sec:other-contrasts} the data are real, so the solutions are real, the conjugation of the test functions is omitted, and the results extend to complex data by linearity; in Sections~\ref{sec:resolvent}--\ref{sec:micro-spectra}, all forms and scalar products are sesquilinear. For every fixed $\eps>0$, the form is coercive on $H^s_0(\Omega)$, with an $\eps$-dependent coercivity constant, and \eqref{eq:intro-micro} has a unique solution.

The contrast $\eps^{2s}$ is suggested by the homogeneity of the Riesz fractional gradient: a unit-amplitude oscillation of period $\eps$ has fractional gradient of order $\eps^{-s}$, so a soft coefficient $\eps^\alpha$ gives energy of order $\eps^{\alpha-2s}$. Proposition~\ref{prop:other-contrasts} shows that $\alpha=2s$ is the balanced exponent at which an $O(1)$ soft state retains an $O(1)$ soft stiffness in the limit. It is the fractional counterpart of the classical double-porosity scaling $\eps^2$.

The main difficulty is that the energy controls $\nabla^su_\eps$ only phasewise, whereas the Riesz gradient is nonlocal, so phasewise control does not yield extensions from the stiff phase that are compatible with $\nabla^s$. Testing the equation with its solution yields only the uniform high-contrast energy bound
\begin{equation}
\|u_\eps\|_{L^2(\Omega)}
+\|\nabla^su_\eps\|_{L^2(\Omega_{1,\eps})}
+\eps^s\|\nabla^su_\eps\|_{L^2(\Omega_{0,\eps})}
+\|\nabla^su_\eps\|_{L^2(\R^N\setminus\Omega)}
\le C,
\label{eq:HC-bound}
\end{equation}
in which the soft phase is controlled only at the weaker scale $\eps^s$. The Riesz potential restores a local structure: $w_\eps=I_{1-s}u_\eps$ satisfies $\nabla w_\eps=\nabla^su_\eps$, so \eqref{eq:HC-bound} is an $H^1$ bound for $w_\eps$ in the stiff phase, and an $\eps^s$-weighted one in the inclusions. A classical extension of $w_\eps$ from the stiff phase gives a part bounded in $H^1(\R^N)$. The remainder vanishes on the stiff phase, so cellwise Poincar\'e inequalities apply to it, and it generates the soft state.

\subsection{Literature review}
\label{subsec:intro-literature}

Two-scale convergence was introduced by Nguetseng \cite{Nguetseng1989} and developed systematically by Allaire \cite{Allaire1992}; it has since become a standard tool in periodic homogenization. Classical double-porosity limits were derived, among others, by Arbogast--Douglas--Hornung \cite{ArbogastDouglasHornung1990} and Zhikov \cite{Zhikov2000}. In Zhikov's local model the soft component itself is localized in the soft phase; here nonlocality prevents localization of the physical state, and only its Riesz potential becomes an $H_0^1(Y_0)$ field. Zhikov also introduced the strong two-scale resolvent viewpoint and the frequency-dependent function now associated with his name; later work developed abstract operator and quasi-periodic refinements \cite{CherednichenkoCooper2016,CherednichenkoErshovaKiselev2020,CherednichenkoKiselevVelcicZubrinic2025,Cooper2018,KamotskiSmyshlyaev2019,Zhikov2005}. High-contrast homogenization has since been extended to deterministic, variational and random settings \cite{ArmstrongKuusi2025,BonhommeDuerinckxGloria2025,CamarEddinePater2013,CherdantsevCherednichenkoVelcic2026,DavoliGavioliPagliari2025,DavoliKruzikPagliari2024}.

The Riesz fractional gradient and divergence were developed by Shieh--Spector \cite{ShiehSpector2015,ShiehSpector2018}, \v{S}ilhav\'y \cite{Silhavy2020} and Comi--Stefani \cite{ComiStefani2019,ComiStefani2022}, with variational theories by Kreisbeck--Sch\"onberger \cite{KreisbeckSchoenberger2022} and Cueto--Kreisbeck--Sch\"onberger \cite{CuetoKreisbeckSchoenberger2023}. In the uniformly elliptic Riesz-divergence setting, Caponi--Carbotti--Maione \cite{CaponiCarbottiMaione2025} established $H$-compactness, Brusca et al.\ \cite{BruscaEtAl2026} showed that $H$-convergence of nonlinear monotone Riesz operators is equivalent to that of their local counterparts, and that the same holds for $\Gamma$-convergence of the energies of conservative operators, while Buchinger et al.\ \cite{BuchingerEtAl2026} recently characterized homogenization through $H$-convergence in $\Omega$ together with weak-$*$ convergence outside it. These results rely on uniform ellipticity. In the high-contrast regime the energy controls $\nabla^su_\eps$ at different scales in the two phases, and the uniformly elliptic theory does not directly provide the required compactness. The compactness--realization theorem of \cite{Douanla2026TwoScaleRiesz} covers Riesz fractional gradients in that uniformly elliptic regime; the present paper treats the balanced high-contrast regime.

Nonlocal homogenization has also been developed through $H$-convergence and related compactness methods for several operator classes \cite{BalilescuGhoshGhosh2019,BellidoEvgrafov2021,FernandezBonderRitortoSalort2017,Waurick2018}, while periodic convolution-type operators have been homogenized by resolvent methods \cite{PiatnitskiZhizhina2017}, also in high-contrast media \cite{PiatnitskiZhizhina2025}. For high-contrast periodic media, the band-gap structure of the spectrum and its large-coupling asymptotics were analyzed in \cite{FigotinKuchment1996,FigotinKuchment1998,Friedlander2002}. In the local periodic model with disconnected soft inclusions the spectra converge in the Hausdorff sense; Zhikov proved this for unit density, with the inclusions meeting the boundary assigned to the stiff phase \cite[Theorem~8.1]{Zhikov2000}. Additional spectrum appears when the soft component is connected \cite{Cooper2018} or when the inclusions are randomly distributed \cite{CherdantsevCherednichenkoVelcic2026}. For nonlocal operators it appears already for disconnected inclusions. Cherdantsev, Piatnitski and Vel\v{c}i\'c \cite{CherdantsevPiatnitskiVelcic2026} showed this for high-contrast convolution operators with integrable kernels, which are bounded on $L^2$: the limit of the microscopic spectra can be strictly larger than the spectrum of the two-scale limit operator, the additional spectrum coming from quasi-periodic quasimodes on the soft component when the kernel has a large enough support. The Riesz kernel is neither integrable nor of bounded support: here the microscopic operators are unbounded, of order $2s$, and the soft states form a fractional space with nonlocal tails (Theorem~\ref{thm:intro-soft}). The additional spectrum consists of the soft Bloch bands of Theorem~\ref{thm:intro-spectral}, produced by a different mechanism: in \cite{CherdantsevPiatnitskiVelcic2026} the inclusions interact through the nonlocal energy, whereas here the energy of the soft states is local in their Riesz potential and independent of the quasi-momentum, and the inclusions interact only through the mass, via these tails. The present problem thus combines local critical double porosity with uniformly elliptic Riesz homogenization; to the best of our knowledge, the balanced scaling $\eps^{2s}$ has not previously been studied for Riesz fractional-gradient divergence-form operators.

\subsection{Main results}
\label{subsec:intro-main}

The principal results are stated below; the assumptions and function spaces are specified in Section~\ref{sec:setting}.

We first identify the fractional soft space. Define
\[
\mathcal V_s
=
\left\{
 v\in H_\#^s(Y):
 \nabla_y^sv=0\ \text{a.e. in }Y_1
\right\},
\qquad
\mathcal V_s^0
=
\mathcal V_s\cap\dot H_\#^s(Y),
\]
where $H_\#^s(Y)$ is the space of $Y$-periodic functions of class $H^s_{\rm loc}(\R^N)$, $\dot H_\#^s(Y)$ is its subspace of functions with zero cell average, and $\nabla_y^s$ is the periodic Riesz fractional gradient (Section~\ref{subsec:periodic-fractional}). Throughout, $H_0^1(Y_0)$ is identified with a subspace of $H_\#^1(Y)$ by extension by zero to $Y\setminus Y_0$ and periodicity, and $(-\Delta_\#)^{(1-s)/2}$ is the periodic fractional Laplacian on $Y$ (Section~\ref{subsec:periodic-fractional}).

\begin{mainthm}[The fractional soft space]
\label{thm:intro-soft}
One has
\begin{equation}
\mathcal V_s
=
\R\oplus\mathcal V_s^0
\label{eq:soft-decomp}
\end{equation}
and
\[
\mathcal V_s^0
=
(-\Delta_\#)^{(1-s)/2}H_0^1(Y_0).
\]
The map $w\mapsto(-\Delta_\#)^{(1-s)/2}w$ is an isomorphism of $H_0^1(Y_0)$ onto $\mathcal V_s^0$, and for $w\in H_0^1(Y_0)$,
\begin{equation}
\nabla_y^s\bigl[(-\Delta_\#)^{(1-s)/2}w\bigr]
=
\nabla_yw;
\label{eq:soft-isometry}
\end{equation}
in particular, this map is isometric from $(H_0^1(Y_0),\|\nabla\cdot\|_{L^2(Y_0)})$ onto $(\mathcal V_s^0,\|\nabla_y^s\cdot\|_{L^2(Y)})$.
\end{mainthm}

The next theorem describes the two-scale limits of sequences satisfying \eqref{eq:HC-bound}. Throughout, $\eps$ ranges over a fixed positive sequence tending to zero, and all convergence statements, including two-scale convergence, refer to this sequence (Section~\ref{subsec:twoscale}). Set $\mathcal W_s = \dot H_\#^s(Y)/\mathcal V_s^0$.

\begin{mainthm}[High-contrast two-scale compactness]
\label{thm:intro-compact}
Suppose that $(u_\eps)_\eps\subset H^s_0(\Omega)$ satisfies the uniform bound \eqref{eq:HC-bound}. Then, up to a subsequence, there exist
\[
u\in H^s_0(\Omega),
\qquad
v\in L^2(\Omega;\mathcal V_s^0),
\qquad
[u_1]\in L^2(\Omega;\mathcal W_s),
\]
such that
\begin{align}
u_\eps&\twoweak u+v,
\notag\\
\chi_{1,\eps}\nabla^su_\eps
&\twoweak
\chi_1(y)\bigl(\nabla_x^su+\nabla_y^su_1\bigr),
\notag\\
\eps^s\chi_{0,\eps}\nabla^su_\eps
&\twoweak
\chi_0(y)\nabla_y^sv.
\label{eq:intro-ts-soft}
\end{align}
Moreover,
\[
\nabla^su_\eps
\weakto
\nabla^su
\quad\text{in }L^2(\R^N\setminus\Omega;\R^N).
\]
Here $u_1$ is any representative of $[u_1]$; the limit $\chi_1(\nabla_x^su+\nabla_y^su_1)$ does not depend on this choice, since $\nabla_y^sz=0$ in $Y_1$ for every $z\in\mathcal V_s^0$. In particular $u_\eps\weakto u$ weakly in $L^2(\Omega)$, since $\int_Yv\,dy=0$.
\end{mainthm}

The two microscopic objects have different roles: $v$ is an additional soft state, whereas $u_1$ is a stiff corrector, defined modulo $\mathcal V_s^0$.

To state the homogenized problem we need the effective tensor of the stiff phase: for $\xi\in\R^N$,
\begin{equation}
A^{\rm hom}\xi\cdot\xi
=
\min_{[W]\in H_\#^1(Y_1)/\R}
\int_{Y_1}
A_1(y)(\xi+\nabla_yW)\cdot(\xi+\nabla_yW)\,dy.
\label{eq:intro-Ahom}
\end{equation}

\begin{mainthm}[Balanced high-contrast homogenization]
\label{thm:intro-hom}
The tensor $A^{\rm hom}$ defined by \eqref{eq:intro-Ahom} is symmetric, positive definite and independent of $s$. Let $u_\eps$ solve \eqref{eq:intro-micro}. Then the whole family satisfies $u_\eps\twoweak u+v$, where $(u,v)\in H^s_0(\Omega)\times L^2(\Omega;\mathcal V_s^0)$ is the unique solution of
\begin{align}
&\int_\Omega A^{\rm hom}\nabla^su\cdot\nabla^s\varphi\,dx
+\int_{\R^N\setminus\Omega}A_{\rm ext}\nabla^su\cdot\nabla^s\varphi\,dx
+\int_{\Omega\times Y_0}A_0\nabla_y^sv\cdot\nabla_y^sz\,dx\,dy
\notag\\
&+\int_{\Omega\times Y}\rho\,(u+v)(\varphi+z)\,dx\,dy
=\int_\Omega f\varphi\,dx
\quad\forall(\varphi,z)\in H^s_0(\Omega)\times L^2(\Omega;\mathcal V_s^0).
\label{eq:homogenized-problem}
\end{align}
\end{mainthm}

A feature specific to $s<1$ is that the soft state has zero cell average, $\int_Yv\,dy=0$, because the soft potentials are of order $\eps^{1-s}$ in $L^2$ while the soft states themselves are of order one. Consequently, for constant density and every $s<1$, the cell resonances decouple from the macroscopic field, in contrast with classical double porosity, so that the formal limit $s\uparrow1$ of the homogenized problem is not the classical double-porosity system (Remark~\ref{rem:noncommuting}). For general densities the scales are coupled exactly when $\int_Y\rho z\,dy\ne0$ for some $z\in\mathcal V_s^0$, a condition that also involves the values of $\rho$ in the stiff phase (Remark~\ref{rem:constant-density}). For the data of \eqref{eq:intro-micro}, the soft state can be eliminated explicitly (Corollary~\ref{cor:macroscopic-data}).

At the operator level, we obtain strong two-scale resolvent convergence in the sense of Zhikov, together with convergence of the energies and weighted fluxes. On the microscopic side, $L^2_{\rho^\eps}(\Omega)$ denotes $L^2(\Omega)$ with the scalar product $(u,\varphi)_{\rho,\eps}=\int_\Omega\rho^\eps u\overline\varphi\,dx$, and $\mathscr A_\eps$ is the nonnegative self-adjoint operator generated by $\mathfrak a_\eps$ in this space.

The limit operator acts on a two-scale state space. Let $L^2_\rho(Y)$ and $L^2_\rho(\Omega\times Y)$ denote $L^2(Y)$ and $L^2(\Omega\times Y)$ with the weight $\rho(y)$, and $(v,z)_\rho=\int_Y\rho v\overline z\,dy$. Set
\[
\mathcal H_s
=
\overline{\mathcal V_s^0}^{\,L_\rho^2(Y)},
\]
and let $\mathbb H_s$ be the closed subspace of $L^2_\rho(\Omega\times Y)$ of the functions $U=u+v$ with $u\in L^2(\Omega)$ and $v\in L^2(\Omega;\mathcal H_s)$. The left-hand side of \eqref{eq:homogenized-problem} without the mass term, extended sesquilinearly, defines the limit energy form $\mathfrak a_s^{\rm lim}$ on $H^s_0(\Omega)\times L^2(\Omega;\mathcal V_s^0)$; it generates a self-adjoint operator $\mathscr A_s^{\rm lim}$ in $\mathbb H_s$ (Section~\ref{subsec:operators}), and $\mathcal P_\rho$ denotes the orthogonal projection of $L^2_\rho(\Omega\times Y)$ onto $\mathbb H_s$.

\begin{mainthm}[Strong two-scale resolvent convergence]
\label{thm:intro-resolvent}
Assume that $(g_\eps)_\eps\subset L^2(\Omega)$ and $g_\eps\twostrong G\in L^2(\Omega\times Y)$, and let $u_\eps=(\mathscr A_\eps+I)^{-1}g_\eps$. Then
\begin{equation}
u_\eps
\twostrong
U
=
(\mathscr A_s^{\rm lim}+I)^{-1}\mathcal P_\rho G.
\label{eq:strong-resolvent-state}
\end{equation}
Write $U=u+v$, and for $\xi\in\R^N$ let $W_\xi\in H_\#^1(Y_1)/\R$ denote the minimizer in \eqref{eq:intro-Ahom}, extended $\mathbb C$-linearly to $\xi\in\mathbb C^N$. Then
\begin{equation}
\mathfrak a_\eps(u_\eps,u_\eps)
\longrightarrow
\mathfrak a_s^{\rm lim}(U,U),
\label{eq:energy-convergence}
\end{equation}
and the weighted fluxes and the exterior gradient converge strongly:
\begin{align}
(A_1^{1/2})^\eps\chi_{1,\eps}\nabla^su_\eps
&\twostrong
A_1^{1/2}(y)\chi_1(y)\bigl(\nabla^su(x)+\nabla_yW_{\nabla^su(x)}(y)\bigr),
\label{eq:stiff-flux-strong}\\
\eps^s(A_0^{1/2})^\eps\chi_{0,\eps}\nabla^su_\eps
&\twostrong
A_0^{1/2}(y)\chi_0(y)\nabla_y^sv,
\label{eq:soft-flux-strong}\\
\nabla^su_\eps
&\longrightarrow
\nabla^su
\quad\text{in }L^2(\R^N\setminus\Omega).
\label{eq:ext-flux-strong}
\end{align}
\end{mainthm}

Theorem~\ref{thm:intro-hom} is the case $g_\eps=f/\rho^\eps$, for which $(\mathcal P_\rho G,\varphi+z)_{L^2_\rho(\Omega\times Y)}=\int_\Omega f\varphi\,dx$; forces in $L^2(\Omega)$ converging weakly to zero can still produce a nonzero limit state (Remark~\ref{rem:weak-loads}). As a consequence of Theorem~\ref{thm:intro-resolvent}, $\Phi(\mathscr A_\eps)g_\eps\twostrong \Phi(\mathscr A_s^{\rm lim})\mathcal P_\rho G$ for every continuous $\Phi$ on $[0,\infty)$ vanishing at infinity, in particular for the heat semigroups (Corollary~\ref{cor:semigroup}).

The spectral result involves three objects: the periodic soft operator and its eigenvalues, the Zhikov-type function $\beta_s$, and the quasi-periodic fiber eigenvalues. The periodic soft operator $\mathcal A_{0,s}^0$ is generated by
\[
\mathfrak a_{0,s}(v,z)
=
\int_{Y_0}A_0(y)\nabla_y^sv\cdot\nabla_y^s\overline z\,dy
\]
in $\mathcal H_s$. Let $(\phi_j)$ be an $L_\rho^2(Y)$-orthonormal basis of $\mathcal H_s$ consisting of real eigenfunctions of $\mathcal A_{0,s}^0$, with corresponding eigenvalues $(\mu_j)$, and set $m_j=\int_Y\rho(y)\phi_j(y)\,dy$. Let $\mathscr A_s^{\rm hom}$ be the macroscopic fractional operator associated with $A^{\rm hom}$ and the exterior term (see \eqref{eq:macro-form}). For $\lambda\notin\sigma(\mathcal A_{0,s}^0)$, the microscopic component can be eliminated, and the remaining spectrum is described by the fractional Zhikov-type function
\begin{equation}
\beta_s(\lambda)
=
\lambda\mean{\rho}
+
\lambda^2
\sum_{j=1}^\infty
\frac{|m_j|^2}{\mu_j-\lambda},
\label{eq:intro-beta}
\end{equation}
where $\mean{\rho}=\int_Y\rho\,dy$.

Finally, the microscopic spectra involve the quasi-periodic soft fibers. For $\theta\in\T^N:=\R^N/2\pi\Z^N$ let $\mathfrak m_\theta$ be the fiber mass form on $H_0^1(Y_0)$ defined in \eqref{eq:fiber-mass}; for $\theta=0$ it is $\mathfrak m_0(h,\zeta)=\bigl((-\Delta_\#)^{(1-s)/2}h,(-\Delta_\#)^{(1-s)/2}\zeta\bigr)_\rho$. Let $\mu_1(\theta)\le\mu_2(\theta)\le\cdots$ be the eigenvalues, repeated with multiplicity, of
\[
\int_{Y_0}A_0\nabla h\cdot\nabla\overline\zeta\,dy=\mu\,\mathfrak m_\theta(h,\zeta)\qquad\text{for all }\zeta\in H_0^1(Y_0),
\]
and set $B_j:=\mu_j(\T^N)$. We define the spectral limit set
\[
\lim_{\eps\to0}\sigma(\mathscr A_\eps)
:=
\bigl\{\lambda\in\R:\ \dist(\lambda,\sigma(\mathscr A_\eps))\to0\ \text{as }\eps\to0\bigr\}.
\]
This is the lower limit of the sets $\sigma(\mathscr A_\eps)$ in the sense of Kuratowski \cite[\S29]{Kuratowski1966}. Its counterpart for subsequences, the upper limit in the sense of Kuratowski, is the set $\Lambda^+$ of all limits of sequences $\lambda_k\in\sigma(\mathscr A_{\eps_k})$, where $(\eps_k)$ is a subsequence of the fixed sequence $\eps$. We denote by $\Sigma_\partial\subset\Lambda^+$ the set of those limits for which the $\lambda_k$ have eigenfunctions $u_k$, normalized in $L^2_{\rho^{\eps_k}}(\Omega)$, such that $\|u_k\|_{L^2(K)}\to0$ for every compact set $K\subset\Omega$.

\begin{mainthm}[Spectral structure]
\label{thm:intro-spectral}
\begin{enumerate}[label=\textup{(\roman*)}]
\item The function $\beta_s$ is strictly increasing on every connected component of $\R\setminus\sigma(\mathcal A_{0,s}^0)$, and
\begin{equation}
\sigma(\mathscr A_s^{\rm lim})
=
\sigma(\mathcal A_{0,s}^0)\cup
\{\lambda\notin\sigma(\mathcal A_{0,s}^0):\beta_s(\lambda)\in\sigma(\mathscr A_s^{\rm hom})\}.
\label{eq:limit-spectrum-characterization}
\end{equation}
An eigenvalue $\mu$ of $\mathcal A_{0,s}^0$ is an eigenvalue of $\mathscr A_s^{\rm lim}$ if and only if it has an eigenfunction $\psi$ with $\int_Y\rho\psi\,dy=0$, and its multiplicity is then infinite. If $\mu$ has an eigenfunction with $\int_Y\rho\psi\,dy\ne0$, it is an accumulation point of eigenvalues of $\mathscr A_s^{\rm lim}$ lying outside $\sigma(\mathcal A_{0,s}^0)$ (Lemma~\ref{lem:dark-modes}).
\item $\sigma(\mathscr A_s^{\rm lim})\subset\lim_{\eps\to0}\sigma(\mathscr A_\eps)$.
\item Each $\mu_j$ is continuous on $\T^N$, the sequence $(\mu_j(0))_j$ consists of the eigenvalues of $\mathcal A_{0,s}^0$ repeated with multiplicity, each $B_j$ is a compact interval, and
\[
\bigcup_{j\ge1}B_j\subset\lim_{\eps\to0}\sigma(\mathscr A_\eps).
\]
If some $\mu_j$ is not constant, then $\lim_{\eps\to0}\sigma(\mathscr A_\eps)$ contains a nondegenerate interval, whereas $\sigma(\mathscr A_s^{\rm lim})$ is countable; in particular the inclusion in \textup{(ii)} is strict. Moreover, if $m_j=0$ for every $j$, for instance if $\rho$ is constant, some band $B_j$ is nondegenerate, that is, not reduced to a point, for every $s\in(0,1)$ (Proposition~\ref{prop:band-all-s}); under the assumptions of Proposition~\ref{prop:nondegenerate-band}\textup{(c)} the first band $B_1$ is nondegenerate for every $s$ sufficiently close to $1$.
\item The set $\bigcup_{j\ge1}B_j$ is closed, and
\[
\lim_{\eps\to0}\sigma(\mathscr A_\eps)\subset\Lambda^+\subset\sigma(\mathscr A_s^{\rm lim})\cup\bigcup_{j\ge1}B_j\cup\Sigma_\partial .
\]
Thus every point of $\Lambda^+$ outside $\sigma(\mathscr A_s^{\rm lim})\cup\bigcup_jB_j$ is a limit of eigenvalues whose eigenfunctions concentrate at $\partial\Omega$, for every choice of normalized eigenfunctions.
\item Let $\lambda\in\Lambda^+$ lie outside $\sigma(\mathscr A_s^{\rm lim})\cup\bigcup_jB_j$, let $\lambda_k\in\sigma(\mathscr A_{\eps_k})$ with $\lambda_k\to\lambda$, and let $u_k$ be eigenfunctions for $\lambda_k$, normalized in $L^2_{\rho^{\eps_k}}(\Omega)$. If $h_k>0$ and $h_k\eps_k^{-(1-s)}\to\infty$, then
\[
\|u_k\|_{L^2(\{x\in\Omega:\,\dist(x,\partial\Omega)\ge h_k\})}\to0 .
\]
Thus the eigenfunctions in \textup{(iv)} concentrate in boundary layers of width $h_k$, for every choice of $h_k\gg\eps_k^{1-s}$.
\end{enumerate}
\end{mainthm}

The limit operator has pure point spectrum, its essential spectrum is $\sigma(\mathcal A_{0,s}^0)$, and each bounded gap of $\sigma(\mathcal A_{0,s}^0)$ whose endpoints have eigenfunctions $\psi$ with $\int_Y\rho\psi\,dy\ne0$ contains a lacuna on which $\beta_s\le0$ (Proposition~\ref{prop:limit-spectrum-structure}). As explained in Section~\ref{subsec:intro-literature}, the bands arise solely from the quasi-momentum dependence of the fiber mass forms, through the nonlocal tails of the soft states; in the local model no such bands occur (Remark~\ref{rem:fibers}), and the bands need not shrink as $s\uparrow1$ (Remark~\ref{rem:fiber-noncommuting}). For fixed $j$ and $\theta\in\T^N\setminus\{0\}$, the quasimodes of Section~\ref{subsec:bloch} give $\dist(\mu_j(\theta),\sigma(\mathscr A_\eps))\le C_\theta(\eps^s+\eps^{1-s})$, with a constant depending on $\theta$. Part~(iv) is the counterpart of the upper bound of Cherdantsev, Piatnitski and Vel\v{c}i\'c for convolution operators in bounded domains \cite[Theorem~2.12]{CherdantsevPiatnitskiVelcic2026}; since the soft states have exterior tails, their soft operator on the domain is replaced here by the whole-space soft operator together with a concentration statement.

After the preliminaries of Section~\ref{sec:setting}, Sections~\ref{sec:soft-compactness}--\ref{sec:resolvent} prove Theorems~\ref{thm:intro-soft}--\ref{thm:intro-resolvent}. Sections~\ref{sec:spectral} and~\ref{sec:micro-spectra} prove Theorem~\ref{thm:intro-spectral}: part (i) in Section~\ref{sec:spectral}, which also compares the limit with the local model, parts (ii) and (iii) in Sections~\ref{subsec:spectral-inclusion}--\ref{subsec:band-all-s}, and parts (iv) and (v) in Section~\ref{subsec:upper-bound}. Section~\ref{sec:other-contrasts} treats the off-critical contrasts $\eps^\alpha$, $\alpha\ne2s$ (Proposition~\ref{prop:other-contrasts}), and Section~\ref{sec:conclusion} discusses the spectral limit set and the main open questions.

\section{Functional setting and preliminary tools}
\label{sec:setting}

This section collects the assumptions and the tools used throughout: the Riesz setting, periodic spaces, two-scale convergence, oscillating multipliers and extension operators. Throughout, $\|\cdot\|_2$ denotes the norm of $L^2(\R^N)$, and $\|\cdot\|_{L^2}$ without indication of the domain also refers to $\R^N$.

\subsection{Assumptions and geometry}
\label{subsec:assumptions}

\medskip
\noindent
\textbf{$(\mathrm H_\Omega)$: macroscopic domain.}
The set $\Omega\subset\R^N$, $N\ge2$, is a bounded Lipschitz domain. The restriction $N\ge2$ is needed for $(\mathrm H_Y)$, which cannot hold for $N=1$ because the stiff set would then be disconnected; it also guarantees $N>2(1-s)$ and $N>2s$ for every $s\in(0,1)$, the conditions used in the global $L^2$ estimate for the Riesz potential (Lemma~\ref{lem:potential-L2}) and in the proof of Theorem~\ref{thm:intro-spectral}(iii), respectively.

\medskip
\noindent
\textbf{$(\mathrm H_Y)$: periodic geometry.}
The set $Y_0$ is a nonempty open subset of $Y=(0,1)^N$ with Lipschitz boundary and $\overline{Y_0}\subset Y$. The stiff cell $Y_1=Y\setminus\overline{Y_0}$ is connected. The inclusion $Y_0$ need not be connected. The connectedness of $Y_1$ excludes components of $Y_0$ that enclose a part of $Y_1$, such as a soft annulus around a stiff core. Since $\overline{Y_0}\subset Y$ and $N\ge2$, $Y_1$ contains a connected neighborhood of $\partial Y$ in $Y$, so the periodic extension $Y_1^\#$ of $Y_1$ is connected as well. The soft inclusions $\Omega_{0,\eps}$ are defined by the interior-inclusion convention introduced in Section~\ref{subsec:intro-problem}; hence no soft inclusion meets $\partial\Omega$.

\medskip
\noindent
\textbf{$(\mathrm H_A)$: phase coefficients.}
The matrices
\[
A_i\in L_\#^\infty(Y;\R_{\rm sym}^{N\times N}),\qquad i=0,1,
\]
are bounded and symmetric. There exist constants $0<\kappa_i\le K_i<\infty$ such that
\[
\kappa_0|\xi|^2
\le
A_0(y)\xi\cdot\xi
\le
K_0|\xi|^2
\quad\text{for a.e. }y\in Y_0\text{ and all }\xi\in\R^N,
\]
and
\[
\kappa_1|\xi|^2
\le
A_1(y)\xi\cdot\xi
\le
K_1|\xi|^2
\quad\text{for a.e. }y\in Y\text{ and all }\xi\in\R^N.
\]
The global ellipticity of $A_1$ is an extension convention: because incomplete boundary cells are retained in the stiff phase, $A_1(x/\eps)$ is sampled there also at points whose periodic coordinate lies in $Y_0$. Only $A_1|_{Y_1}$ enters the bulk cell problems, so any bounded uniformly elliptic periodic extension from $Y_1$ to $Y$ may be used. The limit problems of Theorems~\ref{thm:intro-hom} and~\ref{thm:intro-resolvent}, and hence $\mathscr A_s^{\rm lim}$, do not depend on this choice: the affected terms are integrals over the boundary layer of Lemma~\ref{lem:boundary-cells}, in which the energy-bounded gradients $\nabla^su_\eps$ are paired with strongly two-scale convergent, hence equi-integrable (Section~\ref{subsec:twoscale}), test fields, so that they vanish as $\eps\to0$. The energy argument in the proof of Theorem~\ref{thm:intro-resolvent} only uses lower bounds by nonnegative terms. The symbol $A_0^{1/2}$ denotes the positive square root of $A_0|_{Y_0}$, extended by zero to $Y\setminus Y_0$, whereas $A_1^{1/2}$ is the usual positive square root on $Y$. Symmetry is imposed to keep a single self-adjoint framework for the resolvent and spectral sections. Theorem~\ref{thm:intro-hom} uses it only through the minimum formula \eqref{eq:intro-Ahom}; for nonsymmetric coefficients its proof applies, by the Lax--Milgram lemma, with $A^{\rm hom}$ defined by the cell problem of Section~\ref{subsec:effective-tensor}.

\medskip
\noindent
\textbf{$(\mathrm H_{\rm ext})$: exterior coefficient.}
The matrices $A_{\rm ext}^\eps\in L^\infty(\R^N\setminus\Omega;\R_{\rm sym}^{N\times N})$ satisfy
\[
\kappa_{\rm ext}|\xi|^2
\le
A_{\rm ext}^\eps(x)\xi\cdot\xi
\le
K_{\rm ext}|\xi|^2
\]
for a.e. $x\in\R^N\setminus\Omega$, all $\xi\in\R^N$ and all $\eps$, and $A_{\rm ext}^\eps\to A_{\rm ext}$ weakly-$*$ in $L^\infty(\R^N\setminus\Omega)$; then $A_{\rm ext}$ is symmetric and satisfies the same bounds. Examples are a fixed field $A_{\rm ext}^\eps=A_{\rm ext}$ and $A_{\rm ext}^\eps(x)=B(x/\eps)$ with $B\in L^\infty_\#(Y;\R_{\rm sym}^{N\times N})$ uniformly elliptic, for which $A_{\rm ext}=\int_YB\,dy$. If $B=A_1$ on $Y_1$, the stiff matrix is continued outside $\Omega$; the limit coefficient is then $A^{\rm hom}$ in $\Omega$ but the arithmetic mean $\int_YB\,dy$ outside $\Omega$, which also involves the values of $B$ on $Y_0$, because the state vanishes there and no corrector forms.

\medskip
\noindent
\textbf{$(\mathrm H_\rho)$: density.}
The function $\rho\in L_\#^\infty(Y)$ satisfies
\begin{equation}
0<\rho_*
\le
\rho(y)
\le
\rho^*<\infty
\quad\text{a.e. in }Y.
\label{eq:density-bounds}
\end{equation}

For later use, $\chi_i$ denotes the characteristic function of $Y_i$, periodically extended, and $\chi_{i,\eps}$ denotes the characteristic function of $\Omega_{i,\eps}$ inside $\Omega$.

\begin{lemma}\label{lem:boundary-cells}
There is a set $B_\eps\subset\{x\in\Omega:\operatorname{dist}(x,\partial\Omega)\le C\eps\}$ such that $\chi_{i,\eps}=\chi_i(x/\eps)$ on $\Omega\setminus B_\eps$ and $|B_\eps|\le C\eps$. Hence $\chi_{i,\eps}-\chi_i(x/\eps)\to0$ strongly in $L^p(\Omega)$ for every $p<\infty$.
\end{lemma}

\begin{proof}
The mismatch is contained in the union of cells intersecting $\partial\Omega$, hence in a $C\eps$-tubular neighborhood of $\partial\Omega$; the stated estimate follows from the bound $|\{x\in\Omega:\operatorname{dist}(x,\partial\Omega)\le r\}|\le Cr$, which holds for bounded Lipschitz domains by covering $\partial\Omega$ with finitely many Lipschitz graphs.
\end{proof}

\subsection{Riesz fractional gradient and the exterior Dirichlet space}
\label{subsec:riesz-setting}

For $u\in\mathcal S(\R^N)$ we use the Fourier transform
\[
\widehat u(\xi)=\int_{\R^N}u(x)e^{-ix\cdot\xi}\,dx,
\]
extended by duality to $\mathcal S'(\R^N)$. With this normalization, Plancherel's theorem reads
\[
\|u\|_{L^2}^2=(2\pi)^{-N}\|\widehat u\|_{L^2}^2,
\qquad u\in L^2(\R^N).
\]
For $u\in\mathcal S(\R^N)$ and $\tau>-N/2$, the Riesz fractional gradient and the fractional Laplacian are the Fourier multipliers
\[
\widehat{\nabla^su}(\xi)=i\xi|\xi|^{s-1}\widehat u(\xi),
\qquad
\widehat{(-\Delta)^\tau u}(\xi)=|\xi|^{2\tau}\widehat u(\xi),
\]
and $\divs$ is defined by duality. The Riesz potential $I_{1-s}=(-\Delta)^{-(1-s)/2}$ has symbol $|\xi|^{s-1}$; for $u\in\mathcal S(\R^N)$ it is given by
\[
I_{1-s}u(x)=\gamma_{N,s}\int_{\R^N}\frac{u(y)}{|x-y|^{N-1+s}}\,dy,
\qquad
\gamma_{N,s}=\frac{\Gamma\bigl(\frac{N-1+s}{2}\bigr)}{2^{1-s}\pi^{N/2}\,\Gamma\bigl(\frac{1-s}{2}\bigr)}.
\]
Since $N\ge2>2(1-s)$, the function $|\xi|^{s-1}$ is square integrable near the origin, so $I_{1-s}u$ is a tempered distribution for every $u\in L^2(\R^N)$. The multipliers give
\[
\nabla^su=\nabla I_{1-s}u,
\qquad
-\divs(\nabla^su)=(-\Delta)^su .
\]
These identities extend by density to $u\in H^s(\R^N)$, and $\divs$ maps $L^2(\R^N;\R^N)$ into $H^{-s}(\R^N)$; see \cite{CaponiCarbottiMaione2025,ComiStefani2019,ShiehSpector2015}.

For every open set $O\subset\R^N$ we denote by
\begin{equation}
H^s_0(O)
:=
\left\{
 u\in H^s(\R^N):
 u=0\ \text{a.e. in }\R^N\setminus O
\right\}
\label{eq:H0-def}
\end{equation}
the whole-space exterior Dirichlet space. It is a closed subspace of $H^s(\R^N)$. When $O$ is a bounded Lipschitz domain, $|\partial O|=0$, so $H^s_0(O)$ is the space of $u\in H^s(\R^N)$ supported in $\overline O$, which coincides with the closure of $C_c^\infty(O)$ in $H^s(\R^N)$ for every $0<s<1$ \cite[Theorem~3.29]{McLean2000}. Working with this whole-space space avoids the borderline distinction at $s=1/2$ that arises for the closure of $C_c^\infty(O)$ in $H^s(O)$. The Bessel-potential norm $\|u\|_{H^s(\R^N)}^2=(2\pi)^{-N}\int_{\R^N}(1+|\xi|^2)^s|\widehat u(\xi)|^2\,d\xi$ satisfies
\begin{equation}
\|u\|_{H^s(\R^N)}^2
\simeq
\|u\|_{L^2(\R^N)}^2
+
\|\nabla^su\|_{L^2(\R^N)}^2,
\label{eq:Hs-riesz-norm}
\end{equation}
where $a\simeq b$ means $c^{-1}b\le a\le cb$ for a constant $c\ge1$ depending only on $s$; this follows from Plancherel's theorem, since $|\widehat{\nabla^su}(\xi)|=|\xi|^s|\widehat u(\xi)|$ and $(1+t)^s\le1+t^s\le2^{1-s}(1+t)^s$ for $t\ge0$.

We shall repeatedly use the inverse potential relation.

\begin{proposition}
\label{prop:potential-representation}
Let $w\in H^1(\R^N)$ and set $u=(-\Delta)^{(1-s)/2}w$. Then $u\in H^s(\R^N)$, $\nabla^su=\nabla w$ a.e. in $\R^N$, and $\|u\|_{L^2} \le \|w\|_{L^2}^{s} \|\nabla w\|_{L^2}^{1-s}$.\end{proposition}

\begin{proof}
The identity follows directly from the Fourier multipliers. For the estimate, Plancherel's theorem and H\"older's inequality with exponents $1/s$ and $1/(1-s)$ give
\begin{align*}
\|u\|_2^2&=(2\pi)^{-N}\int_{\R^N}|\xi|^{2(1-s)}|\widehat w|^2\,d\xi\\
&\le\Bigl((2\pi)^{-N}\int_{\R^N}|\widehat w|^2\,d\xi\Bigr)^{s}\Bigl((2\pi)^{-N}\int_{\R^N}|\xi|^2|\widehat w|^2\,d\xi\Bigr)^{1-s}
=\|w\|_2^{2s}\|\nabla w\|_2^{2(1-s)}.
\end{align*}
\end{proof}

The next estimate provides the global $L^2$ control needed for functions supported in a fixed bounded set.

\begin{lemma}
\label{lem:potential-L2}
Assume $0<s<1$ and $N>2(1-s)$. If $u\in L^2(\R^N)$ is supported in $\overline\Omega$, then
\[
\|I_{1-s}u\|_{L^2(\R^N)}
\le
C_{\Omega,N,s}\|u\|_{L^2(\Omega)}.
\]
\end{lemma}

\begin{proof}
By Plancherel, $\|I_{1-s}u\|_2^2=(2\pi)^{-N}\int_{\R^N}|\xi|^{-2(1-s)}|\widehat u(\xi)|^2\,d\xi$. The multiplier is bounded by one for $|\xi|\ge1$, while for $|\xi|<1$ one has $|\widehat u(\xi)|\le\|u\|_{L^1(\Omega)}\le|\Omega|^{1/2}\|u\|_2$; the low-frequency integral is then finite precisely because $N>2(1-s)$.
\end{proof}

\subsection{Periodic fractional spaces}
\label{subsec:periodic-fractional}

Periodic objects are defined through Fourier series. For a periodic function
\[
v(y)=\sum_{k\in\Z^N}\widehat v(k)e^{2\pi i k\cdot y},
\]
we define
\[
\widehat{\nabla_y^sv}(k)
=
i(2\pi k)|2\pi k|^{s-1}\widehat v(k),
\qquad k\ne0,
\]
and set the zero mode equal to zero. We write $H_\#^s(Y)$ for the periodic fractional Sobolev space, normed by
\[
\|v\|_{H_\#^s(Y)}^2=\sum_{k\in\Z^N}(1+|2\pi k|^2)^s|\widehat v(k)|^2,
\]
and
\[
\dot H_\#^s(Y)
=
\left\{
 v\in H_\#^s(Y):
 \int_Yv\,dy=0
\right\},
\]
and $\dot H_\#^1(Y)$ is defined in the same way from $H_\#^1(Y)$. We also set $H_\#^1(Y_1):=\{W|_{Y_1}:W\in H_\#^1(Y)\}$, with the quotient $H_\#^1(Y_1)/\R$ endowed with the gradient norm.

For $\tau>0$, $(-\Delta_\#)^\tau$ denotes the periodic multiplier $\widehat v(k)\mapsto|2\pi k|^{2\tau}\widehat v(k)$; it annihilates constants. On zero-mean functions the periodic Riesz potential is $I_{1-s,\#}=(-\Delta_\#)^{-(1-s)/2}$, and for $v\in H^s_\#(Y)$ we write $I_{1-s,\#}v$ for $I_{1-s,\#}(v-\int_Yv\,dy)$. Hence
\begin{equation}
\nabla_y^sv
=
\nabla_y I_{1-s,\#}v.
\label{eq:periodic-potential-grad}
\end{equation}
Conversely, if $W\in H_\#^1(Y)$ and $v=(-\Delta_\#)^{(1-s)/2}W$, then
\begin{equation}
\nabla_y^sv=\nabla_yW.
\label{eq:periodic-inverse}
\end{equation}
Since
\[
\|\nabla_yI_{1-s,\#}v\|_{L^2(Y)}^2=\sum_{k\ne0}|2\pi k|^{2s}|\widehat v(k)|^2=\|\nabla_y^sv\|_{L^2(Y)}^2,
\]
$I_{1-s,\#}$ is an isomorphism of $\dot H_\#^s(Y)$ onto $\dot H_\#^1(Y)$, isometric for the seminorms $\|\nabla_y^s\cdot\|_{L^2(Y)}$ and $\|\nabla_y\cdot\|_{L^2(Y)}$, with inverse $(-\Delta_\#)^{(1-s)/2}$; this periodic isometry is also stated in \cite[Theorem~3.3]{Douanla2026TwoScaleRiesz}. Moreover $(2\pi)^{2s}\|v\|_{L^2(Y)}^2\le\|\nabla_y^sv\|_{L^2(Y)}^2$ for $v\in\dot H_\#^s(Y)$ (periodic fractional Poincar\'e inequality), so that $\|\nabla_y^s\cdot\|_{L^2(Y)}$ is an equivalent norm on $\dot H_\#^s(Y)$. The embedding $H_\#^s(Y)\hookrightarrow L^2(Y)$ is compact, since $(1+|2\pi k|^2)^{-s}\to0$ as $|k|\to\infty$.

\subsection{Two-scale convergence}
\label{subsec:twoscale}

We recall the notions and facts of two-scale convergence used below \cite{Allaire1992,Nguetseng1989}. As in the introduction, $\eps$ ranges over a fixed sequence of positive numbers tending to zero, all limits $\eps\to0$ are taken along this sequence, and sequences indexed by $\eps$ are written $(z_\eps)_\eps$; a convergence is said to hold for the whole family when no further subsequence is extracted. For a function $\psi(x,y)$ that is $Y$-periodic in $y$ we write $\psi^\eps(x)=\psi(x,x/\eps)$ and call $\psi^\eps$ the oscillating function associated with $\psi$; for $b=b(y)$ this is $b^\eps=b(\cdot/\eps)$.

\begin{definition}
\label{def:twoscale}
Let $(z_\eps)_\eps\subset L^2(\Omega)$ and $z_0\in L^2(\Omega\times Y)$. The sequence $(z_\eps)_\eps$ converges weakly two-scale to $z_0$, written $z_\eps\twoweak z_0$, if
\[
\lim_{\eps\to0}\int_\Omega z_\eps(x)\,\psi\Bigl(x,\frac x\eps\Bigr)\,dx=\int_{\Omega\times Y}z_0(x,y)\,\psi(x,y)\,dx\,dy
\]
for every $\psi\in L^2(\Omega;C_\#(Y))$.
It converges strongly two-scale, written $z_\eps\twostrong z_0$, if in addition $\|z_\eps\|_{L^2(\Omega)}\to\|z_0\|_{L^2(\Omega\times Y)}$.
\end{definition}

By the uniform boundedness principle, a weakly two-scale convergent sequence is bounded in $L^2(\Omega)$. Conversely, for a bounded sequence it suffices to test with $\psi\in C_c^\infty(\Omega;C_\#^\infty(Y))$, by density. Vector-valued sequences are treated componentwise, and for a sequence defined on a larger set, such as $\R^N$, the two notions refer to its restriction to $\Omega$. We shall use the following standard facts.

\begin{proposition}
\label{prop:twoscale}
The following properties hold.
\begin{enumerate}[label=\textup{(\roman*)}]
\item Every bounded sequence $(z_\eps)_\eps\subset L^2(\Omega)$ has a subsequence that converges weakly two-scale.
\item If $z_\eps\twoweak z_0$, then $(z_\eps)_\eps$ converges weakly in $L^2(\Omega)$ to $\int_Yz_0(\cdot,y)\,dy$, and $\|z_0\|_{L^2(\Omega\times Y)}\le\liminf_{\eps\to0}\|z_\eps\|_{L^2(\Omega)}$.
\item If $\psi\in L^2(\Omega;C_\#(Y))$, then $\psi^\eps\twostrong\psi$; if $b\in L^\infty_\#(Y)$, then $b(\cdot/\eps)\twostrong b$.
\item If $z_\eps\twoweak z_0$ and $w_\eps\twostrong w_0$, then
\[
\int_\Omega z_\eps w_\eps\,dx
\longrightarrow
\int_{\Omega\times Y}z_0w_0\,dx\,dy,
\]
and, more generally, the same conclusion holds after multiplication by any fixed $\varphi\in C_c^\infty(\Omega)$. If $b\in L^\infty_\#(Y)$, then $b(\cdot/\eps)z_\eps\twoweak bz_0$, and $b(\cdot/\eps)z_\eps\twostrong bz_0$ when $z_\eps\twostrong z_0$.
\item Every $z_0\in L^2(\Omega\times Y)$ is the strong two-scale limit of some sequence $(z_\eps)_\eps\subset L^2(\Omega)$, and sums of strongly two-scale convergent sequences converge strongly two-scale.
\item If $(w_\eps)_\eps$ is bounded in $H^1(\Omega)$, then there exist $w\in H^1(\Omega)$ and $w_1\in L^2(\Omega;\dot H^1_\#(Y))$ such that, along a subsequence, $w_\eps\weakto w$ in $H^1(\Omega)$ and $\nabla w_\eps\twoweak\nabla w+\nabla_yw_1$.
\end{enumerate}
\end{proposition}

Statements (i), (ii), (v) and (vi), the first part of (iii) and the product rule in (iv) are classical \cite{Allaire1992,Nguetseng1989}. Precise statements in the present form are in \cite[Theorems~2, 4, 10, 14 and 17--20]{LukkassenNguetsengWall2002}. Without test function, the product rule is the characterization of strong two-scale convergence in \cite[Section~2]{Zhikov2000}; the version with a test function and the second part of (v) follow by approximating $w_0$ in $L^2(\Omega;C_\#(Y))$. The assertions involving $b\in L^\infty_\#(Y)$ reduce to them as follows. If $\beta\in L^\infty_\#(Y)$ and $\Phi\in L^1(\Omega;C_\#(Y))$, then
\begin{equation}
\int_\Omega\beta^\eps\Phi^\eps\,dx\longrightarrow\int_{\Omega\times Y}\beta\,\Phi\,dx\,dy .
\label{eq:Linfty-mean-value}
\end{equation}
Indeed, for a finite sum $\Phi=\sum_i\varphi_i(x)c_i(y)$ with $\varphi_i\in L^1(\Omega)$ and $c_i\in C_\#(Y)$, this follows from the weak convergence $\varphi_i(x)(\beta c_i)(x/\eps)\rightharpoonup\varphi_i\int_Y\beta c_i\,dy$ in $L^1(\Omega)$ \cite[Theorem~5]{LukkassenNguetsengWall2002} (with $p=s=1$ and $t=\infty$ there); such sums are dense in $L^1(\Omega;C_\#(Y))$, and both sides of \eqref{eq:Linfty-mean-value} are bounded by $\|\beta\|_{L^\infty}\|\Phi\|_{L^1(\Omega;C_\#(Y))}$. Applying \eqref{eq:Linfty-mean-value} with $(\beta,\Phi)=(b,\psi\varphi)$ and $(b^2,\psi^2)$, where $\psi\in L^2(\Omega;C_\#(Y))$ and $\varphi\in L^2(\Omega;C_\#(Y))$, gives $b^\eps\psi^\eps\twostrong b\psi$, and in particular the second part of (iii). Then $\int_\Omega b^\eps z_\eps\psi^\eps\,dx\to\int_{\Omega\times Y}bz_0\psi\,dx\,dy$ by the product rule, that is, $b^\eps z_\eps\twoweak bz_0$. If moreover $z_\eps\twostrong z_0$, the same argument with $b^2$ gives $\|b^\eps z_\eps\|_{L^2(\Omega)}^2=\int_\Omega z_\eps\,(b^2)^\eps z_\eps\,dx\to\|bz_0\|_{L^2(\Omega\times Y)}^2$.

We refer to (iv) as the weak--strong product rule. It applies in particular to the oscillating functions associated with $\rho$, $\rho^{-1}$, their square roots, the square roots $A_1^{1/2}$ and $A_0^{1/2}$ defined in $(\mathrm H_A)$, and the phase indicators $\chi_0,\chi_1$. Strongly two-scale convergent sequences are equi-integrable: if $w_\eps\twostrong w_0$ and $E_\eps\subset\Omega$ are measurable sets with $|E_\eps|\to0$, then $\|w_\eps\|_{L^2(E_\eps)}\to0$. Indeed, given $\delta>0$, choose $\psi\in L^2(\Omega;C_\#(Y))$ with $\|w_0-\psi\|_{L^2(\Omega\times Y)}\le\delta$; expanding the square and using (iii) and the definition of strong two-scale convergence gives $\limsup_{\eps\to0}\|w_\eps-\psi^\eps\|_{L^2(\Omega)}\le\delta$. Since $\|w_\eps\|_{L^2(E_\eps)}\le\|w_\eps-\psi^\eps\|_{L^2(\Omega)}+\|\sup_{y}|\psi(\cdot,y)|\,\|_{L^2(E_\eps)}$ and the last term tends to zero by absolute continuity of the integral, $\limsup_{\eps\to0}\|w_\eps\|_{L^2(E_\eps)}\le\delta$ for every $\delta>0$. Consequently, with $B_\eps$ as in Lemma~\ref{lem:boundary-cells}, if $z_\eps\twoweak z_0$ then $|\int_\Omega(\chi_{i,\eps}-\chi_i(x/\eps))z_\eps\psi^\eps\,dx|\le\|z_\eps\|_{L^2(\Omega)}\|\sup_y|\psi(\cdot,y)|\,\|_{L^2(B_\eps)}\to0$, and if $z_\eps\twostrong z_0$ then $\bigl|\|\chi_{i,\eps}z_\eps\|^2_{L^2(\Omega)}-\|\chi_i(\cdot/\eps)z_\eps\|^2_{L^2(\Omega)}\bigr|\le\|z_\eps\|^2_{L^2(B_\eps)}\to0$. Hence all conclusions of (iii) and (iv) hold with $\chi_i(\cdot/\eps)$ replaced by the actual phase indicators $\chi_{i,\eps}$. Since $\rho$ is bounded above and below, the weighted and unweighted $L^2$ norms are equivalent. In the complex setting of Sections~\ref{sec:resolvent}--\ref{sec:micro-spectra}, the pairings in Definition~\ref{def:twoscale} and Proposition~\ref{prop:twoscale} are taken with $\overline{\psi^\eps}$ and $\overline{w_\eps}$.

\subsection{Oscillating fractional multipliers}
\label{subsec:oscillating-multipliers}

The nonlocality of $\nabla^s$ prevents one from differentiating oscillating test functions by the ordinary chain rule. The following Fourier-multiplier estimate replaces that rule and will be used both in the compactness identification and in the recovery construction.

\begin{lemma}
\label{lem:oscillating-gradient}
Let
\[
q\in C_c^\infty(\R^N;C_\#^\infty(Y))
\]
satisfy $\int_Yq(x,y)\,dy=0$ for every $x$. With the notation of Section~\ref{subsec:twoscale}, $q^\eps(x)=q(x,x/\eps)$. Then
\begin{equation}
\nabla^s q^\eps
=
\eps^{-s}(\nabla_y^sq)^\eps
+
R_\eps[q],
\label{eq:osc-expansion}
\end{equation}
with
\begin{equation}
\|R_\eps[q]\|_{L^2(\R^N)}
\le
C_q\eps^{1-s}.
\label{eq:osc-remainder}
\end{equation}
\end{lemma}

\begin{proof}
Write
\[
q(x,y)
=
\sum_{k\in\Z^N\setminus\{0\}}q_k(x)e^{i\kappa_k\cdot y},
\qquad \kappa_k=2\pi k.
\]
For one mode, after removing the modulation $e^{i\kappa_k\cdot x/\eps}$, the Fourier multiplier of the remainder is
\[
r_{\eps,\kappa}(\xi)
=
\eps^{-s}
\left[
 \mathcal M_s(\kappa+\eps\xi)-\mathcal M_s(\kappa)
\right],
\]
where $\mathcal M_s(\eta)=i\eta|\eta|^{s-1}$.
We claim
\begin{equation}
|r_{\eps,\kappa}(\xi)|
\le
C_s\eps^{1-s}|\xi|
\label{eq:multiplier-bound}
\end{equation}
uniformly for $\kappa=2\pi k\ne0$.

If $|\eps\xi|\le|\kappa|/2$, the line segment between $\kappa$ and $\kappa+\eps\xi$ remains away from the origin and $|D\mathcal M_s(\eta)|\le C_s|\eta|^{s-1}$.
The mean-value theorem and $|\kappa|\ge2\pi$ give \eqref{eq:multiplier-bound}. If $|\eps\xi|>|\kappa|/2$, then $|\kappa|<2\eps|\xi|$ and $|\kappa+\eps\xi|\le3\eps|\xi|$. Hence $|r_{\eps,\kappa}(\xi)| \le C_s|\xi|^s$.
But $\eps|\xi|>\pi$, and since $s-1<0$,
\[
|\xi|^s
=
\eps^{1-s}|\xi|(\eps|\xi|)^{s-1}
\le
C_s\eps^{1-s}|\xi|.
\]
Thus \eqref{eq:multiplier-bound} holds globally. Plancherel gives $\|R_{\eps,\kappa}\|_2 \le C_s\eps^{1-s}\|\nabla_xq_k\|_2$. Since $q$ is smooth jointly in $x$ and $y$ and has compact $x$-support, integration by parts in the periodic variable gives, for every $M>0$, $\|\nabla_xq_k\|_{L^2(\R^N)} \le C_M(1+|k|)^{-M}$.
Choosing $M>N$ yields
\[
\sum_{k\ne0}\|\nabla_xq_k\|_2<\infty,
\]
so summation over $k$ gives \eqref{eq:osc-remainder} and \eqref{eq:osc-expansion}.
\end{proof}

After multiplication by $\eps^s$, \eqref{eq:osc-remainder} gives a remainder of order $\eps$.

\subsection{Uniform extension from the stiff set}
\label{subsec:extension}

The inclusion geometry yields the usual extension properties, at the cell level and uniformly in $\eps$. Part~(a) is the classical extension across isolated Lipschitz inclusions \cite{CioranescuDonato1999,CioranescuSaintJeanPaulin1979}. Part~(b) follows by applying the cell construction, after rescaling, in every cell $\eps(k+Y)$, $k\in\mathcal I_\eps$: such a cell contains exactly one copy $\eps(k+Y_0)$ of the inclusion set, and its stiff part $\eps(k+Y_1)$ lies in $\mathcal D_\eps$; the cell itself need not lie in $\Omega$. For general connected periodic stiff sets, the uniform extension theorem is \cite[Theorem~2.1]{AcerbiChiadoPiatDalMasoPercivale1992}, with estimates away from $\partial\Omega$ only; here the estimates hold on the whole of $\R^N$ because each inclusion is isolated in its cell.

\begin{lemma}
\label{lem:extension}
\begin{enumerate}[label=\textup{(\alph*)}]
\item There is a bounded linear operator $\mathcal E:H^1(Y_1)\to H^1(Y)$ such that $\mathcal Ew=w$ a.e. in $Y_1$, $\mathcal E$ maps constants to themselves, and
\[
\|\nabla\mathcal Ew\|_{L^2(Y)}\le C\|\nabla w\|_{L^2(Y_1)},
\qquad
\|\mathcal Ew\|_{L^2(Y)}\le C\bigl(\|w\|_{L^2(Y_1)}+\|\nabla w\|_{L^2(Y_1)}\bigr).
\]
Since $Y_1$ contains a neighborhood of $\partial Y$ in $Y$, $\mathcal E$ maps $H^1_\#(Y_1)$ into $H^1_\#(Y)$.
\item For every $\eps\in(0,1)$ there is a linear operator $P_\eps:H^1(\mathcal D_\eps)\to H^1(\R^N)$ such that $P_\eps w=w$ a.e. in $\mathcal D_\eps$ and
\[
\|P_\eps w\|_{L^2(\R^N)}+\|\nabla P_\eps w\|_{L^2(\R^N)}
\le C\bigl(\|w\|_{L^2(\mathcal D_\eps)}+\|\nabla w\|_{L^2(\mathcal D_\eps)}\bigr),
\]
where $C$ is independent of $\eps$.
\end{enumerate}
\end{lemma}

\begin{proof}
(a) Since $Y_1$ is a bounded connected Lipschitz open set, there is a bounded linear extension operator $E_0:H^1(Y_1)\to H^1(Y)$, and the Poincar\'e--Wirtinger inequality holds in $Y_1$. With $m(w)=|Y_1|^{-1}\int_{Y_1}w\,dy$, set $\mathcal Ew=m(w)+E_0\bigl(w-m(w)\bigr)$. Then $\mathcal E$ is linear, $\mathcal Ew=w$ in $Y_1$, $\mathcal Ec=c$ for constants, $\|\nabla\mathcal Ew\|_{L^2(Y)}\le\|E_0\|\,\|w-m(w)\|_{H^1(Y_1)}\le C\|\nabla w\|_{L^2(Y_1)}$, and the $L^2$ bound follows from $|m(w)|\le|Y_1|^{-1/2}\|w\|_{L^2(Y_1)}$. Since $\mathcal Ew=w$ on $Y_1$, which contains a neighborhood of $\partial Y$ in $Y$, $\mathcal E$ preserves periodicity.

(b) For $k\in\mathcal I_\eps$ and $w\in H^1(\mathcal D_\eps)$, set $w_k(y)=w(\eps(k+y))$, $y\in Y_1$, and define $P_\eps w=w$ on $\mathcal D_\eps$ and $P_\eps w(x)=(\mathcal Ew_k)(x/\eps-k)$ on $\eps(k+Y)$. The two definitions agree on $\eps(k+Y_1)$ by (a). Since $\overline{Y_0}\subset Y$, each inclusion lies at positive distance from the boundary of its cell, so $P_\eps w$ coincides with $w$ near $\partial(\eps(k+Y))$ and $P_\eps w\in H^1_{\rm loc}(\R^N)$. By scaling and (a),
\[
\begin{aligned}
\|\nabla P_\eps w\|_{L^2(\eps(k+Y))}&\le C\|\nabla w\|_{L^2(\eps(k+Y_1))},\\
\|P_\eps w\|_{L^2(\eps(k+Y))}&\le C\bigl(\|w\|_{L^2(\eps(k+Y_1))}+\eps\|\nabla w\|_{L^2(\eps(k+Y_1))}\bigr),
\end{aligned}
\]
with $C$ the constant of (a). Summing over the disjoint cells $\eps(k+Y)$, $k\in\mathcal I_\eps$, and using $\eps<1$ gives the estimate with a constant independent of $\eps$.
\end{proof}

\section{The fractional soft space and high-contrast compactness}
\label{sec:soft-compactness}

This section proves Theorems~\ref{thm:intro-soft} and~\ref{thm:intro-compact}: we identify the soft space, decompose high-contrast sequences through their Riesz potentials, and pass to the two-scale limit. Besides the bound \eqref{eq:HC-bound}, only the geometric assumptions $(\mathrm H_\Omega)$ and $(\mathrm H_Y)$ are used.

\subsection{The soft space and the corrector quotient}
\label{subsec:soft-space}

We first prove Theorem~\ref{thm:intro-soft}.

\begin{proof}[\normalfont\bfseries Proof of Theorem~\ref{thm:intro-soft}]
The decomposition \eqref{eq:soft-decomp} follows from the fact that constants belong to $\mathcal V_s$ and every periodic function has a unique decomposition into its mean plus a zero-mean part.

Let $v\in\mathcal V_s^0$ and define $w=I_{1-s,\#}v\in\dot H_\#^1(Y)$.
By \eqref{eq:periodic-potential-grad}, $\nabla_yw=\nabla_y^sv=0$ a.e. in $Y_1$.
Since $Y_1$ is connected, $w$ is constant on $Y_1$; denote this constant by $c$. Set $\widetilde w=w-c$. Then $\widetilde w=0$ on $Y_1$, and subtracting $c$ does not change the fractional Laplacian because $(-\Delta_\#)^{(1-s)/2}$ annihilates constants. Thus $v=(-\Delta_\#)^{(1-s)/2}\widetilde w$. Since $\widetilde w=0$ on $Y_1$, which contains a neighborhood of $\partial Y$ in $Y$, the zero extension of $\widetilde w|_Y$ belongs to $H^1(\R^N)$ and is supported in $\overline{Y_0}$; since $Y_0$ is Lipschitz, it belongs to $H_0^1(Y_0)$ \cite[Theorem~3.29]{McLean2000}; the same fact is used below whenever an $H^1$ function vanishing outside the inclusions is identified with an element of $H_0^1$. Hence $v=(-\Delta_\#)^{(1-s)/2}\widetilde w$ with $\widetilde w\in H_0^1(Y_0)$.

Conversely, let $w\in H_0^1(Y_0)$ and extend it by zero to $Y$. Set $v=(-\Delta_\#)^{(1-s)/2}w$.
The zero Fourier mode is absent, so $v\in\dot H_\#^s(Y)$, and \eqref{eq:periodic-inverse} gives $\nabla_y^sv=\nabla_yw=0$ in $Y_1$.
Hence $v\in\mathcal V_s^0$, and \eqref{eq:soft-isometry} follows at the same time. Finally, if $(-\Delta_\#)^{(1-s)/2}w=0$ for some $w\in H_0^1(Y_0)$, then all nonzero Fourier modes of $w$ vanish, so $w$ is constant; since $w=0$ on $Y_1$, $w=0$. The map is bounded from $H_0^1(Y_0)$ into $H^s_\#(Y)$, since $(1+|2\pi k|^2)^s|2\pi k|^{2(1-s)}\le C(1+|2\pi k|^2)$, and \eqref{eq:soft-isometry} gives $\|\nabla_y^s[(-\Delta_\#)^{(1-s)/2}w]\|_{L^2(Y)}=\|\nabla w\|_{L^2(Y_0)}$. As $\|\nabla\cdot\|_{L^2(Y_0)}$ is an equivalent norm on $H_0^1(Y_0)$ and $\|\nabla_y^s\cdot\|_{L^2(Y)}$ is an equivalent norm on $\dot H^s_\#(Y)$ (Section~\ref{subsec:periodic-fractional}), the inverse map is bounded as well.
\end{proof}

A direct consequence is the exact localization of the soft stiffness:
\begin{equation}
\int_{Y_0}A_0\nabla_y^sv\cdot\nabla_y^sz\,dy
=
\int_{Y_0}A_0\nabla_yw\cdot\nabla_y\zeta\,dy
\label{eq:soft-local-energy}
\end{equation}
whenever
\[
v=(-\Delta_\#)^{(1-s)/2}w,
\qquad
z=(-\Delta_\#)^{(1-s)/2}\zeta.
\]
At the level of spaces, $(-\Delta_\#)^{(1-s)/2}h\to h-\int_Yh$ in $L^2(Y)$ as $s\uparrow1$ for every $h\in H_0^1(Y_0)$, by dominated convergence in the Fourier coefficients. Thus $\mathcal V_s^0$ formally tends to
\begin{equation}
\mathcal K=\Bigl\{h-\int_Yh\,dy:\ h\in H_0^1(Y_0)\Bigr\}\subset\dot H_\#^1(Y),
\label{eq:K-def}
\end{equation}
and $\R\oplus\mathcal K$ is the classical periodic space of $H^1$ functions constant on $Y_1$. This pointwise convergence of the parametrizations does not imply convergence of the associated limit problems (Remark~\ref{rem:noncommuting}).

Finally, since $\mathcal V_s^0=\ker(\psi\mapsto\chi_1\nabla_y^s\psi)$ is a closed subspace of $\dot H_\#^s(Y)$, the stiff corrector is defined in the Hilbert quotient $\mathcal W_s = \dot H_\#^s(Y)/\mathcal V_s^0$, endowed with the quotient norm. The quantity $\|\chi_1\nabla_y^s\psi\|_{L^2(Y)}$ depends only on the class $[\psi]$; that it is an equivalent norm on $\mathcal W_s$ is proved in Lemma~\ref{lem:quotient}, where it is needed for the cell problem.

\subsection{Potential decomposition}
\label{subsec:potential-decomp}

We split a high-contrast sequence into a part bounded in $H^s(\R^N)$ and a remainder whose potential is supported in the inclusions, which carries the soft state.

\begin{lemma}
\label{lem:potential-decomp}
Suppose that $(u_\eps)_\eps\subset H^s_0(\Omega)$ satisfies the uniform bound \eqref{eq:HC-bound}. Set $w_\eps=I_{1-s}u_\eps$. Then there exist $\widetilde w_\eps\in H^1(\R^N)$ with $\sup_\eps\|\widetilde w_\eps\|_{H^1(\R^N)}<\infty$, $\widetilde u_\eps\in H^s(\R^N)$ and $d_\eps\in L^2(\R^N)$ such that $u_\eps = \widetilde u_\eps+d_\eps$, where \begin{equation}
\widetilde u_\eps
=
(-\Delta)^{(1-s)/2}\widetilde w_\eps,
\qquad
\nabla^s\widetilde u_\eps=\nabla\widetilde w_\eps,
\qquad
\sup_\eps\|\widetilde u_\eps\|_{H^s(\R^N)}<\infty,
\label{eq:decomp-regular}
\end{equation}
and
\[
d_\eps
=
(-\Delta)^{(1-s)/2}z_\eps,
\qquad
z_\eps\in H_0^1(\Omega_{0,\eps}),
\]
with
\begin{equation}
\|z_\eps\|_{L^2}
\le
C\eps^{1-s},
\qquad
\|\nabla z_\eps\|_{L^2}
\le
C\eps^{-s},
\label{eq:z-estimates}
\end{equation}
and
\[
\sup_\eps\|d_\eps\|_{L^2}<\infty,
\qquad
d_\eps\weakto0
\quad\text{in }L^2(\R^N).
\]
Moreover,
\begin{equation}
\nabla^sd_\eps=0
\quad\text{a.e. in }\mathcal D_\eps.
\label{eq:d-gradient-zero}
\end{equation}
\end{lemma}

\begin{proof}
By Lemma~\ref{lem:potential-L2}, $(w_\eps)_\eps$ is uniformly bounded in $L^2(\R^N)$. On the global stiff set $\mathcal D_\eps$, $\nabla w_\eps=\nabla^su_\eps$
is uniformly bounded in $L^2$ by hypothesis. Apply Lemma~\ref{lem:extension}(b) and set $\widetilde w_\eps=P_\eps(w_\eps|_{\mathcal D_\eps})$. Then $(\widetilde w_\eps)_\eps$ is bounded in $H^1(\R^N)$. Define $\widetilde u_\eps = (-\Delta)^{(1-s)/2}\widetilde w_\eps$. Proposition~\ref{prop:potential-representation} yields \eqref{eq:decomp-regular} and $\nabla^s\widetilde u_\eps = \nabla\widetilde w_\eps$.

Let $z_\eps=w_\eps-\widetilde w_\eps$.
Since the extension agrees with $w_\eps$ on $\mathcal D_\eps$, $z_\eps=0$ there and therefore $z_\eps\in H_0^1(\Omega_{0,\eps})$. Cellwise Poincar\'e gives $\|z_\eps\|_2 \le C\eps\|\nabla z_\eps\|_2$.
On the soft set, the high-contrast estimate gives $\|\nabla w_\eps\|_{L^2(\Omega_{0,\eps})} \le C\eps^{-s}$, whereas $\nabla\widetilde w_\eps$ is uniformly bounded globally. Hence $\|\nabla z_\eps\|_2\le C\eps^{-s}$,
and \eqref{eq:z-estimates} follows.

Now set $d_\eps =(-\Delta)^{(1-s)/2}z_\eps$. Since the symbols of $(-\Delta)^{(1-s)/2}$ and $I_{1-s}$ multiply to $1$ for $\xi\ne0$, one has $(-\Delta)^{(1-s)/2}w_\eps=u_\eps$, and therefore $u_\eps=\widetilde u_\eps+d_\eps$.
Proposition~\ref{prop:potential-representation} gives $\|d_\eps\|_2 \le C \|z_\eps\|_2^s \|\nabla z_\eps\|_2^{1-s} \le C$. For every $\eta\in\mathcal S(\R^N)$,
\[
\langle d_\eps,\eta\rangle
=
\langle z_\eps,(-\Delta)^{(1-s)/2}\eta\rangle
\to0,
\]
so boundedness in $L^2$ implies $d_\eps\weakto0$. Finally, $\nabla^sd_\eps = \nabla z_\eps$,
which vanishes on $\mathcal D_\eps$.
\end{proof}

\subsection{High-contrast compactness via Riesz potentials}
\label{subsec:hc-compactness}

Before proving the compactness theorem, we record the scaled duality argument that
identifies microscopic fractional gradients. A separate argument is needed because the
Riesz gradient is nonlocal, so the identification cannot be reduced to an integration by
parts on a single cell.

\begin{lemma}
\label{lem:scaled-gradient-identification}
Let $q_\eps\in H^s(\R^N)$, assume that $(q_\eps)_\eps$ is bounded in $L^2(\R^N)$ and that $(\eps^s\nabla^sq_\eps)_\eps$ is bounded in $L^2(\R^N;\R^N)$. If, in $\Omega$, $q_\eps\twoweak q$ and $\eps^s\nabla^sq_\eps\twoweak \Gamma$, then
\begin{equation}
\int_{\Omega\times Y}\Gamma\cdot\Psi\,dx\,dy
=
-\int_{\Omega\times Y}q\,\div_y^s\Psi\,dx\,dy
\qquad
\forall\Psi\in C_c^\infty\bigl(\Omega;C_\#^\infty(Y;\R^N)\bigr),
\label{eq:scaled-gradient-identification}
\end{equation}
that is, $\Gamma=\nabla_y^sq$ in $\mathcal D'(\Omega\times(\R^N/\Z^N);\R^N)$, the torus being taken in the variable $y$.
\end{lemma}

\begin{proof}
Let $\Psi\in C_c^\infty(\Omega;C_\#^\infty(Y;\R^N))$.
Write $\Psi=\overline\Psi+\Psi_0$, where $\overline\Psi(x)=\int_Y\Psi(x,y)\,dy$ and $\Psi_0$ has zero $y$-mean. Lemma~\ref{lem:oscillating-gradient}, applied componentwise to the adjoint multiplier defining $\divs$, gives an $O(\eps^{1-s})$ remainder for $\Psi_0$, which becomes $O(\eps)$ after multiplication by $\eps^s$. The mean part satisfies $\eps^s\divs\overline\Psi\to0$ strongly in $L^2(\R^N)$, while $\div_y^s\overline\Psi=0$. Hence
\begin{equation}
\eps^s\divs\Psi^\eps
-
(\div_y^s\Psi)^\eps
\longrightarrow0
\quad\text{strongly in }L^2(\R^N).
\label{eq:scaled-divergence-test}
\end{equation}

By the fractional integration-by-parts identity,
\[
\int_{\R^N}\eps^s\nabla^sq_\eps\cdot\Psi^\eps\,dx
=
-\int_{\R^N}q_\eps\,\eps^s\divs\Psi^\eps\,dx.
\]
The principal term $(\div_y^s\Psi)^\eps$ has compact $x$-support in
$\Omega$, while the error in \eqref{eq:scaled-divergence-test} tends to zero
strongly in $L^2(\R^N)$. Passing to the limit yields \eqref{eq:scaled-gradient-identification}.
\end{proof}

\begin{proof}[\normalfont\bfseries Proof of Theorem~\ref{thm:intro-compact}]
\emph{The macroscopic limit.} Use Lemma~\ref{lem:potential-decomp}. Up to a subsequence, $\widetilde w_\eps\weakto w$ in $H^1(\R^N)$, so
\[
\widetilde u_\eps
=(-\Delta)^{(1-s)/2}\widetilde w_\eps
\weakto
u:=(-\Delta)^{(1-s)/2}w
\quad\text{in }H^s(\R^N).
\]
Since $d_\eps\weakto0$ in $L^2$, $u_\eps\weakto u$ weakly in $L^2(\R^N)$. Every $u_\eps$ vanishes a.e. in $\R^N\setminus\Omega$, hence so does $u$. Since $u\in H^s(\R^N)$, definition \eqref{eq:H0-def} gives directly $u\in H^s_0(\Omega)$.

Since $(\widetilde u_\eps)_\eps$ is bounded in $H^s(\R^N)$ by \eqref{eq:decomp-regular} and the embedding $H^s(\R^N)\hookrightarrow L^2_{\rm loc}(\R^N)$ is compact, we obtain, after extraction,
\begin{equation}
\widetilde u_\eps\to u
\quad\text{strongly in }L^2(\Omega),
\label{eq:regular-strong-L2}
\end{equation}
and hence $\widetilde u_\eps\twostrong u$.

\emph{The soft state.} The sequence $(d_\eps)_\eps$ is bounded in $L^2(\Omega)$, so $d_\eps\twoweak v$
for some $v\in L^2(\Omega\times Y)$. Since $d_\eps\weakto0$ weakly in $L^2(\Omega)$,
\begin{equation}
\int_Yv(x,y)\,dy=0
\quad\text{for a.e. }x.
\label{eq:v-mean-zero}
\end{equation}
Combining this weak two-scale limit with \eqref{eq:regular-strong-L2} gives $u_\eps=\widetilde u_\eps+d_\eps\twoweak u+v$.

It remains to identify the microscopic structure. Since $\eps^s\nabla^sd_\eps = \eps^s\nabla z_\eps$
is bounded in $L^2$, so that, after a further extraction, $\eps^s\nabla^sd_\eps\twoweak \Gamma$.
Lemma~\ref{lem:scaled-gradient-identification} yields $\Gamma=\nabla_y^sv$
in $\mathcal D'(\Omega\times(\R^N/\Z^N);\R^N)$. Since $v\in L^2(\Omega\times Y)$ and $\Gamma\in L^2(\Omega\times Y;\R^N)$, the periodic Fourier characterization of $H_\#^s(Y)$ gives
\begin{equation}
v\in L^2\bigl(\Omega;H_\#^s(Y)\bigr),
\qquad
\nabla_y^sv=\Gamma 
\quad\text{in }L^2(\Omega\times Y).
\label{eq:v-Hs-regularity}
\end{equation}
Indeed, taking Fourier coefficients in $y$ (with the real and imaginary parts of $\varphi(x)e^{-2\pi ik\cdot y}$ as test functions) gives, for every $k\in\Z^N\setminus\{0\}$ and a.e. $x$, $\widehat \Gamma(x,k)=i(2\pi k)|2\pi k|^{s-1}\widehat v(x,k)$, while $\widehat\Gamma(x,0)=0$ by \eqref{eq:scaled-gradient-identification} with $\Psi$ independent of $y$. Therefore, for a.e. $x$,
\[
\|v(x,\cdot)\|_{H_\#^s(Y)}^2
\le C\left(
\|v(x,\cdot)\|_{L^2(Y)}^2
+
\|\Gamma(x,\cdot)\|_{L^2(Y)}^2
\right).
\]

Moreover, $\chi_{1,\eps}\twostrong\chi_1(y)$. Since \eqref{eq:d-gradient-zero} gives $\chi_{1,\eps}\eps^s\nabla^sd_\eps=0$,
the weak--strong two-scale product rule (Section~\ref{subsec:twoscale}) yields $\chi_1(y)\Gamma(x,y)=0$.
Therefore $\nabla_y^sv=0$ in $Y_1$.
Together with \eqref{eq:v-mean-zero} and \eqref{eq:v-Hs-regularity}, this gives $v\in L^2(\Omega;\mathcal V_s^0)$.
Moreover, by the decomposition $u_\eps=\widetilde u_\eps+d_\eps$,
\[
\eps^s\chi_{0,\eps}\nabla^su_\eps
=
\eps^s\chi_{0,\eps}\nabla^s\widetilde u_\eps
+
\chi_{0,\eps}\eps^s\nabla^sd_\eps.
\]
The first term converges strongly to zero in $L^2$, because $(\widetilde u_\eps)_\eps$ is bounded in $H^s(\R^N)$, while the second converges weakly two-scale to $\chi_0\nabla_y^sv$. This proves the soft-gradient limit \eqref{eq:intro-ts-soft}.

\emph{The stiff gradient.} Note that
\[
\nabla^su_\eps
=
\nabla^s\widetilde u_\eps
=
\nabla\widetilde w_\eps
\quad\text{on }\mathcal D_\eps.
\]
Proposition~\ref{prop:twoscale}(vi), applied to $\widetilde w_\eps$, gives
\[
\nabla\widetilde w_\eps
\twoweak
\nabla w(x)+\nabla_yw_1(x,y)
\]
for some $w_1\in L^2(\Omega;\dot H_\#^1(Y))$. Since $\nabla w=\nabla^su$,
define $u_1(x,\cdot) = (-\Delta_\#)^{(1-s)/2}w_1(x,\cdot)$. Then $\nabla_y^su_1=\nabla_yw_1$
and hence
\[
\chi_{1,\eps}\nabla^su_\eps
\twoweak
\chi_1(y)(\nabla_x^su+\nabla_y^su_1).
\]
Only $\chi_1\nabla_y^su_1$ is intrinsic. Indeed, if $u_1$ and $u_1'$ arise from two choices of the extension operator in Lemma~\ref{lem:extension}(b), then along a common subsequence both stiff-phase limits equal the two-scale limit of $\chi_{1,\eps}\nabla^su_\eps$, so $\chi_1\nabla_y^s(u_1-u_1')=0$. Both correctors have zero cell average; hence $u_1-u_1'\in\mathcal V_s^0$. Thus the class $[u_1]\in\mathcal W_s$ is independent of the chosen extension. Moreover, the bound $\|[u_1(x)]\|_{\mathcal W_s}\le\|u_1(x)\|_{H^s_\#(Y)}\le C\|\nabla_yw_1(x)\|_{L^2(Y)}$ yields $[u_1]\in L^2(\Omega;\mathcal W_s)$.

\emph{The exterior gradient.} On $\R^N\setminus\Omega$ one has $\nabla^sd_\eps=0$, hence
\[
\nabla^su_\eps
=
\nabla\widetilde w_\eps
\weakto
\nabla w
=
\nabla^su
\]
in $L^2(\R^N\setminus\Omega)$.
\end{proof}

\begin{remark}[Strong convergence of the potentials]
\label{rem:potentials-strong}
In the setting of Theorem~\ref{thm:intro-compact}, along the same subsequence, $I_{1-s}u_\eps\to I_{1-s}u$ strongly in $L^2_{\rm loc}(\R^N)$. Indeed, $I_{1-s}u_\eps=\widetilde w_\eps+z_\eps$ by Lemma~\ref{lem:potential-decomp}, where $\widetilde w_\eps\rightharpoonup w$ in $H^1(\R^N)$, hence strongly in $L^2_{\rm loc}(\R^N)$ by Rellich's theorem, and $\|z_\eps\|_{L^2}\le C\eps^{1-s}$ by \eqref{eq:z-estimates}; moreover $w=I_{1-s}u$, since $u=(-\Delta)^{(1-s)/2}w$ with $w\in H^1(\R^N)$. Thus the Riesz potentials converge strongly, whereas the states $u_\eps$ converge only weakly as soon as $v\ne0$: since $v$ has zero cell average, $\liminf_{\eps\to0}\|u_\eps\|_{L^2(\Omega)}^2\ge\|u\|_{L^2(\Omega)}^2+\|v\|_{L^2(\Omega\times Y)}^2$.
\end{remark}

\section{Homogenization at the balanced contrast}
\label{sec:homogenization}

This section identifies the limit problem. Recovery sequences (Section~\ref{subsec:recovery}) yield a three-field limit system (Section~\ref{subsec:three-field}), from which the stiff corrector is eliminated (Sections~\ref{subsec:effective-tensor} and~\ref{subsec:reduced-limit}); this proves Theorem~\ref{thm:intro-hom}. Throughout this section and the next, we use the compact notation
\[
\gradtwo(u,u_1)=\nabla_x^su+\nabla_y^su_1.
\]

\subsection{Recovery sequences}
\label{subsec:recovery}

The multiplier estimate from Lemma~\ref{lem:oscillating-gradient} provides the fractional substitute for the chain rule. We use it to construct the recovery family required by the homogenization and resolvent arguments.

Define the smooth soft class
\[
\mathcal V_{s,\infty}^0
=
(-\Delta_\#)^{(1-s)/2}C_c^\infty(Y_0).
\]
Since $\supp h\Subset Y_0\Subset Y$ for $h\in C_c^\infty(Y_0)$, its zero extension and periodic continuation are smooth, so $(-\Delta_\#)^{(1-s)/2}h\in C_\#^\infty(Y)$. The class $\mathcal V_{s,\infty}^0$ is dense in $\mathcal V_s^0$ because $C_c^\infty(Y_0)$ is dense in $H_0^1(Y_0)$.

\begin{proposition}
\label{prop:recovery}
Let $\varphi\in H^s_0(\Omega)$, \[
\varphi_1\in C_c^\infty\bigl(\Omega;C_\#^\infty(Y)\cap\dot H_\#^s(Y)\bigr),
\]
and let $z$ be a finite sum
\[
z(x,y)=\sum_{i=1}^n\eta_i(x)z_i(y),
\qquad
\eta_i\in C_c^\infty(\Omega),\quad z_i\in\mathcal V_{s,\infty}^0.
\]
Set
\[
\varphi_\eps(x)
=
\varphi(x)
+
z\left(x,\frac{x}{\eps}\right)
+
\eps^s\varphi_1\left(x,\frac{x}{\eps}\right).
\]
Then $\varphi_\eps\in H^s_0(\Omega)$ for every $\eps$ and
\begin{align}
\varphi_\eps
&\twostrong
\varphi+z,
\label{eq:recovery-state}\\
\chi_{1,\eps}\nabla^s\varphi_\eps
&\twostrong
\chi_1(y)\gradtwo(\varphi,\varphi_1),
\label{eq:recovery-stiff}\\
\eps^s\chi_{0,\eps}\nabla^s\varphi_\eps
&\twostrong
\chi_0(y)\nabla_y^sz.
\label{eq:recovery-soft}
\end{align}
Moreover,
\[
\nabla^s\varphi_\eps
\longrightarrow
\nabla^s\varphi
\quad\text{strongly in }L^2(\R^N\setminus\Omega).
\]
\end{proposition}

\begin{proof}
The $x$-supports of $z$ and $\varphi_1$ lie in a common $K_0\Subset\Omega$; their zero extensions in $x$ are therefore smooth and the oscillating functions $z^\eps$, $\varphi_1^\eps$ vanish outside $\Omega$. Since $\varphi\in H^s_0(\Omega)$, it follows that $\varphi_\eps\in H^s_0(\Omega)$. Proposition~\ref{prop:twoscale}(iii) and~(v) yield \eqref{eq:recovery-state}.

Apply Lemma~\ref{lem:oscillating-gradient} to $z$ and $\varphi_1$:
\begin{align*}
\nabla^sz^\eps
&=
\eps^{-s}(\nabla_y^sz)^\eps+R_\eps[z],\\
\nabla^s\varphi_1^\eps
&=
\eps^{-s}(\nabla_y^s\varphi_1)^\eps+R_\eps[\varphi_1].
\end{align*}
Thus
\begin{equation}
\nabla^s\varphi_\eps
=\nabla^s\varphi+\eps^{-s}(\nabla_y^sz)^\eps+R_\eps[z]
+(\nabla_y^s\varphi_1)^\eps+\eps^sR_\eps[\varphi_1].
\label{eq:recovery-gradient-expansion}
\end{equation}
Because $z(x,\cdot)\in\mathcal V_s^0$, $\chi_1\nabla_y^sz=0$.
For small $\eps$, the actual phase characteristic agrees with the purely periodic characteristic on $K_0$, so the singular term disappears after multiplication by $\chi_{1,\eps}$. The only nonoscillatory contribution requiring separate attention is $\chi_{1,\eps}\nabla^s\varphi$.
Let $\chi_1^\eps(x)=\chi_1(x/\eps)$. By Lemma~\ref{lem:boundary-cells} and absolute continuity of the $L^2$ integral,
\[
\|(
\chi_{1,\eps}-\chi_1^\eps)
\nabla^s\varphi\|_{L^2(\Omega)}\to0.
\]
On the other hand,
\[
\chi_1^\eps\nabla^s\varphi
\twostrong
\chi_1(y)\nabla_x^s\varphi(x).
\]
Together with the $O(\eps^{1-s})$ remainders and the strong two-scale convergence of $(\nabla_y^s\varphi_1)^\eps$ (Proposition~\ref{prop:twoscale}(iii)), this proves \eqref{eq:recovery-stiff}.

Multiplying \eqref{eq:recovery-gradient-expansion} by $\eps^s\chi_{0,\eps}$ leaves $(\nabla_y^sz)^\eps$ as the only non-vanishing leading term; the other terms are $o(1)$ because $s>0$ and \eqref{eq:osc-remainder} holds. This gives \eqref{eq:recovery-soft}.

Finally, the leading periodic gradients in \eqref{eq:recovery-gradient-expansion} are supported in $K_0\Subset\Omega$. On $\R^N\setminus\Omega$ only the remainders remain, so
\[
\|\nabla^s\varphi_\eps-\nabla^s\varphi\|_{L^2(\R^N\setminus\Omega)}
\le
C\eps^{1-s}+C\eps
\to0.
\]
\end{proof}

\subsection{Three-field limit system for general data}
\label{subsec:three-field}

To treat the homogenization and resolvent problems simultaneously, let $(g_\eps)_\eps\subset L^2(\Omega)$ be bounded with $g_\eps\twoweak G\in L^2(\Omega\times Y)$, and let $u_\eps\in H^s_0(\Omega)$ solve
\begin{equation}
\mathfrak a_\eps(u_\eps,\varphi)+(u_\eps,\varphi)_{\rho,\eps}=(g_\eps,\varphi)_{\rho,\eps}
\qquad
\forall\varphi\in H^s_0(\Omega),
\label{eq:general-micro}
\end{equation}
where $(\cdot,\cdot)_{\rho,\eps}$ is the weighted scalar product introduced before Theorem~\ref{thm:intro-resolvent}. Existence and uniqueness follow as for \eqref{eq:intro-micro}, and testing with $u_\eps$ shows, by ellipticity and \eqref{eq:density-bounds}, that $(u_\eps)_\eps$ satisfies \eqref{eq:HC-bound} with a constant depending only on $\sup_\eps\|g_\eps\|_{L^2(\Omega)}$. The physical problem \eqref{eq:intro-micro} is the case $g_\eps=f/\rho^\eps$.

\begin{lemma}
\label{lem:exterior}
\emergencystretch=1em Let $u_\eps\in H^s_0(\Omega)$ satisfy $u_\eps\weakto u$ weakly in $L^2(\Omega)$, with $u\in H^s_0(\Omega)$, and $\sup_\eps\|\nabla^su_\eps\|_{L^2(\R^N\setminus\Omega)}<\infty$. Then $\nabla^su_\eps\to\nabla^su$ in $L^2(U)$ for every measurable $U$ with $\dist(U,\Omega)>0$; the functions may be complex valued. If moreover $\xi_\eps\to\xi$ in $L^2(\R^N\setminus\Omega;\mathbb C^N)$, then
\[
\int_{\R^N\setminus\Omega}A_{\rm ext}^\eps\nabla^su_\eps\cdot\xi_\eps\,dx
\to
\int_{\R^N\setminus\Omega}A_{\rm ext}\nabla^su\cdot\xi\,dx,
\]
and
\[
\liminf_{\eps\to0}\int_{\R^N\setminus\Omega}A_{\rm ext}^\eps\nabla^su_\eps\cdot\overline{\nabla^su_\eps}\,dx
\ge
\int_{\R^N\setminus\Omega}A_{\rm ext}\nabla^su\cdot\overline{\nabla^su}\,dx.
\]
\end{lemma}

\begin{proof}
Let $k_{1-s}(x)=\gamma_{N,s}|x|^{-(N-1+s)}$ be the kernel of $I_{1-s}$. For $\dist(x,\Omega)\ge\delta>0$,
\[
\nabla^su_\eps(x)=\int_\Omega\nabla k_{1-s}(x-z)\,u_\eps(z)\,dz,
\qquad
|\nabla k_{1-s}(x-z)|\le C\dist(x,\Omega)^{-N-s}\quad(z\in\Omega),
\]
since $I_{1-s}u_\eps=k_{1-s}*u_\eps$ is smooth off $\overline\Omega$. Hence $\nabla^su_\eps(x)\to\nabla^su(x)$ for every such $x$ by weak convergence, and $|\nabla^su_\eps(x)|\le C\dist(x,\Omega)^{-N-s}$ with $C$ independent of $\eps$; this bound is square integrable on $\{\dist(x,\Omega)\ge\delta\}$ because $2(N+s)>N$. Dominated convergence gives the first claim. Let $L_\delta=\{x\in\R^N\setminus\Omega:\dist(x,\Omega)<\delta\}$ and $U_\delta=\R^N\setminus(\Omega\cup L_\delta)$; since $\Omega$ is Lipschitz, $|L_\delta|\to|\partial\Omega|=0$. Writing $A_{\rm ext}^\eps\nabla^su_\eps\cdot\xi=\nabla^su_\eps\cdot(A_{\rm ext}^\eps)^T\xi$,
\[
\int_{\R^N\setminus\Omega}A_{\rm ext}^\eps\nabla^su_\eps\cdot\xi_\eps
=\int_{\R^N\setminus\Omega}A_{\rm ext}^\eps\nabla^su_\eps\cdot(\xi_\eps-\xi)
+\int_{U_\delta}\nabla^su_\eps\cdot(A_{\rm ext}^\eps)^T\xi
+\int_{L_\delta}\nabla^su_\eps\cdot(A_{\rm ext}^\eps)^T\xi .
\]
The first term tends to $0$; in the second, $\nabla^su_\eps\to\nabla^su$ in $L^2(U_\delta)$ and $(A_{\rm ext}^\eps)^T\xi\weakto A_{\rm ext}^T\xi$ weakly in $L^2$; the third is bounded by $C\|\xi\|_{L^2(L_\delta)}$ uniformly in $\eps$. Letting $\eps\to0$ and then $\delta\to0$ gives the convergence. For the lower bound, the integrand is nonnegative, and on $U_\delta$ the strong convergence of $\nabla^su_\eps$ and the weak-$*$ convergence of $A_{\rm ext}^\eps$ give $\int_{U_\delta}A_{\rm ext}^\eps\nabla^su_\eps\cdot\overline{\nabla^su_\eps}\to\int_{U_\delta}A_{\rm ext}\nabla^su\cdot\overline{\nabla^su}$; let $\delta\to0$.
\end{proof}

\begin{proposition}
\label{prop:three-field}
Let $u_\eps$ solve \eqref{eq:general-micro}, and let $(u,v,[u_1])$ be the limits provided by Theorem~\ref{thm:intro-compact} along a subsequence. Then
\begin{align}
&\int_{\Omega\times Y_1}A_1\gradtwo(u,u_1)\cdot\gradtwo(\varphi,\varphi_1)\,dx\,dy
+\int_{\Omega\times Y_0}A_0\nabla_y^sv\cdot\nabla_y^sz\,dx\,dy
\notag\\
&\quad+\int_{\R^N\setminus\Omega}A_{\rm ext}\nabla^su\cdot\nabla^s\varphi\,dx
+\int_{\Omega\times Y}\rho\,(u+v)(\varphi+z)\,dx\,dy
=\int_{\Omega\times Y}\rho\,G(\varphi+z)\,dx\,dy
\label{eq:three-field}
\end{align}
for all $(\varphi,[\varphi_1],z)\in H^s_0(\Omega)\times L^2(\Omega;\mathcal W_s)\times L^2(\Omega;\mathcal V_s^0)$. The left-hand side depends on $\varphi_1$ only through its class $[\varphi_1]$, since $\nabla_y^s\psi=0$ in $Y_1$ for $\psi\in\mathcal V_s^0$.
\end{proposition}

\begin{proof}
Let $\varphi_\eps=\varphi+z^\eps+\eps^s\varphi_1^\eps$ be the recovery sequence of Proposition~\ref{prop:recovery} associated with a smooth triple, and insert it in \eqref{eq:general-micro}. The stiff and soft terms converge by the weak--strong product rule (Section~\ref{subsec:twoscale}), applied to the weakly convergent gradients of Theorem~\ref{thm:intro-compact} and to the strongly convergent fields $(A_i^{T})^\eps\chi_{i,\eps}\nabla^s\varphi_\eps$ given by Proposition~\ref{prop:recovery}; here we write $A_i^\eps\nabla^su_\eps\cdot\nabla^s\varphi_\eps=\nabla^su_\eps\cdot(A_i^{T})^\eps\nabla^s\varphi_\eps$. The exterior term converges by Lemma~\ref{lem:exterior}, since $\nabla^s\varphi_\eps\to\nabla^s\varphi$ in $L^2(\R^N\setminus\Omega)$ by Proposition~\ref{prop:recovery}. Since $\rho^\eps\varphi_\eps\twostrong\rho(y)(\varphi+z)$, the mass term and the right-hand side converge to $\int_{\Omega\times Y}\rho(u+v)(\varphi+z)$ and $\int_{\Omega\times Y}\rho G(\varphi+z)$. Both sides of \eqref{eq:three-field} are continuous on $H^s_0(\Omega)\times L^2(\Omega;\mathcal W_s)\times L^2(\Omega;\mathcal V_s^0)$. Since $\mathcal V_{s,\infty}^0$ is dense in $\mathcal V_s^0$ and $C_c^\infty(\Omega)$ is dense in $L^2(\Omega)$, finite sums $\sum_i\eta_i(x)z_i(y)$ with $\eta_i\in C_c^\infty(\Omega)$ and $z_i\in\mathcal V_{s,\infty}^0$ are dense in $L^2(\Omega;\mathcal V_s^0)$. If $Q:\dot H_\#^s(Y)\to\mathcal W_s$ is the quotient map, continuity and surjectivity of $Q$, together with density of $C_\#^\infty(Y)\cap\dot H_\#^s(Y)$ in $\dot H_\#^s(Y)$, show that its smooth classes are dense in $\mathcal W_s$; finite $C_c^\infty(\Omega)$-linear combinations are then dense in $L^2(\Omega;\mathcal W_s)$. Since Proposition~\ref{prop:recovery} allows every $\varphi\in H^s_0(\Omega)$, this proves density of the recovery triples and extends \eqref{eq:three-field} to the full test space.
\end{proof}

\subsection{Stiff corrector and effective tensor}
\label{subsec:effective-tensor}

The cell problem is posed in the quotient $\mathcal W_s$, which the Riesz potential identifies with the classical stiff quotient.

\begin{lemma}
\label{lem:quotient}
Let $\mathcal K$ be the space \eqref{eq:K-def}. The isomorphism $I_{1-s,\#}:\dot H_\#^s(Y)\to\dot H_\#^1(Y)$ of Section~\ref{subsec:periodic-fractional} maps $\mathcal V_s^0$ onto $\mathcal K$, and restriction to $Y_1$ induces Hilbert-space isomorphisms
\begin{equation}
\mathcal W_s\simeq\dot H_\#^1(Y)/\mathcal K\simeq H_\#^1(Y_1)/\R,
\qquad
[\psi]\mapsto\bigl[(I_{1-s,\#}\psi)|_{Y_1}\bigr].
\label{eq:potential-quotient}
\end{equation}
In particular,
\[
\|[\psi]\|_{\mathcal W_s}:=\|\chi_1\nabla_y^s\psi\|_{L^2(Y)}
\]
is a norm on $\mathcal W_s$ equivalent to the quotient norm; we use it from now on.
\end{lemma}

\begin{proof}
If $h\in H_0^1(Y_0)$ is extended by zero to $Y$, then $I_{1-s,\#}(-\Delta_\#)^{(1-s)/2}h=h-\int_Yh\,dy$, so Theorem~\ref{thm:intro-soft} shows that $I_{1-s,\#}$ maps $\mathcal V_s^0$ onto $\mathcal K$; this gives the first isomorphism. Restriction $\dot H_\#^1(Y)\to H_\#^1(Y_1)/\R$ is bounded. It is onto: for $W_1\in H_\#^1(Y_1)$, Lemma~\ref{lem:extension}(a) gives $\mathcal EW_1\in H_\#^1(Y)$ with $\mathcal EW_1=W_1$ on $Y_1$ and $\|\nabla\mathcal EW_1\|_{L^2(Y)}\le C\|\nabla W_1\|_{L^2(Y_1)}$, so $\mathcal EW_1-\int_Y\mathcal EW_1\,dy\in\dot H_\#^1(Y)$ is a bounded right inverse at quotient level. Its kernel is $\mathcal K$: if a zero-mean $W$ equals a constant $c$ on $Y_1$, then $h:=W-c\in H_0^1(Y_0)$ (as in the proof of Theorem~\ref{thm:intro-soft}) and $W=h-\int_Yh\,dy$. This proves \eqref{eq:potential-quotient}. Since $H_\#^1(Y_1)/\R$ carries the gradient norm and $\nabla_yI_{1-s,\#}\psi=\nabla_y^s\psi$ by \eqref{eq:periodic-potential-grad}, the norm of the image of $[\psi]$ is $\|\chi_1\nabla_y^s\psi\|_{L^2(Y)}$.
\end{proof}

Taking $\varphi=0$, $z=0$ and $\varphi_1=\eta(x)\psi(y)$ with $\eta\in C_c^\infty(\Omega)$ in \eqref{eq:three-field}, and letting $[\psi]$ run through a countable dense subset of $\mathcal W_s$, gives, for a.e. $x$,
\[
\int_{Y_1}
A_1(y)\gradtwo(u,u_1)(x,y)\cdot\nabla_y^s\psi(y)\,dy
=0
\qquad\forall[\psi]\in\mathcal W_s.
\]

For $j=1,\dots,N$, let $[\omega^j]\in\mathcal W_s$ solve
\[
\int_{Y_1}
A_1(y)(e_j+\nabla_y^s\omega^j)
\cdot\nabla_y^s\psi\,dy
=0
\qquad
\forall[\psi]\in\mathcal W_s.
\]
Lax--Milgram on the quotient, using Lemma~\ref{lem:quotient}, gives existence and uniqueness of the class $[\omega^j]$. Then
\begin{equation}
[u_1(x,\cdot)]
=
\sum_{j=1}^N(\nabla^su(x))_j[\omega^j].
\label{eq:u1-representation}
\end{equation}
Define
\begin{equation}
A^{\rm hom}e_j
=
\int_{Y_1}
A_1(y)(e_j+\nabla_y^s\omega^j(y))\,dy.
\label{eq:Ahom-def}
\end{equation}

\begin{proposition}
\label{prop:Ahom-classical}
For every $\xi\in\R^N$,
\begin{equation}
A^{\rm hom}\xi\cdot\xi
=
\min_{[W]\in H_\#^1(Y_1)/\R}
\int_{Y_1}
A_1(y)(\xi+\nabla_yW)
\cdot(\xi+\nabla_yW)\,dy.
\label{eq:Ahom-classical}
\end{equation}
In particular, $A^{\rm hom}$ is independent of $s$. Moreover, $A^{\rm hom}$ is symmetric and positive definite: there exists $c_{\rm hom}>0$ such that
\begin{equation}
A^{\rm hom}\xi\cdot\xi\ge c_{\rm hom}|\xi|^2
\qquad\text{for all }\xi\in\R^N.
\label{eq:Ahom-coercive}
\end{equation}
\end{proposition}

\begin{proof}
For $\xi\in\R^N$, set $[\omega^\xi]=\sum_{j=1}^N\xi_j[\omega^j]$. The cell equation gives
\[
\int_{Y_1}
A_1(y)(\xi+\nabla_y^s\omega^\xi)
\cdot\nabla_y^s\psi\,dy=0
\qquad\forall[\psi]\in\mathcal W_s.
\]
In particular, with $\psi=\omega^\xi$,
\[
\xi\cdot A^{\rm hom}\xi
=
\int_{Y_1}
A_1(y)(\xi+\nabla_y^s\omega^\xi)
\cdot(\xi+\nabla_y^s\omega^\xi)\,dy.
\]
The same orthogonality shows, for every $[\psi]\in\mathcal W_s$,
\[
\int_{Y_1}A_1(\xi+\nabla_y^s\psi)\cdot(\xi+\nabla_y^s\psi)\,dy
=\xi\cdot A^{\rm hom}\xi
+\int_{Y_1}A_1\nabla_y^s(\psi-\omega^\xi)\cdot\nabla_y^s(\psi-\omega^\xi)\,dy.
\]
Hence
\[
A^{\rm hom}\xi\cdot\xi
=
\min_{[\psi]\in\mathcal W_s}
\int_{Y_1}
A_1(y)(\xi+\nabla_y^s\psi)
\cdot(\xi+\nabla_y^s\psi)\,dy.
\]
Let $W=I_{1-s,\#}\psi$. Then $\nabla_y^s\psi=\nabla_yW$.
By Lemma~\ref{lem:quotient}, factoring out $\mathcal V_s^0$ is equivalent in the potential variable to passing from $\dot H_\#^1(Y)$ to $H_\#^1(Y_1)/\R$. This proves \eqref{eq:Ahom-classical}, whose right-hand side is independent of $s$. It also shows that the minimizers correspond: if $W_\xi$ denotes the minimizer in \eqref{eq:Ahom-classical}, then $\nabla_y^s\omega^\xi=\nabla_yW_\xi$ a.e. in $Y_1$.

Testing the $j$th cell equation with $\omega^i$ and using symmetry of $A_1$ gives $e_i\cdot A^{\rm hom}e_j=\int_{Y_1}A_1(e_j+\nabla_y^s\omega^j)\cdot(e_i+\nabla_y^s\omega^i)\,dy=e_j\cdot A^{\rm hom}e_i$, hence $A^{\rm hom}$ is symmetric. For coercivity, let $\xi\in\R^N$ satisfy $A^{\rm hom}\xi\cdot\xi=0$. By \eqref{eq:Ahom-classical} and the uniform ellipticity of $A_1$, the minimizer $W_\xi$ satisfies $\xi+\nabla_yW_\xi=0$ a.e. in $Y_1$. Regard $W_\xi$ as a periodic function on the connected open set $Y_1^\#$. Then $\nabla(W_\xi+\xi\cdot y)=0$ a.e. on $Y_1^\#$, so $W_\xi+\xi\cdot y=c$ a.e. on $Y_1^\#$ for some constant $c$. Since $Y_1^\#$ is invariant under $y\mapsto y+e_j$ and $W_\xi(y+e_j)=W_\xi(y)$ for a.e. $y\in Y_1^\#$, we get $c=W_\xi(y)+\xi\cdot y+\xi_j=c+\xi_j$, hence $\xi_j=0$ for $j=1,\dots,N$. Thus $A^{\rm hom}\xi\cdot\xi>0$ for $\xi\ne0$, and \eqref{eq:Ahom-coercive} holds with $c_{\rm hom}=\min_{|\xi|=1}A^{\rm hom}\xi\cdot\xi>0$.
\end{proof}

By \eqref{eq:Ahom-classical}, $A^{\rm hom}$ is the classical homogenized tensor of the perforated stiff phase with homogeneous Neumann conditions on the inclusions \cite{Allaire1992}.

\subsection{Reduced homogenized problem}
\label{subsec:reduced-limit}

Using \eqref{eq:u1-representation} in \eqref{eq:three-field} eliminates the stiff corrector. We first record an estimate that is also used in Section~\ref{sec:resolvent}.

\begin{lemma}
\label{lem:components}
Let $u\in L^2(\Omega)$ and $v\in L^2(\Omega\times Y)$ with $\int_Yv(x,y)\,dy=0$ for a.e. $x$. Then
\begin{equation}
\|u\|_{L^2(\Omega)}+
\|v\|_{L^2(\Omega\times Y)}
\le C\|u+v\|_{L^2_\rho(\Omega\times Y)},
\label{eq:limit-components-control}
\end{equation}
with $C$ depending only on $\rho_*$ and $\rho^*$.
\end{lemma}

\begin{proof}
Since $v$ has zero cell average, $u(x)=\int_Y(u+v)(x,y)\,dy$, and weighted Cauchy--Schwarz gives
\[
|u(x)|^2
\le
\left(\int_Y\rho(y)|u+v|^2\,dy\right)
\left(\int_Y\rho(y)^{-1}\,dy\right).
\]
Integration in $x$ bounds $\|u\|_{L^2(\Omega)}$. The bound for $v=(u+v)-u$ follows from the equivalence of the weighted and unweighted $L^2$ norms.
\end{proof}

\begin{proposition}
\label{prop:reduced}
In the setting of Section~\ref{subsec:three-field}, the whole family satisfies $u_\eps\twoweak u+v$, together with the gradient limits of Theorem~\ref{thm:intro-compact} with $[u_1]$ given by \eqref{eq:u1-representation}, where $(u,v)\in H^s_0(\Omega)\times L^2(\Omega;\mathcal V_s^0)$ is the unique solution of
\begin{align}
&\int_\Omega A^{\rm hom}\nabla^su\cdot\nabla^s\varphi\,dx
+\int_{\R^N\setminus\Omega}A_{\rm ext}\nabla^su\cdot\nabla^s\varphi\,dx
+\int_{\Omega\times Y_0}A_0\nabla_y^sv\cdot\nabla_y^sz\,dx\,dy
\notag\\
&+\int_{\Omega\times Y}\rho\,(u+v)(\varphi+z)\,dx\,dy
=\int_{\Omega\times Y}\rho\,G(\varphi+z)\,dx\,dy
\label{eq:reduced-general}
\end{align}
for all $(\varphi,z)\in H^s_0(\Omega)\times L^2(\Omega;\mathcal V_s^0)$.
\end{proposition}

\begin{proof}
Let $(u,v,[u_1])$ be a limit point as in Proposition~\ref{prop:three-field}. By \eqref{eq:u1-representation} and \eqref{eq:Ahom-def}, $\int_{Y_1}A_1(\nabla^su+\nabla_y^su_1)\,dy=A^{\rm hom}\nabla^su$, so \eqref{eq:three-field} with $\varphi_1=0$ gives \eqref{eq:reduced-general}. The bilinear form in \eqref{eq:reduced-general} is continuous on $H^s_0(\Omega)\times L^2(\Omega;\mathcal V_s^0)$. For coercivity, Lemma~\ref{lem:components} shows that the mass term controls $\|u\|_{L^2(\Omega)}^2+\|v\|_{L^2(\Omega\times Y)}^2$. The soft energy controls $\|\nabla_y^sv\|^2_{L^2(\Omega\times Y)}$ because $\nabla_y^sv=0$ in $Y_1$, and the periodic fractional Poincar\'e inequality of Section~\ref{subsec:periodic-fractional} then controls $\|v\|_{L^2(\Omega;H^s_\#(Y))}$. Finally, \eqref{eq:Ahom-coercive} and the ellipticity of $A_{\rm ext}$ control $\|\nabla^su\|_{L^2(\R^N)}$, hence $\|u\|_{H^s(\R^N)}$ by \eqref{eq:Hs-riesz-norm}. By Lax--Milgram, \eqref{eq:reduced-general} has a unique solution, and \eqref{eq:u1-representation} fixes the corrector class. Every subsequence has, by Theorem~\ref{thm:intro-compact}, a further subsequence converging to this unique solution of \eqref{eq:reduced-general}; hence the whole family converges.
\end{proof}

\begin{proof}[\normalfont\bfseries Proof of Theorem~\ref{thm:intro-hom}]
The properties of $A^{\rm hom}$ are Proposition~\ref{prop:Ahom-classical}. Problem \eqref{eq:intro-micro} is \eqref{eq:general-micro} with $g_\eps=f/\rho^\eps$. Since $\rho^{-1}\in L_\#^\infty(Y)$, Proposition~\ref{prop:twoscale}(iv) gives $g_\eps=(\rho^{-1})^\eps f\twostrong f(x)/\rho(y)$. Since $z$ has zero cell average,
\[
\int_{\Omega\times Y}\rho(y)\frac{f(x)}{\rho(y)}(\varphi+z)\,dx\,dy=\int_\Omega f\varphi\,dx,
\]
so \eqref{eq:reduced-general} becomes \eqref{eq:homogenized-problem}, and Proposition~\ref{prop:reduced} gives the claim.
\end{proof}

\section{Strong two-scale resolvent convergence}
\label{sec:resolvent}

The variational limit also admits an operator formulation. We introduce the microscopic and limit operators in Section~\ref{subsec:operators} and prove Theorem~\ref{thm:intro-resolvent} in Section~\ref{subsec:strong-resolvent}. Strong two-scale resolvent convergence is understood in Zhikov's sense \cite[Section~7]{Zhikov2000}, with the microscopic Hilbert spaces varying with $\eps$ and the limit posed on the enlarged two-scale space; unlike there, the two-scale limit of the data need not belong to the limit space, and it is projected onto it by $\mathcal P_\rho$.

\subsection{Microscopic and limit operators}
\label{subsec:operators}

Equip $L^2(\Omega)$ with the weighted scalar product $(\cdot,\cdot)_{\rho,\eps}$ introduced before Theorem~\ref{thm:intro-resolvent}. For fixed $\eps>0$, boundedness and ellipticity give
\[
c_\eps\|u\|_{H^s(\R^N)}^2
\le
\mathfrak a_\eps(u,u)+\|u\|_{\rho,\eps}^2
\le
C_\eps\|u\|_{H^s(\R^N)}^2,
\qquad u\in H^s_0(\Omega),
\]
with $c_\eps,C_\eps>0$. Since $H^s_0(\Omega)$ is closed in $H^s(\R^N)$ and contains the dense subspace $C_c^\infty(\Omega)$ of $L^2_{\rho^\eps}(\Omega)$, the nonnegative form $\mathfrak a_\eps$ is closed and densely defined. Its symmetry therefore yields, by the representation theorem for closed forms, a nonnegative self-adjoint operator $\mathscr A_\eps$ in $L^2_{\rho^\eps}(\Omega)$.

Recall from Section~\ref{subsec:intro-main} that $\mathcal H_s$ is the closure of $\mathcal V_s^0$ in $L^2_\rho(Y)$, with scalar product $(v,z)_\rho=\int_Y\rho v\overline z\,dy$. Every element of $\mathcal H_s$ has zero cell average because $\rho$ is bounded above and below and the mean functional is continuous in $L_\rho^2(Y)$. In fact, $\mathcal H_s=(-\Delta_\#)^{(1-s)/2}\widetilde H^{1-s}(Y_0)$, where $\widetilde H^{1-s}(Y_0)$ denotes the closure of $H_0^1(Y_0)$ in $H_\#^{1-s}(Y)$. Indeed, every $p\in\widetilde H^{1-s}(Y_0)$ vanishes on $Y_1$, so $|\widehat p(0)|^2\le|Y_0|\,\|p\|_{L^2(Y)}^2$ and hence
\[
|Y_1|\,\|p\|_{L^2(Y)}^2\le\sum_{k\ne0}|\widehat p(k)|^2\le(2\pi)^{-2(1-s)}\bigl\|(-\Delta_\#)^{(1-s)/2}p\bigr\|_{L^2(Y)}^2.
\]
Thus $(-\Delta_\#)^{(1-s)/2}$ is bounded below on $\widetilde H^{1-s}(Y_0)$ for the $H_\#^{1-s}$ norm, its image is closed in $L^2(Y)$, and this image contains $\mathcal V_s^0$ as a dense subset; since the weighted and unweighted norms are equivalent, the claim follows. This description of $\mathcal H_s$ is used in Section~\ref{sec:other-contrasts}. Define
\[
\mathbb H_s
=
\left\{
U(x,y)=u(x)+v(x,y):
 u\in L^2(\Omega),\
 v\in L^2(\Omega;\mathcal H_s)
\right\}
\]
with the scalar product of $L_\rho^2(\Omega\times Y)$: for $U,\Phi\in L^2_\rho(\Omega\times Y)$, $(U(x),\Phi(x))_\rho$ denotes the scalar product in $L^2_\rho(Y)$ of $U(x,\cdot)$ and $\Phi(x,\cdot)$, and $(U,\Phi)_\rho=\int_\Omega(U(x),\Phi(x))_\rho\,dx$, with norm $\|\cdot\|_\rho$. The decomposition $U=u+v$ is unique because $v$ has zero cell average. To see that $\mathbb H_s$ is closed, let $U_n=u_n+v_n\to U$ in $L_\rho^2(\Omega\times Y)$. Since the cell-average map is continuous, $u_n=\int_YU_n\,dy\to u:=\int_YU\,dy$ in $L^2(\Omega)$; hence $v_n=U_n-u_n\to U-u$ in $L_\rho^2(\Omega\times Y)$. The closedness of $\mathcal H_s$ then gives $U-u\in L^2(\Omega;\mathcal H_s)$, so $U\in\mathbb H_s$.

The energy space is
\[
\mathbb V_s
=
\left\{
 u+v\in\mathbb H_s:
 u\in H^s_0(\Omega),\
 v\in L^2(\Omega;\mathcal V_s^0)
\right\}.
\]
By density of $H^s_0(\Omega)$ in $L^2(\Omega)$ and of $\mathcal V_s^0$ in $\mathcal H_s$,
\[
\mathbb H_s=\overline{\mathbb V_s}^{\,L_\rho^2(\Omega\times Y)}.
\]
For $U=u+v$ and $\Phi=\varphi+z$, set
\[
\mathfrak a_s^{\rm lim}(U,\Phi)
=\int_\Omega A^{\rm hom}\nabla^su\cdot\nabla^s\overline\varphi\,dx
+\int_{\Omega\times Y_0}A_0\nabla_y^sv\cdot\nabla_y^s\overline z\,dx\,dy
+\int_{\R^N\setminus\Omega}A_{\rm ext}\nabla^su\cdot\nabla^s\overline\varphi\,dx.
\]

\begin{lemma}
\label{lem:limit-form-closed}
The form $\mathfrak a_s^{\rm lim}$ with domain $\mathbb V_s$ is densely defined, nonnegative, symmetric and closed in $\mathbb H_s$.
\end{lemma}

\begin{proof}
By Lemma~\ref{lem:components}, \eqref{eq:limit-components-control} holds on $\mathbb H_s$. Let $U_n=u_n+v_n$ be Cauchy for the form norm
\[
\|U\|_\rho^2+\mathfrak a_s^{\rm lim}(U,U).
\]
By the coercivity estimates in the proof of Proposition~\ref{prop:reduced}, $(u_n)$ is Cauchy in $H^s(\R^N)$ and $(v_n)$ is Cauchy in $L^2(\Omega;H_\#^s(Y))$. Since $H^s_0(\Omega)$ is closed in $H^s(\R^N)$ and $\mathcal V_s^0$ is closed in $H_\#^s(Y)$ (by Theorem~\ref{thm:intro-soft} it is the isometric image of $H_0^1(Y_0)$ for the norm $\|\nabla_y^s\cdot\|_{L^2(Y)}$, which is equivalent to the $H_\#^s$ norm on zero-mean functions), the limits satisfy $u\in H^s_0(\Omega)$ and $v\in L^2(\Omega;\mathcal V_s^0)$, with convergence in the form norm. Thus $U=u+v\in\mathbb V_s$ and the form is closed.

Density follows by approximating the macroscopic $L^2(\Omega)$ component by functions in $C_c^\infty(\Omega)\subset H^s_0(\Omega)$ and the microscopic component in $L^2(\Omega;\mathcal H_s)$ by finite sums $\eta(x)z(y)$ with $\eta\in C_c^\infty(\Omega)$ and $z\in\mathcal V_s^0$, using the definition of $\mathcal H_s$ as the $L_\rho^2$ closure of $\mathcal V_s^0$. Symmetry and nonnegativity follow from the symmetry and ellipticity of $A_0$ and $A_{\rm ext}$ and from Proposition~\ref{prop:Ahom-classical}.
\end{proof}

Lemma~\ref{lem:limit-form-closed} therefore defines a nonnegative self-adjoint operator $\mathscr A_s^{\rm lim}$ in $\mathbb H_s$. Recall that $\mathcal P_\rho$ denotes the orthogonal projection of $L_\rho^2(\Omega\times Y)$ onto $\mathbb H_s$.

\subsection{Resolvent theorem and energy convergence}
\label{subsec:strong-resolvent}

\begin{proof}[\normalfont\bfseries Proof of Theorem~\ref{thm:intro-resolvent}]
The resolvent equation is
\begin{equation}
\mathfrak a_\eps(u_\eps,\varphi)
+
(u_\eps,\varphi)_{\rho,\eps}
=
(g_\eps,\varphi)_{\rho,\eps}
\qquad
\forall\varphi\in H^s_0(\Omega),
\label{eq:micro-resolvent}
\end{equation}
that is, \eqref{eq:general-micro}. Since $A_0$, $A_1$, $A_{\rm ext}^\eps$ and $\rho$ are real, $\operatorname{Re}u_\eps$ and $\operatorname{Im}u_\eps$ solve \eqref{eq:general-micro} with data $\operatorname{Re}g_\eps$ and $\operatorname{Im}g_\eps$, which converge weakly two-scale to $\operatorname{Re}G$ and $\operatorname{Im}G$; the results of Section~\ref{sec:homogenization} therefore apply to both parts, and by linearity to $u_\eps$. Since $g_\eps\twostrong G$, Proposition~\ref{prop:reduced} shows that the whole family satisfies $u_\eps\twoweak U=u+v$, with the gradient limits of Theorem~\ref{thm:intro-compact}, and that \eqref{eq:reduced-general} holds. In the notation of Section~\ref{subsec:operators} this reads
\begin{equation}
\mathfrak a_s^{\rm lim}(U,\Phi)
+(U,\Phi)_\rho
=(G,\Phi)_\rho
\qquad
\forall\Phi\in\mathbb V_s.
\label{eq:limit-resolvent-variational}
\end{equation}
Since $(G,\Phi)_\rho=(\mathcal P_\rho G,\Phi)_\rho$ for $\Phi\in\mathbb H_s$, this proves the identification $U=(\mathscr A_s^{\rm lim}+I)^{-1}\mathcal P_\rho G$ in \eqref{eq:strong-resolvent-state}.

To upgrade convergence, test \eqref{eq:micro-resolvent} with $u_\eps$:
\begin{equation}
\mathfrak a_\eps(u_\eps,u_\eps)
+
\|u_\eps\|_{\rho,\eps}^2
=
(g_\eps,u_\eps)_{\rho,\eps}.
\label{eq:micro-energy-identity}
\end{equation}
By Proposition~\ref{prop:twoscale}(iv), $\rho^\eps g_\eps\twostrong\rho(y)G$, and pairing with $u_\eps$ gives
\[
(g_\eps,u_\eps)_{\rho,\eps}
=
\int_\Omega\rho^\eps g_\eps\overline{u_\eps}\,dx
\longrightarrow
\int_{\Omega\times Y}\rho(y)G\overline U\,dx\,dy
=
(G,U)_\rho.
\]
Taking $\Phi=U$ in \eqref{eq:limit-resolvent-variational},
\begin{equation}
(G,U)_\rho
=
\mathfrak a_s^{\rm lim}(U,U)
+
\|U\|_\rho^2.
\label{eq:limit-energy-identity}
\end{equation}

The weak convergences established above imply the four lower bounds below.
\begin{align}
\liminf_{\eps\to0}
\int_{\Omega_{1,\eps}}\bigl|(A_1^{1/2})^\eps\nabla^su_\eps\bigr|^2\,dx
&\ge
\int_{\Omega\times Y_1}\bigl|A_1^{1/2}(y)\gradtwo(u,u_1)\bigr|^2\,dx\,dy,
\label{eq:liminf-stiff}\\
\liminf_{\eps\to0}
\eps^{2s}\int_{\Omega_{0,\eps}}\bigl|(A_0^{1/2})^\eps\nabla^su_\eps\bigr|^2\,dx
&\ge
\int_{\Omega\times Y_0}\bigl|A_0^{1/2}(y)\nabla_y^sv\bigr|^2\,dx\,dy,
\label{eq:liminf-soft}\\
\liminf_{\eps\to0}
\int_{\R^N\setminus\Omega}A_{\rm ext}^\eps\nabla^su_\eps\cdot\nabla^s\overline{u_\eps}\,dx
&\ge
\int_{\R^N\setminus\Omega}A_{\rm ext}\nabla^su\cdot\nabla^s\overline u\,dx,
\label{eq:liminf-exterior}\\
\liminf_{\eps\to0}\|u_\eps\|_{\rho,\eps}^2
&\ge
\|U\|_\rho^2.
\label{eq:liminf-mass}
\end{align}
For \eqref{eq:liminf-mass}, Proposition~\ref{prop:twoscale}(iv) gives $\sqrt{\rho^\eps}\,u_\eps\twoweak\sqrt{\rho(y)}\,U$, so Proposition~\ref{prop:twoscale}(ii) yields the weighted lower semicontinuity.
The cell equation for $u_1$ identifies the right-hand side of \eqref{eq:liminf-stiff} with the macroscopic energy $\int_\Omega A^{\rm hom}\nabla^su\cdot\nabla^s\overline u$. Indeed, for $\xi\in\mathbb C^N$ the corrector $\omega^\xi=\sum_j\xi_j\omega^j$ satisfies $\int_{Y_1}A_1(\xi+\nabla_y^s\omega^\xi)\cdot\overline{\nabla_y^s\omega^\xi}\,dy=0$ by the cell equation, so that $\int_{Y_1}A_1(\xi+\nabla_y^s\omega^\xi)\cdot\overline{(\xi+\nabla_y^s\omega^\xi)}\,dy=A^{\rm hom}\xi\cdot\overline\xi$. By \eqref{eq:micro-energy-identity}--\eqref{eq:limit-energy-identity}, the limit of the sum of the four nonnegative microscopic terms equals the sum of the four lower bounds in \eqref{eq:liminf-stiff}--\eqref{eq:liminf-mass}. Hence each lower-semicontinuity inequality is in fact an equality. In particular, $\|u_\eps\|_{\rho,\eps} \to \|U\|_\rho$.
Thus $\sqrt{\rho^\eps}u_\eps\twostrong\sqrt{\rho}U$. Proposition~\ref{prop:twoscale}(iv), applied with $b=\rho^{-1/2}$, gives $u_\eps\twostrong U$, proving \eqref{eq:strong-resolvent-state}.

For the fluxes, Proposition~\ref{prop:twoscale}(iv) gives
\[
(A_1^{1/2})^\eps\chi_{1,\eps}\nabla^su_\eps
\twoweak
A_1^{1/2}(y)\chi_1(y)\gradtwo(u,u_1)
\]
and
\[
\eps^s(A_0^{1/2})^\eps\chi_{0,\eps}\nabla^su_\eps
\twoweak
A_0^{1/2}(y)\chi_0(y)\nabla_y^sv.
\]
Equality in \eqref{eq:liminf-stiff} and \eqref{eq:liminf-soft} is convergence of the corresponding $L^2$ norms, and therefore upgrades these two weak two-scale convergences to strong ones. Since $[u_1(x,\cdot)]=[\omega^{\nabla^su(x)}]$ by \eqref{eq:u1-representation}, Proposition~\ref{prop:Ahom-classical} gives $\chi_1\nabla_y^su_1=\chi_1\nabla_yW_{\nabla^su(x)}$, which yields \eqref{eq:stiff-flux-strong}; the soft flux gives \eqref{eq:soft-flux-strong}. Equality in \eqref{eq:liminf-exterior} and Lemma~\ref{lem:exterior} with $\xi_\eps=\xi=\overline{\nabla^su}$ give $\int_{\R^N\setminus\Omega}A_{\rm ext}^\eps\nabla^s(u_\eps-u)\cdot\nabla^s\overline{(u_\eps-u)}\,dx\to0$, hence \eqref{eq:ext-flux-strong} by ellipticity. Summing the three energy convergences yields \eqref{eq:energy-convergence}.
\end{proof}
\begin{corollary}
\label{cor:semigroup}
Under the assumptions of Theorem~\ref{thm:intro-resolvent}, for every $t>0$,
\[
e^{-t\mathscr A_\eps}g_\eps
\twostrong
e^{-t\mathscr A_s^{\rm lim}}\mathcal P_\rho G .
\]
More generally, $\Phi(\mathscr A_\eps)g_\eps\twostrong \Phi(\mathscr A_s^{\rm lim})\mathcal P_\rho G$ for every continuous $\Phi:[0,\infty)\to\mathbb C$ with $\Phi(\lambda)\to0$ as $\lambda\to\infty$.
\end{corollary}

\begin{proof}
Set $\mathcal R_\eps=(\mathscr A_\eps+I)^{-1}$ and $\mathcal R=(\mathscr A_s^{\rm lim}+I)^{-1}$. If $w_\eps\twostrong W$, then Theorem~\ref{thm:intro-resolvent} gives $\mathcal R_\eps w_\eps\twostrong \mathcal R\mathcal P_\rho W$, and $\mathcal R\mathcal P_\rho W\in\mathbb H_s$. By induction, $\mathcal R_\eps^kg_\eps\twostrong \mathcal R^k\mathcal P_\rho G$ for $k\ge1$, and by Proposition~\ref{prop:twoscale}(v) the same holds for $p(\mathcal R_\eps)$ and $p(\mathcal R)$, $p$ a polynomial with $p(0)=0$. Let $h(r)=\Phi(r^{-1}-1)$ for $r\in(0,1]$ and $h(0)=0$; then $h\in C([0,1])$ and $\Phi(\mathscr A_\eps)=h(\mathcal R_\eps)$, $\Phi(\mathscr A_s^{\rm lim})=h(\mathcal R)$. Given $\delta>0$, choose such a $p$ with $\sup_{[0,1]}|h-p|\le\delta$. By the spectral theorem, $\|h(\mathcal R_\eps)g_\eps-p(\mathcal R_\eps)g_\eps\|_{\rho,\eps}\le\delta\|g_\eps\|_{\rho,\eps}$ and $\|h(\mathcal R)\mathcal P_\rho G-p(\mathcal R)\mathcal P_\rho G\|_\rho\le\delta\|G\|_\rho$. Let $w_\eps=h(\mathcal R_\eps)g_\eps$ and $W=h(\mathcal R)\mathcal P_\rho G$. The sequence $(w_\eps)$ is bounded; if $w_\eps\twoweak W^*$ along a subsequence, then $w_\eps-p(\mathcal R_\eps)g_\eps\twoweak W^*-p(\mathcal R)\mathcal P_\rho G$, and Proposition~\ref{prop:twoscale}(ii) together with \eqref{eq:density-bounds} gives $\|W^*-W\|_{L^2(\Omega\times Y)}\le C\delta$. Hence $W^*=W$, and the whole family converges weakly two-scale to $W$. Moreover $\limsup_{\eps\to0}\|w_\eps\|_{L^2(\Omega)}\le\|W\|_{L^2(\Omega\times Y)}+C\delta$ for every $\delta>0$, so the norms converge and $w_\eps\twostrong W$. The case $\Phi(\lambda)=e^{-t\lambda}$, $t>0$, is the first assertion.
\end{proof}

For each $\eps$, let $(e^{-t\mathscr A_\eps})_{t\ge0}$ be the contraction semigroup on $L^2_{\rho^\eps}(\Omega)$ generated by $-\mathscr A_\eps$, defined by the spectral theorem, and similarly $(e^{-t\mathscr A_s^{\rm lim}})_{t\ge0}$ on $\mathbb H_s$. The function $u_\eps(t)=e^{-t\mathscr A_\eps}g_\eps$ solves $\partial_tu_\eps+\mathscr A_\eps u_\eps=0$ for $t>0$, $u_\eps(0)=g_\eps$, that is, $\rho^\eps\partial_tu_\eps-\divs(A_\eps\nabla^su_\eps)=0$ in $\Omega\times(0,\infty)$ with $u_\eps(t)=0$ in $\R^N\setminus\Omega$. By Corollary~\ref{cor:semigroup}, $u_\eps(t)\twostrong e^{-t\mathscr A_s^{\rm lim}}\mathcal P_\rho G$ for every $t>0$. The limit evolution thus starts from $\mathcal P_\rho G$ rather than from $G$, and an initial layer forms whenever $G\notin\mathbb H_s$, for instance for $G=f/\rho$ with $f\ne0$ when $\rho^{-1}-\int_Y\rho^{-1}\,dy\notin\mathcal H_s$ (Remark~\ref{rem:projection}).

\section{Spectrum of the two-scale limit operator}
\label{sec:spectral}

We analyze the spectrum of the two-scale limit operator $\mathscr A_s^{\rm lim}$. Its macro--micro structure yields a Zhikov-type reduction away from the cell spectrum (Proposition~\ref{prop:spectral-reduction}), the strict monotonicity of $\beta_s$ (Lemma~\ref{lem:beta-monotone}) and a description of the cell eigenvalues (Lemma~\ref{lem:dark-modes}). Together they prove Theorem~\ref{thm:intro-spectral}(i). The relation with the microscopic spectra is the subject of Section~\ref{sec:micro-spectra}.

\subsection{The periodic soft operator}
\label{subsec:cell-operator}

The microscopic part of $\mathscr A_s^{\rm lim}$ is governed by a cell operator acting on the soft space. On $\mathcal V_s^0$, define
\begin{equation}
\mathfrak a_{0,s}(v,z)
=
\int_{Y_0}
A_0(y)\nabla_y^sv\cdot\nabla_y^s\overline z\,dy.
\label{eq:cell-form}
\end{equation}
For $v\in\mathcal V_s^0$ one has $\nabla_y^sv=0$ in $Y_1$, and hence $\int_{Y_0}|\nabla_y^sv|^2\,dy = \int_Y|\nabla_y^sv|^2\,dy$. Since $v$ has zero cell average, the periodic fractional Poincar\'e inequality of Section~\ref{subsec:periodic-fractional} gives $\|v\|_{H_\#^s(Y)} \le C\|\nabla_y^sv\|_{L^2(Y_0)}$. Uniform ellipticity of $A_0$ therefore makes \eqref{eq:cell-form} coercive with respect to the $H_\#^s$ norm on $\mathcal V_s^0$, and the form is closed because $\mathcal V_s^0$ is closed in $H_\#^s(Y)$ (Section~\ref{subsec:operators}). Since $\mathcal V_s^0$ is dense in $\mathcal H_s$ by definition and $\mathcal V_s^0\hookrightarrow H_\#^s(Y) \hookrightarrow L^2(Y)$, with compact second embedding, \eqref{eq:cell-form} generates a positive self-adjoint operator $\mathcal A_{0,s}^0$ in $\mathcal H_s$ with compact resolvent.

Choose an $L_\rho^2(Y)$-orthonormal basis of $\mathcal H_s$ consisting of real eigenfunctions $(\phi_j)_{j\ge1}$:
\begin{equation}
\mathfrak a_{0,s}(\phi_j,z)
=
\mu_j(\phi_j,z)_\rho
\qquad
\forall z\in\mathcal V_s^0,
\label{eq:cell-eigenproblem}
\end{equation}
with
\[
0<\mu_1\le\mu_2\le\cdots,
\qquad
\mu_j\to\infty.
\]
The $\mu_j$ are called the \emph{cell eigenvalues}, and the $\phi_j$ cell eigenfunctions. Set $m_j =(1,\phi_j)_\rho = \int_Y\rho(y)\phi_j(y)\,dy$.

In terms of the Riesz potential, the cell problem takes the following form. Writing $\phi_j=(-\Delta_\#)^{(1-s)/2}w_j$ with $w_j\in H_0^1(Y_0)$, problem \eqref{eq:cell-eigenproblem} becomes
\[
\int_{Y_0}A_0(y)\nabla_yw_j\cdot\overline{\nabla_y\zeta}\,dy
=\mu_j\int_Y\rho(y)\,(-\Delta_\#)^{(1-s)/2}w_j\,\overline{(-\Delta_\#)^{(1-s)/2}\zeta}\,dy,
\]
for every $\zeta\in H_0^1(Y_0)$.

\subsection{Elimination of the microscopic field and monotonicity of \texorpdfstring{$\beta_s$}{beta\_s}}
\label{subsec:beta}

To eliminate the microscopic field, we project onto $\mathcal H_s$. Let $\Pi_s$ be the $L^2_\rho(Y)$-orthogonal projection onto $\mathcal H_s$; for $F\in L^2_\rho(\Omega\times Y)$ we use the same symbol fiberwise, $(\Pi_sF)(x,\cdot):=\Pi_s(F(x,\cdot))$ for a.e. $x\in\Omega$. Set
\[
q_s=\Pi_s1=\sum_{j=1}^\infty m_j\phi_j,
\]
so that $\int_Y\rho v\,dy=(v,q_s)_\rho$ for $v\in\mathcal H_s$. Define the macroscopic form
\begin{equation}
\mathfrak a_s^{\rm hom}(u,\varphi)
=
\int_\Omega A^{\rm hom}\nabla^su\cdot\nabla^s\overline\varphi\,dx
+
\int_{\R^N\setminus\Omega}A_{\rm ext}\nabla^su\cdot\nabla^s\overline\varphi\,dx
\label{eq:macro-form}
\end{equation}
on $H^s_0(\Omega)$ and let $\mathscr A_s^{\rm hom}$ be the associated self-adjoint operator in $L^2(\Omega)$. Since $H^s_0(\Omega)\Subset L^2(\Omega)$, $\mathscr A_s^{\rm hom}$ has compact resolvent; denote its eigenvalues by $(\nu_k)_{k\ge1}$. For $\lambda\notin\sigma(\mathcal A_{0,s}^0)$, let $\beta_s$ be the fractional Zhikov-type function \eqref{eq:intro-beta}.

\begin{proposition}
\label{prop:spectral-reduction}
Let $\lambda\in\R\setminus\sigma(\mathcal A_{0,s}^0)$, $R_\lambda=(\mathcal A_{0,s}^0-\lambda I)^{-1}$ and $F\in\mathbb H_s$. Then $U=u+v\in\mathbb V_s$ is a weak solution of $(\mathscr A_s^{\rm lim}-\lambda)U=F$ if and only if
\begin{align}
v&=\lambda uR_\lambda q_s+R_\lambda \Pi_s F,
\label{eq:reduction-cell}\\
(\mathscr A_s^{\rm hom}-\beta_s(\lambda))u&=\int_Y\rho F\,dy+\lambda(R_\lambda \Pi_s F(x),q_s)_\rho .
\label{eq:reduction-macro}
\end{align}
Consequently $\lambda\in\sigma(\mathscr A_s^{\rm lim})$ if and only if $\beta_s(\lambda)\in\sigma(\mathscr A_s^{\rm hom})$, that is, $\beta_s(\lambda)=\nu_k$ for some $k$. In that case $\lambda$ is an eigenvalue, the macroscopic component $u$ of an eigenvector is an eigenfunction of $\mathscr A_s^{\rm hom}$ with eigenvalue $\beta_s(\lambda)$, and
\begin{equation}
v(x,y)
=
\lambda u(x)
\sum_{j=1}^\infty
\frac{m_j}{\mu_j-\lambda}\phi_j(y).
\label{eq:v-spectral-expansion}
\end{equation}
\end{proposition}

\begin{proof}
The weak form of $(\mathscr A_s^{\rm lim}-\lambda)U=F$ is
\begin{equation}
\mathfrak a_s^{\rm hom}(u,\varphi)
+\int_{\Omega\times Y_0}A_0\nabla_y^sv\cdot\nabla_y^s\overline z\,dx\,dy
-\lambda\bigl(u+v,\varphi+z\bigr)_\rho
=\bigl(F,\varphi+z\bigr)_\rho
\label{eq:limit-eigenproblem}
\end{equation}
for all $\varphi+z\in\mathbb V_s$. Testing with $\varphi=0$ and $z=\eta(x)\zeta(y)$, $\eta\in C_c^\infty(\Omega)$, $\zeta$ in a countable dense subset of $\mathcal V_s^0$, and using $(1,\zeta)_\rho=(q_s,\zeta)_\rho$ gives $(\mathcal A_{0,s}^0-\lambda)v(x,\cdot)=\lambda u(x)q_s+\Pi_s F(x,\cdot)$, which is \eqref{eq:reduction-cell}. Testing with $\varphi$ and using $\int_Y\rho v\,dy=(v,q_s)_\rho$ together with $(R_\lambda q_s,q_s)_\rho=\sum_j|m_j|^2/(\mu_j-\lambda)$ gives \eqref{eq:reduction-macro}. Conversely, \eqref{eq:reduction-cell}--\eqref{eq:reduction-macro} imply \eqref{eq:limit-eigenproblem}. If $\beta_s(\lambda)\notin\sigma(\mathscr A_s^{\rm hom})$, the system \eqref{eq:reduction-cell}--\eqref{eq:reduction-macro} is uniquely solvable with a bounded solution operator, so $\lambda$ lies in the resolvent set. If $\beta_s(\lambda)=\nu_k$, take $F=0$ and an eigenfunction $u$ of $\mathscr A_s^{\rm hom}$; then \eqref{eq:reduction-cell}--\eqref{eq:reduction-macro} give the eigenvector $u+v$ with $v$ as in \eqref{eq:v-spectral-expansion}. For $F=0$ an eigenvector cannot have $u=0$, since then $v=0$ by \eqref{eq:reduction-cell}.
\end{proof}

Between consecutive cell eigenvalues, $\beta_s$ is strictly increasing.

\begin{lemma}
\label{lem:beta-monotone}
Let $r_s=\mean{\rho}-\|q_s\|_\rho^2$. Then $r_s\ge\bigl(\int_Y\rho^{-1}\,dy\bigr)^{-1}>0$, the series defining $\beta_s$ and its derivative converge locally uniformly on $\R\setminus\sigma(\mathcal A_{0,s}^0)$, and
\[
\beta_s'(\lambda)=r_s+\sum_{j=1}^\infty\frac{\mu_j^2|m_j|^2}{(\mu_j-\lambda)^2}>0 .
\]
In particular, $\beta_s$ is strictly increasing on every connected component of $\R\setminus\sigma(\mathcal A_{0,s}^0)$. Moreover, $r_s=\bigl(\int_Y\rho^{-1}\,dy\bigr)^{-1}$ if and only if $\rho^{-1}-\int_Y\rho^{-1}\,dy\in\mathcal H_s$, and then $1-q_s=r_s\rho^{-1}$.
\end{lemma}

\begin{proof}
Because $q_s$ is the weighted orthogonal projection of $1$ onto $\mathcal H_s$, $r_s=\|1-q_s\|_\rho^2$. Since $\int_Yq_s\,dy=0$ and $|Y|=1$, the Cauchy--Schwarz inequality gives $1=\int_Y(1-q_s)\,dy\le\|1-q_s\|_\rho\bigl(\int_Y\rho^{-1}dy\bigr)^{1/2}$, hence $r_s\ge\bigl(\int_Y\rho^{-1}dy\bigr)^{-1}>0$. Parseval gives $\|q_s\|_\rho^2=\sum_j|m_j|^2$. Inserting the identity $\lambda^2/(\mu_j-\lambda)=-\lambda+\lambda\mu_j/(\mu_j-\lambda)$ in \eqref{eq:intro-beta}, we obtain
\begin{equation}
\beta_s(\lambda)
=
r_s\lambda
+
\sum_{j=1}^\infty
\frac{\lambda\mu_j|m_j|^2}{\mu_j-\lambda}.
\label{eq:beta-rewrite}
\end{equation}
If $J\Subset\R\setminus\sigma(\mathcal A_{0,s}^0)$, then $\mu_j/|\mu_j-\lambda|$ is bounded uniformly in $\lambda\in J$ and $j\ge1$. Since $\sum_j|m_j|^2<\infty$, the Weierstrass test yields local uniform convergence of the series in \eqref{eq:beta-rewrite} and of its derivative away from the cell spectrum. Termwise differentiation of \eqref{eq:beta-rewrite} gives the stated formula for $\beta_s'$, which is positive since $r_s>0$.

Equality holds in the Cauchy--Schwarz inequality above if and only if $1-q_s=c\rho^{-1}$ for a constant $c$; integrating over $Y$ gives $c=(\int_Y\rho^{-1}dy)^{-1}=r_s$, so that $\rho^{-1}-\int_Y\rho^{-1}dy=-r_s^{-1}q_s\in\mathcal H_s$. Conversely, if $h=\rho^{-1}-\int_Y\rho^{-1}dy\in\mathcal H_s$, set $q=-h/\int_Y\rho^{-1}dy\in\mathcal H_s$; then $(1-q,z)_\rho=(\int_Y\rho^{-1}dy)^{-1}\int_Yz\,dy=0$ for $z\in\mathcal H_s$, so $q=q_s$ and $1-q_s$ is proportional to $\rho^{-1}$.
\end{proof}

\begin{remark}[The projection $\mathcal P_\rho$]
\label{rem:projection}
For $G\in L^2_\rho(\Omega\times Y)$,
\[
\mathcal P_\rho G=u+\Pi_s(G-u),
\qquad
u(x)=r_s^{-1}\bigl(G(x,\cdot),1-q_s\bigr)_\rho .
\]
Indeed, $G-\mathcal P_\rho G$ is $\rho$-orthogonal to $\mathbb H_s=L^2(\Omega)\oplus L^2(\Omega;\mathcal H_s)$, that is, for a.e. $x$, to the constants and to $\mathcal H_s$ in $L^2_\rho(Y)$. Writing $\mathcal P_\rho G=u+v$, the second condition gives $v=\Pi_s(G-u)=\Pi_sG-uq_s$, and the first gives $(G(x),1-q_s)_\rho=u\,(1-q_s,1)_\rho=u\,r_s$, since $(1-q_s,q_s)_\rho=0$. For $G=f/\rho$ with $f\in L^2(\Omega)$, one has $(\rho^{-1},z)_\rho=\int_Yz\,dy=0$ for $z\in\mathcal H_s$, so $\Pi_s(\rho^{-1})=0$; together with $\int_Yq_s\,dy=0$ this gives $u=f/r_s$, $v=-(f/r_s)q_s$, and
\[
\mathcal P_\rho(f/\rho)=\frac{f}{r_s}\,(1-q_s).
\]
In particular, for $f\ne0$ one has $\mathcal P_\rho(f/\rho)=f/\rho$ if and only if $1-q_s=r_s\rho^{-1}$, that is, by Lemma~\ref{lem:beta-monotone}, if and only if $\rho^{-1}-\int_Y\rho^{-1}\,dy\in\mathcal H_s$; this holds for constant $\rho$.
\end{remark}

\begin{remark}[Forces converging weakly to zero]
\label{rem:weak-loads}
Let $f_\eps(x)=f(x)b(x/\eps)$ with $f\in L^2(\Omega)\setminus\{0\}$, $b\in L^\infty_\#(Y)$ and $\int_Yb\,dy=0$, so that $f_\eps\weakto0$ weakly in $L^2(\Omega)$. The data $g_\eps=f_\eps/\rho^\eps$ converge strongly two-scale to $G=fb/\rho$ by Proposition~\ref{prop:twoscale}. Since $(b/\rho,z)_\rho=\int_Ybz\,dy$, Remark~\ref{rem:projection} shows that $\mathcal P_\rho G=0$ if and only if $\int_Ybz\,dy=0$ for every $z\in\mathcal H_s$. Hence, if $b$ is not $L^2(Y)$-orthogonal to $\mathcal H_s$, for instance if $b\in\mathcal V_s^0\cap L^\infty(Y)\setminus\{0\}$, Theorem~\ref{thm:intro-resolvent} gives $u_\eps\twostrong U\ne0$, and $\|u_\eps\|_{L^2(\Omega)}$ does not tend to zero. For a uniformly elliptic problem, a bounded sequence in $L^2(\Omega)$ converging weakly to zero converges strongly to zero in $H^{-s}(\Omega)$ by compactness, and then $u_\eps\to0$ in $H^s_0(\Omega)$, whereas in the high-contrast regime such forces can still produce a nonzero limit state.

The macroscopic part of $U=u+v$ is determined by the coupling of the scales. Let $w=(\mathcal A_{0,s}^0+I)^{-1}\Pi_s(b/\rho)\in\mathcal V_s^0$. Then $u=0$ if and only if $(w,q_s)_\rho=0$, and in that case $U=fw$. Indeed, $\Pi_s\mathcal P_\rho G=\Pi_sG$ and $\int_Y\rho\,\mathcal P_\rho G\,dy=\int_Y\rho G\,dy=0$ by Remark~\ref{rem:projection} and $\int_Yb\,dy=0$, so Proposition~\ref{prop:spectral-reduction} with $\lambda=-1$ and $F=\mathcal P_\rho G$ shows that $U=u+v$ solves \eqref{eq:reduction-cell} and \eqref{eq:reduction-macro} with $\Pi_sF=f\,\Pi_s(b/\rho)$. If $u=0$, then \eqref{eq:reduction-cell} gives $v=fw$, and \eqref{eq:reduction-macro} reduces to $f\,(w,q_s)_\rho=0$, that is, $(w,q_s)_\rho=\int_Y\rho w\,dy=0$. Conversely, if $(w,q_s)_\rho=0$, then $u=0$, $v=fw$ solves \eqref{eq:reduction-cell}--\eqref{eq:reduction-macro}, and $U=fw$ by uniqueness. If $\rho$ is constant, then $q_s=0$, so $u_\eps\weakto0$ while $\|u_\eps\|_{L^2(\Omega)}$ stays bounded away from zero. If $q_s\ne0$, then $w_0=(\mathcal A_{0,s}^0+I)^{-1}q_s$ is a nonzero element of $\mathcal H_s$ with zero mean, and $(w,q_s)_\rho=\int_Ybw_0\,dy$ by self-adjointness; every $b\in L^\infty_\#(Y)$ with $\int_Yb\,dy=0$ and $\int_Ybw_0\,dy\ne0$, for instance $b=T_M(w_0)-\int_YT_M(w_0)\,dy$ with $T_M$ the truncation at level $M$, gives $u\ne0$: a force converging weakly to zero then produces a nonzero macroscopic field.
\end{remark}

\begin{remark}[Density and coupling of the scales]
\label{rem:constant-density}
The two scales are coupled through $\beta_s$ exactly when some $m_j$ is nonzero, that is, when
\begin{equation}
\exists\,z\in\mathcal V_s^0:\qquad\int_Y\rho(y)z(y)\,dy\ne0.
\label{eq:coupling-scales}
\end{equation}
If $\rho\equiv\rho_0$, every $\phi_j$ has zero cell average, hence $m_j=0$ and $\beta_s(\lambda)=\rho_0\lambda$. The periodic macro--micro coupling then disappears: macroscopic eigenmodes may occur at a cell eigenvalue $\mu$ when $\rho_0\mu\in\sigma(\mathscr A_s^{\rm hom})$, while the two sectors remain decoupled. The criterion \eqref{eq:coupling-scales} can be made explicit. For $w\in H_0^1(Y_0)$ and $z=(-\Delta_\#)^{(1-s)/2}w$, self-adjointness of the periodic multiplier gives
\[
\int_Y\rho z\,dy=\bigl\langle(-\Delta_\#)^{(1-s)/2}\rho,\,w\bigr\rangle,
\qquad
(-\Delta_\#)^{(1-s)/2}\rho\in H^{-(1-s)}_\#(Y).
\]
By density of $C_c^\infty(Y_0)$ in $H_0^1(Y_0)$, \eqref{eq:coupling-scales} holds if and only if
\[
(-\Delta_\#)^{(1-s)/2}\rho\not\equiv0
\quad\text{in }\mathcal D'(Y_0).
\]
The criterion is nonlocal: through the kernel of the fractional Laplacian it involves the values of $\rho$ in the stiff phase. For instance, if $\rho\equiv\rho_0$ on $Y_0$ and $\rho\ge\rho_0$ with $\rho\not\equiv\rho_0$ on $Y_1$, then, for a.e. $y\in Y_0$, the singular-integral representation of the periodic fractional Laplacian, applied to the periodic extension of $\rho-\rho_0$, gives
\[
(-\Delta_\#)^{(1-s)/2}\rho(y)
=
-c_{N,1-s}\int_{\R^N}\frac{\rho(y')-\rho_0}{|y-y'|^{N+1-s}}\,dy'
<0,
\]
where $c_{N,1-s}>0$ is the constant in the singular-integral representation of $(-\Delta)^{(1-s)/2}$,
so the scales couple although the density is constant in the soft phase. In the local counterpart, written with the same zero-cell-average convention, $\int_Y\rho\,(h-\int_Yh)\,dy=\int_{Y_0}(\rho-\mean{\rho})h\,dy$, and only $\rho|_{Y_0}$ and $\mean{\rho}$ enter.
\end{remark}

For the data of Theorem~\ref{thm:intro-hom}, which do not depend on the fast variable, the microscopic field can be eliminated explicitly.

\begin{corollary}[Macroscopic data]
\label{cor:macroscopic-data}
Let $f\in L^2(\Omega)$, let $u_\eps$ solve \eqref{eq:intro-micro}, and let $(u,v)$ be the solution of \eqref{eq:homogenized-problem}. Let $R_{-1}=(\mathcal A_{0,s}^0+I)^{-1}$ and
\[
\rho_s^{\rm eff}=\mean{\rho}-(R_{-1}q_s,q_s)_\rho=-\beta_s(-1).
\]
Then $v(x,y)=-u(x)\,(R_{-1}q_s)(y)$, and $u\in H^s_0(\Omega)$ is the unique solution of
\begin{equation}
\int_\Omega A^{\rm hom}\nabla^su\cdot\nabla^s\varphi\,dx
+\int_{\R^N\setminus\Omega}A_{\rm ext}\nabla^su\cdot\nabla^s\varphi\,dx
+\rho_s^{\rm eff}\int_\Omega u\varphi\,dx=\int_\Omega f\varphi\,dx
\qquad\forall\varphi\in H^s_0(\Omega).
\label{eq:macroscopic-data}
\end{equation}
Moreover $r_s\le \rho_s^{\rm eff}\le\mean{\rho}$, and each inequality is an equality if and only if $q_s=0$. If $q_s=0$, in particular if $\rho$ is constant, then $v=0$ and $u_\eps\to u$ strongly in $L^2(\Omega)$.
\end{corollary}

\begin{proof}
Test \eqref{eq:homogenized-problem} with $\varphi=0$ and $z=\eta(x)\zeta(y)$, where $\eta\in C_c^\infty(\Omega)$ and $\zeta$ runs through a countable dense subset of $\mathcal V_s^0$. Since $\int_Y\zeta\,dy=0$, the right-hand side vanishes, and $(1,\zeta)_\rho=(q_s,\zeta)_\rho$ gives, for a.e.\ $x\in\Omega$ and every $\zeta\in\mathcal V_s^0$,
\[
\mathfrak a_{0,s}(v(x,\cdot),\zeta)+(v(x,\cdot),\zeta)_\rho=-u(x)\,(q_s,\zeta)_\rho ,
\]
that is, $v(x,\cdot)=-u(x)R_{-1}q_s$. Testing with $z=0$ and using $v(x,\cdot)\in\mathcal H_s$,
\[
\int_Y\rho\,(u+v)\,dy=\mean{\rho}u+(v(x),q_s)_\rho=\rho_s^{\rm eff}\,u ,
\]
which gives \eqref{eq:macroscopic-data}. In the eigenbasis $(\phi_j)$ one has $(R_{-1}q_s,q_s)_\rho=\sum_j|m_j|^2/(1+\mu_j)$, which lies in $[0,\|q_s\|_\rho^2/(1+\mu_1)]$ and vanishes only if $q_s=0$. Hence $r_s\le \rho_s^{\rm eff}\le\mean{\rho}$, with equality on either side only if $q_s=0$, and \eqref{eq:intro-beta} gives $\rho_s^{\rm eff}=-\beta_s(-1)$. Since $\rho_s^{\rm eff}>0$, the form in \eqref{eq:macroscopic-data} is coercive on $H^s_0(\Omega)$, so $u$ is unique.

Let $q_s=0$, so that $v=0$. As in the proof of Theorem~\ref{thm:intro-hom}, $u_\eps=(\mathscr A_\eps+I)^{-1}g_\eps$ with $g_\eps=f/\rho^\eps\twostrong f/\rho$. By Theorem~\ref{thm:intro-resolvent}, $u_\eps\twostrong U$, and $U=u+v=u$, since by Theorem~\ref{thm:intro-hom} the whole family converges weakly two-scale to $u+v$. Since $U$ does not depend on $y$, Proposition~\ref{prop:twoscale} gives $u_\eps\weakto u$ weakly in $L^2(\Omega)$ and $\|u_\eps\|_{L^2(\Omega)}\to\|u\|_{L^2(\Omega)}$, hence $u_\eps\to u$ strongly in $L^2(\Omega)$.
\end{proof}

The effective mass thus interpolates between the supercritical mass $r_s$ and the subcritical mass $\mean{\rho}$ of Proposition~\ref{prop:other-contrasts}, in agreement with the reading of these masses through $\beta_s$ in Remark~\ref{rem:contrast-beta}. For constant density the three regimes give the same limit for data independent of the fast variable, and the balanced contrast is seen only through oscillating data (Theorem~\ref{thm:intro-resolvent}) and through the spectrum (Theorem~\ref{thm:intro-spectral}). In the local model, by contrast, the soft test functions $z\in H_0^1(Y_0)$ can have nonzero mean, so that the load $f$ itself forces the soft component.

\subsection{Visible and dark modes and the periodic limit spectrum}
\label{subsec:dark-modes}

It remains to describe the cell eigenvalues themselves. A cell eigenfunction $\psi$ is called \emph{dark} if $\int_Y\rho\psi\,dy=0$ and \emph{visible} otherwise; a cell eigenvalue $\mu$ is called visible if it has a visible eigenfunction. Dark eigenfunctions correspond to the pure Bloch eigenfunctions of \cite[Section~8]{Zhikov2000}. The eigenvalues of $\mathscr A_s^{\rm lim}$ outside $\sigma(\mathcal A_{0,s}^0)$, namely the solutions of $\beta_s(\lambda)=\nu_k$ for some $k$, are called \emph{coupled eigenvalues}.

For $\mu\in\sigma(\mathcal A_{0,s}^0)$ set
\[
E_\mu=\ker(\mathcal A_{0,s}^0-\mu I),\qquad
E_\mu^0=\Bigl\{\psi\in E_\mu:\int_Y\rho\psi=0\Bigr\},\qquad
M_\mu^2=\sum_{\mu_j=\mu}|m_j|^2=\|P_{E_\mu}q_s\|_\rho^2,
\]
where $P_{E_\mu}$ is the $L_\rho^2(Y)$-orthogonal projection onto $E_\mu$, and let $R_\mu^\perp=(\mathcal A_{0,s}^0-\mu I)^{-1}$ on $E_\mu^\perp$. Thus $\mu$ is visible if and only if $M_\mu>0$, and $E_\mu^0$ is the space of dark eigenfunctions together with $0$.

\begin{lemma}
\label{lem:dark-modes}
Let $\mu\in\sigma(\mathcal A_{0,s}^0)$.
\begin{enumerate}[label=\textup{(\alph*)}]
\item If $E_\mu^0=\{0\}$, then $\dim E_\mu=1$, $M_\mu>0$,
\begin{equation}
\beta_s(\lambda)\sim\frac{\mu^2M_\mu^2}{\mu-\lambda}\qquad(\lambda\to\mu),
\label{eq:visible-pole}
\end{equation}
$\mu$ is not an eigenvalue of $\mathscr A_s^{\rm lim}$, and $\mu$ is the limit of coupled eigenvalues $\lambda_k\uparrow\mu$ with $\beta_s(\lambda_k)=\nu_k$.
\item If $E_\mu^0\ne\{0\}$, then $\mu$ is an eigenvalue of $\mathscr A_s^{\rm lim}$ of infinite multiplicity: for $\psi\in E_\mu^0$ and $\eta\in L^2(\Omega)$, $u=0$, $v=\eta\psi$ is an eigenvector. Moreover:
\begin{enumerate}[label=\textup{(b\arabic*)}]
\item if $M_\mu=0$, then $E_\mu=E_\mu^0$, $\beta_s$ extends continuously to $\mu$ by
\[
\widetilde\beta_s(\mu)=\mu\mean{\rho}+\mu^2(R_\mu^\perp q_s,q_s)_\rho,
\]
and eigenvectors with $u\ne0$ exist at $\mu$ if and only if $\widetilde\beta_s(\mu)\in\sigma(\mathscr A_s^{\rm hom})$; they have the form $v=\mu uR_\mu^\perp q_s+w$ with $w(x,\cdot)\in E_\mu$;
\item if $M_\mu>0$, then $\mu$ is also an accumulation point of coupled eigenvalues $\lambda_k\uparrow\mu$.
\end{enumerate}
\end{enumerate}
\end{lemma}

\begin{proof}
(a) The linear functional $\psi\mapsto\int_Y\rho\psi\,dy=(\psi,q_s)_\rho$ is injective on $E_\mu$, so $E_\mu$ is spanned by one eigenfunction $\psi_\mu$ and $M_\mu>0$. In \eqref{eq:intro-beta}, the terms with $\mu_j=\mu$ contribute $\lambda^2M_\mu^2/(\mu-\lambda)$ and the others are bounded near $\mu$, which gives \eqref{eq:visible-pole}. An eigenvector $u+v$ satisfies $(\mathcal A_{0,s}^0-\mu)v(x)=\mu u(x)q_s$, and the Fredholm alternative for the self-adjoint operator $\mathcal A_{0,s}^0$ with compact resolvent requires $\mu u(x)(q_s,\psi_\mu)_\rho=0$, hence $u=0$ because $\mu>0$. Then $v=\eta\psi_\mu$, and the macroscopic equation gives $\eta\int_Y\rho\psi_\mu\,dy=0$, so $\eta=0$: $\mu$ is not an eigenvalue. Let $(\mu_-,\mu)$ be the component of $\R\setminus\sigma(\mathcal A_{0,s}^0)$ to the left of $\mu$, with $\mu_-=-\infty$ if $\mu=\mu_1$. By \eqref{eq:visible-pole} and Lemma~\ref{lem:beta-monotone}, $\beta_s$ is continuous and strictly increasing on $(\mu_-,\mu)$ and tends to $+\infty$ as $\lambda\uparrow\mu$. Since $\nu_k\to\infty$, for all large $k$ the equation $\beta_s(\lambda)=\nu_k$ has a unique root $\lambda_k\in(\mu_-,\mu)$, and $\lambda_k\uparrow\mu$; by Proposition~\ref{prop:spectral-reduction} the $\lambda_k$ are eigenvalues.

(b) For $\psi\in E_\mu^0$ and $u=0$, $v=\eta\psi$, the microscopic equation holds trivially, and the macroscopic one reduces to $\eta\int_Y\rho\psi\,dy=0$.

(b1) Here $E_\mu=E_\mu^0\perp q_s$, so the microscopic equation at $\lambda=\mu$ is solvable for every $u$, with $v=\mu uR_\mu^\perp q_s+w$ and $w(x,\cdot)\in E_\mu$. Since $(w(x),q_s)_\rho=0$, the macroscopic equation becomes $\mathscr A_s^{\rm hom}u=\widetilde\beta_s(\mu)u$. Finally, $\widetilde\beta_s$ is the continuous extension of $\beta_s$ at $\mu$ because the terms with $\mu_j=\mu$ vanish.

(b2) Since $M_\mu>0$, the terms with $\mu_j=\mu$ again give the pole expansion \eqref{eq:visible-pole} as $\lambda\uparrow\mu$, and the monotonicity argument in (a) produces, for all sufficiently large $k$, a unique root $\lambda_k<\mu$ of $\beta_s(\lambda_k)=\nu_k$ with $\lambda_k\uparrow\mu$. Since $\psi\mapsto(\psi,q_s)_\rho$ is a nonzero linear form on $E_\mu$ when $M_\mu>0$, one has $\dim E_\mu^0=\dim E_\mu-1$; thus a visible cell eigenvalue is an eigenvalue of $\mathscr A_s^{\rm lim}$ if and only if it is a multiple eigenvalue of $\mathcal A_{0,s}^0$.
\end{proof}

\begin{proof}[\normalfont\bfseries Proof of Theorem~\ref{thm:intro-spectral}(i)]
Monotonicity is Lemma~\ref{lem:beta-monotone}, and away from $\sigma(\mathcal A_{0,s}^0)$, \eqref{eq:limit-spectrum-characterization} is Proposition~\ref{prop:spectral-reduction}. By Lemma~\ref{lem:dark-modes}, every $\mu\in\sigma(\mathcal A_{0,s}^0)$ belongs to the closed set $\sigma(\mathscr A_s^{\rm lim})$, and the remaining assertions are parts (a), (b) and (b2) of that lemma.
\end{proof}

\begin{remark}[Coupled eigenvalues in the spectral gaps]
\label{rem:gaps}
Lemma~\ref{lem:dark-modes} describes $\beta_s$ to the left of a visible cell eigenvalue; combining both endpoints of a gap gives a global picture. Let $(\mu',\mu'')$ be a bounded component of $\R\setminus\sigma(\mathcal A_{0,s}^0)$. If $M_{\mu'}>0$, the pole term gives $\beta_s(\lambda)\to-\infty$ as $\lambda\downarrow\mu'$, and if $M_{\mu''}>0$, then $\beta_s(\lambda)\to+\infty$ as $\lambda\uparrow\mu''$. When both endpoints are visible, the strict monotonicity of $\beta_s$ shows that each $\nu_k$ has exactly one preimage in $(\mu',\mu'')$, so the coupled eigenvalues in this gap form a sequence, indexed by $k$, which accumulates only at $\mu''$. On the unbounded component $(-\infty,\mu_1)$ one has $\beta_s(0)=0$ and $\nu_k>0$, so the coupled eigenvalues there lie in $(0,\mu_1)$.
\end{remark}

\begin{proposition}
\label{prop:limit-spectrum-structure}
\begin{enumerate}[label=\textup{(\alph*)}]
\item $\sigma_{\rm ess}(\mathscr A_s^{\rm lim})=\sigma(\mathcal A_{0,s}^0)$, and the discrete spectrum of $\mathscr A_s^{\rm lim}$ consists of the coupled eigenvalues. The multiplicity of a coupled eigenvalue $\lambda$ equals $\dim\ker(\mathscr A_s^{\rm hom}-\beta_s(\lambda))$.
\item $\sigma(\mathscr A_s^{\rm lim})$ is countable, and $\mathscr A_s^{\rm lim}$ has pure point spectrum: $\mathbb H_s$ has an orthonormal basis of eigenvectors of $\mathscr A_s^{\rm lim}$.
\item Let $(\mu',\mu'')$ be a bounded component of $\R\setminus\sigma(\mathcal A_{0,s}^0)$ with $M_{\mu'}>0$ and $M_{\mu''}>0$, and let $\lambda_0\in(\mu',\mu'')$ be the unique zero of $\beta_s$ there. Then $(\mu',\lambda_0]\cap\sigma(\mathscr A_s^{\rm lim})=\emptyset$.
\end{enumerate}
\end{proposition}

\begin{proof}
(a) Let $\lambda\notin\sigma(\mathcal A_{0,s}^0)$ be a coupled eigenvalue. By Proposition~\ref{prop:spectral-reduction} with $F=0$, the map $u\mapsto u+\lambda uR_\lambda q_s$ is a linear bijection from $\ker(\mathscr A_s^{\rm hom}-\beta_s(\lambda))$ onto $\ker(\mathscr A_s^{\rm lim}-\lambda)$; it is injective because the decomposition $U=u+v$ in $\mathbb H_s$ is unique. This gives the multiplicity, which is finite since $\mathscr A_s^{\rm hom}$ has compact resolvent. If $J$ is a compact interval in the component of $\R\setminus\sigma(\mathcal A_{0,s}^0)$ containing $\lambda$, then $\beta_s(J)$ is compact and contains finitely many $\nu_k$, so $J$ contains finitely many coupled eigenvalues by Lemma~\ref{lem:beta-monotone}; hence $\lambda$ is isolated in $\sigma(\mathscr A_s^{\rm lim})$ and belongs to the discrete spectrum. Every $\mu\in\sigma(\mathcal A_{0,s}^0)$ is, by Lemma~\ref{lem:dark-modes}, either an eigenvalue of infinite multiplicity or an accumulation point of eigenvalues, hence belongs to the essential spectrum. Together with \eqref{eq:limit-spectrum-characterization} this proves (a).

(b) By \eqref{eq:limit-spectrum-characterization} and Lemma~\ref{lem:beta-monotone}, $\sigma(\mathscr A_s^{\rm lim})$ consists of the countable set $\sigma(\mathcal A_{0,s}^0)$ and, for each $k$ and each component of $\R\setminus\sigma(\mathcal A_{0,s}^0)$, at most one solution of $\beta_s(\lambda)=\nu_k$; hence it is countable. If $E$ denotes the spectral measure of $\mathscr A_s^{\rm lim}$, countable additivity gives $I=E(\sigma(\mathscr A_s^{\rm lim}))=\sum_{\lambda\in\sigma(\mathscr A_s^{\rm lim})}E(\{\lambda\})$ strongly, and $E(\{\lambda\})$ is the orthogonal projection onto $\ker(\mathscr A_s^{\rm lim}-\lambda)$. Choosing an orthonormal basis of each kernel gives (b).

(c) By Lemma~\ref{lem:beta-monotone} and Remark~\ref{rem:gaps}, $\beta_s$ is a continuous increasing bijection of $(\mu',\mu'')$ onto $\R$, so $\lambda_0$ exists and is unique. For $\lambda\in(\mu',\lambda_0]$ one has $\beta_s(\lambda)\le0<\nu_1$, so $\lambda$ is not a coupled eigenvalue; since $\lambda\notin\sigma(\mathcal A_{0,s}^0)$, Proposition~\ref{prop:spectral-reduction} gives $\lambda\notin\sigma(\mathscr A_s^{\rm lim})$.
\end{proof}

In the local case, the corresponding structure was described by Zhikov \cite[Section~8]{Zhikov2000}.

\begin{remark}[Comparison with the local model as $s\uparrow1$]
\label{rem:noncommuting}
For every $s<1$ the soft state has zero cell average \eqref{eq:v-mean-zero}, since the soft potential is of order $\eps^{1-s}$ by \eqref{eq:z-estimates}, and the macroscopic stiffness acts on $\nabla^s$ of the full weak limit $u$ of $u_\eps$.

In the local model ($s=1$), the soft potential and the soft state coincide, $z_\eps=d_\eps$, and are of order one in $L^2$; one has $u_\eps\twoweak u_0(x)+h(x,y)$ with $u_0$ the stiff-phase limit and $h\in L^2(\Omega;H_0^1(Y_0))$, the stiffness acts on $\nabla u_0$, and Zhikov's function \cite[Section~8]{Zhikov2000}
\[
\beta_{\rm loc}(\lambda)
=
\lambda\mean{\rho}
+
\lambda^2\sum_j\frac{\bigl(\int_{Y_0}\rho\,\phi_j^{\rm loc}\,dy\bigr)^2}{\mu_j^{\rm loc}-\lambda},
\]
built on the weighted Dirichlet eigenpairs $(\mu_j^{\rm loc},\phi_j^{\rm loc})$ of the inclusion, is resonant even for constant density, since the first Dirichlet eigenfunction has nonzero mean. By contrast, for constant density and every $s<1$, Remark~\ref{rem:constant-density} gives $\beta_s(\lambda)=\rho_0\lambda$. Hence the formal limit $s\uparrow1$ of \eqref{eq:homogenized-problem} is not the classical double-porosity system (for the localization of Riesz fractional gradients as $s\uparrow1$ in a variational setting, see \cite{BellidoCuetoMoraCorral2021}), although the potential parametrizations of the soft states converge pointwise as $s\uparrow1$ (end of Section~\ref{subsec:soft-space}). The smallness rate $\eps^{1-s}=e^{-(1-s)|\log\eps|}$ in \eqref{eq:z-estimates} degenerates as $s\uparrow1$. At a formal level, this suggests that the fractional regime described here is separated from the local one when $(1-s)|\log\eps|\gg1$, with a crossover expected when $(1-s)|\log\eps|$ is of order one. A rigorous analysis of the joint limit $(\eps,s)\to(0,1)$ is beyond the scope of this paper.
\end{remark}

\section{Microscopic spectra: spectral inclusion, soft Bloch bands and an upper bound}
\label{sec:micro-spectra}

This section relates $\sigma(\mathscr A_s^{\rm lim})$ to the spectra of the microscopic operators $\mathscr A_\eps$. Strong two-scale resolvent convergence gives $\sigma(\mathscr A_s^{\rm lim})\subset\lim_{\eps\to0}\sigma(\mathscr A_\eps)$. The reverse inclusion can be strict: normalized eigenfunctions may have vanishing periodic two-scale limits, as emphasized by Zhikov \cite[Section~8]{Zhikov2000}. Here quasi-periodic soft fibers with nonzero quasi-momentum generate soft Bloch bands contained in the spectral limit set (Section~\ref{subsec:bloch}); Section~\ref{subsec:nondegenerate} shows that the first band is nondegenerate near the local limit, and Section~\ref{subsec:band-all-s} that some band is nondegenerate for every $s$ when the density does not couple the scales. Section~\ref{subsec:upper-bound} shows that the spectral limit set contains nothing else, apart from limits of eigenvalues whose eigenfunctions concentrate at $\partial\Omega$, and that this concentration takes place in boundary layers of every width $h\gg\eps^{1-s}$.

\subsection{Spectral inclusion}
\label{subsec:spectral-inclusion}

The inclusion follows from Theorem~\ref{thm:intro-resolvent} and the self-adjointness of the resolvents in the weighted spaces. As observed in \cite[Section~8]{Zhikov2000}, strong two-scale resolvent convergence yields the first half of Hausdorff convergence of spectra, but not the second.

\begin{proof}[\normalfont\bfseries Proof of Theorem~\ref{thm:intro-spectral}(ii)]
Let $\lambda\in\sigma(\mathscr A_s^{\rm lim})$, $\varpi=(1+\lambda)^{-1}$ and $0<\delta<\varpi/4$. Set $\mathscr R=(\mathscr A_s^{\rm lim}+I)^{-1}$ and $\mathscr R_\eps=(\mathscr A_\eps+I)^{-1}$. By the spectral mapping theorem $\varpi\in\sigma(\mathscr R)$, and since $\mathscr R$ is self-adjoint there is $F\in\mathbb H_s$ with $\|F\|_\rho=1$ and $\|\mathscr RF-\varpi F\|_\rho\le\delta$. By Proposition~\ref{prop:twoscale}(v), there are $g_\eps\in L^2(\Omega)$ with $g_\eps\twostrong F$. Since $\mathcal P_\rho F=F$, Theorem~\ref{thm:intro-resolvent} gives $\mathscr R_\eps g_\eps\twostrong\mathscr RF$, hence $\mathscr R_\eps g_\eps-\varpi g_\eps\twostrong\mathscr RF-\varpi F$. By Proposition~\ref{prop:twoscale}(iii)--(iv), multiplication by $(\rho^\eps)^{1/2}$ preserves strong two-scale convergence, so
\[
\frac{\|(\mathscr R_\eps-\varpi)g_\eps\|_{\rho,\eps}}{\|g_\eps\|_{\rho,\eps}}\longrightarrow\|\mathscr RF-\varpi F\|_\rho\le\delta.
\]
As $\mathscr R_\eps$ is self-adjoint in $L^2_{\rho^\eps}(\Omega)$, for small $\eps$ there is $\varpi_\eps\in\sigma(\mathscr R_\eps)$ with $|\varpi_\eps-\varpi|\le2\delta$. Then $\varpi_\eps\ge \varpi/2>0$, so $\varpi_\eps=(1+t_\eps)^{-1}$ with $t_\eps\in\sigma(\mathscr A_\eps)$ and $1+t_\eps\le2(1+\lambda)$. Consequently
\[
|t_\eps-\lambda|=(1+t_\eps)(1+\lambda)|\varpi_\eps-\varpi|\le4(1+\lambda)^2\delta .
\]
Thus $\limsup_{\eps\to0}\dist(\lambda,\sigma(\mathscr A_\eps))\le4(1+\lambda)^2\delta$ for every small $\delta>0$.
\end{proof}

\subsection{Quasi-periodic soft fibers and Bloch bands}
\label{subsec:bloch}

The soft Bloch bands arise from the quasi-periodic soft fibers. We first introduce the quasi-periodic objects and the Gelfand transform. Sums over $k$ range over $\Z^N$ unless stated otherwise. For $\theta\in\R^N$, a function $v\in L^2_{\rm loc}(\R^N)$ is called $\theta$-quasi-periodic if $v(y+k)=e^{i\theta\cdot k}v(y)$ for all $k\in\Z^N$. Such a function has the expansion
\[
v(y)=\sum_{k\in\Z^N}\widehat v(k)e^{i(2\pi k+\theta)\cdot y},
\qquad
\widehat v(k)=\int_Yv(y)e^{-i(2\pi k+\theta)\cdot y}\,dy,
\qquad
\int_Y|v|^2\,dy=\sum_k|\widehat v(k)|^2 .
\]
Equivalently, $v=e_\theta p$ with $e_\theta(y)=e^{i\theta\cdot y}$ and $p$ periodic, and $\widehat v(k)$ is the $k$th Fourier coefficient of $p$. For $\tau>0$ we let $(-\Delta_\theta)^\tau$ act on these coefficients by $\widehat v(k)\mapsto|2\pi k+\theta|^{2\tau}\widehat v(k)$, with the convention $0^{2\tau}=0$, so that $(-\Delta_0)^\tau=(-\Delta_\#)^\tau$. These objects depend only on $\theta$ modulo $2\pi\Z^N$, that is, on $\theta\in\T^N$, and we write $|\theta|_{\T}$ for the distance from $\theta$ to $2\pi\Z^N$. For $h\in L^2(Y_0)$, extended by zero to $\R^N$, let
\[
\mathcal J_\theta h(y)=\sum_{k\in\Z^N}e^{i\theta\cdot k}h(y-k)
\]
be its $\theta$-quasi-periodic extension.

We shall use the Gelfand transform; see \cite[Section~4]{Kuchment2016} for the Floquet--Gelfand transform and the associated direct integral decomposition. For $F\in L^2(\R^N)$ with compact support let
\[
(\mathcal GF)(\theta,y)=\sum_{k\in\Z^N}e^{i\theta\cdot k}F(y-k),
\qquad
\theta\in\Theta:=[-\pi,\pi)^N,\ y\in Y.
\]

\begin{lemma}
\label{lem:gelfand}
$\mathcal G$ extends to a bounded map $L^2(\R^N)\to L^2(\Theta;L^2(Y))$, $\mathcal GF(\theta,\cdot)$ is $\theta$-quasi-periodic for a.e. $\theta$, and:
\begin{enumerate}[label=\textup{(\alph*)}]
\item $\displaystyle\int_{\R^N}F\overline{H}\,dy=(2\pi)^{-N}\int_\Theta\bigl(\mathcal GF(\theta),\mathcal GH(\theta)\bigr)_{L^2(Y)}\,d\theta$;
\item $\widehat{\mathcal GF(\theta)}(k)=\widehat F(2\pi k+\theta)$, with the Fourier transform of Section~\ref{subsec:riesz-setting}; consequently, for $F\in H^{1-s}(\R^N)$,
\[
\mathcal G\bigl((-\Delta)^{(1-s)/2}F\bigr)(\theta)=(-\Delta_\theta)^{(1-s)/2}\mathcal GF(\theta).
\] Moreover $\mathcal G(\rho F)=\rho\,\mathcal GF$ for $\rho\in L^\infty_\#(Y)$;
\item if $F=\sum_kb_k(\cdot-k)$ is a finite sum with $b_k\in L^2(Y_0)$, then $\mathcal GF(\theta)=\mathcal J_\theta b(\theta)$ with $b(\theta)=\sum_ke^{-i\theta\cdot k}b_k$.
\end{enumerate}
\end{lemma}

\begin{proof}
For compactly supported $F,H$, expanding the sums and using $\int_\Theta e^{i\theta\cdot(k-m)}d\theta=(2\pi)^N\delta_{km}$ gives (a), and hence the extension to $L^2(\R^N)$. For (b),
\[
\int_Y\sum_me^{i\theta\cdot m}F(y-m)e^{-i(2\pi k+\theta)\cdot y}\,dy=\sum_m\int_{Y-m}F(y')e^{-i(2\pi k+\theta)\cdot y'}\,dy'=\widehat F(2\pi k+\theta),
\]
because $e^{-2\pi ik\cdot m}=1$; the identity for $(-\Delta)^{(1-s)/2}$ follows since its symbol is $|\xi|^{1-s}$, and $\mathcal G(\rho F)=\rho\,\mathcal GF$ follows from $\rho(y-k)=\rho(y)$. Part (c) follows from $\sum_ke^{i\theta\cdot k}\sum_mb_m(y-k-m)=\sum_je^{i\theta\cdot j}\sum_me^{-i\theta\cdot m}b_m(y-j)$.
\end{proof}

For $h,\zeta\in H_0^1(Y_0)$ define
\begin{equation}
\mathfrak e(h,\zeta)=\int_{Y_0}A_0\nabla h\cdot\nabla\overline\zeta\,dy,
\qquad
\mathfrak m_\theta(h,\zeta)=\int_Y\rho\,(-\Delta_\theta)^{(1-s)/2}\mathcal J_\theta h\;\overline{(-\Delta_\theta)^{(1-s)/2}\mathcal J_\theta\zeta}\,dy.
\label{eq:fiber-mass}
\end{equation}
The stiffness $\mathfrak e$ does not depend on $\theta$; only the mass does.

\begin{remark}[Interpretation of the fibers]
\label{rem:fibers}
For $\theta\notin2\pi\Z^N$, let $H^s_\theta$ be the space of $\theta$-quasi-periodic functions $v$ with $\sum_k(1+|2\pi k+\theta|^{2s})|\widehat v(k)|^2<\infty$, and let $\nabla^s_\theta v$ be the $\theta$-quasi-periodic field with coefficients $i(2\pi k+\theta)|2\pi k+\theta|^{s-1}\widehat v(k)$, the coefficients being those defined above. As in the proof of Theorem~\ref{thm:intro-soft},
\[
\{v\in H^s_\theta:\nabla^s_\theta v=0\ \text{in }Y_1\}=(-\Delta_\theta)^{(1-s)/2}\mathcal J_\theta H_0^1(Y_0).
\]
Indeed, the potential $W=(-\Delta_\theta)^{-(1-s)/2}v$ is $\theta$-quasi-periodic with $\nabla W=\nabla_\theta^sv=0$ on the connected set $Y_1^\#$, hence constant there, and the constant vanishes because $e^{i\theta\cdot k}\ne1$ for some $k$. Thus the $\mu_j(\theta)$ are the eigenvalues of the $\theta$-quasi-periodic soft operator. In the local case the corresponding soft states $\mathcal J_\theta h$ have disjoint supports in different cells and their mass $\int_{Y_0}\rho|h|^2\,dy$ does not depend on $\theta$; formally, \eqref{eq:fiber-mass} with $s=1$ and $\theta\notin2\pi\Z^N$ reduces to this expression, and the local bands collapse to points. For $s<1$ the soft states of different inclusions interact through their nonlocal tails, and this interaction spreads the cell eigenvalues into bands.
\end{remark}

\begin{lemma}
\label{lem:fiber-forms}
\begin{enumerate}[label=\textup{(\alph*)}]
\item For $\theta=0$ in $\T^N$, the map
\[
h\mapsto(-\Delta_\#)^{(1-s)/2}h
\]
is a bijection of $H_0^1(Y_0)$ onto $\mathcal V_s^0$ which transforms $\mathfrak e$ into $\mathfrak a_{0,s}$ and $\mathfrak m_0$ into $(\cdot,\cdot)_\rho$. Hence the eigenvalues of $\mathfrak e(h,\zeta)=\mu\,\mathfrak m_0(h,\zeta)$ are those of $\mathcal A_{0,s}^0$, with multiplicities.
\item Each $\mathfrak m_\theta$ is a bounded, positive definite Hermitian form on $H_0^1(Y_0)$, and
\begin{equation}
|\mathfrak m_\theta(h,\zeta)-\mathfrak m_{\theta'}(h,\zeta)|\le C|\theta-\theta'|_{\T}^{\,1-s}\|h\|_{H^1}\|\zeta\|_{H^1}
\qquad(\theta,\theta'\in\R^N).
\label{eq:fiber-holder}
\end{equation}
\item For every $\theta$, the problem $\mathfrak e(h,\zeta)=\mu\,\mathfrak m_\theta(h,\zeta)$ for all $\zeta\in H_0^1(Y_0)$ has a sequence of eigenvalues $0<\mu_1(\theta)\le\mu_2(\theta)\le\cdots\to\infty$, repeated with multiplicity. Each $\mu_j$ is continuous on $\T^N$, and $B_j=\mu_j(\T^N)$ is a compact interval containing $\mu_j(0)$.
\end{enumerate}
\end{lemma}

\begin{proof}
(a) For $\theta=0$, $\mathcal J_0h$ is the periodic extension of $h$, so $\mathfrak m_0(h,\zeta)=(v,z)_\rho$ with $v=(-\Delta_\#)^{(1-s)/2}h$ and $z=(-\Delta_\#)^{(1-s)/2}\zeta$, and $\mathfrak e(h,\zeta)=\mathfrak a_{0,s}(v,z)$ by \eqref{eq:soft-local-energy}. Bijectivity is Theorem~\ref{thm:intro-soft}.

(b) Write $e_\theta(y)=e^{i\theta\cdot y}$. A $\theta$-quasi-periodic function has the form $e_\theta p$ with $p$ periodic and $\widehat p(k)=\widehat{e_\theta p}(k)$, and $(-\Delta_\theta)^{(1-s)/2}(e_\theta p)=e_\theta L_\theta p$, where $L_\theta$ is the periodic multiplier with symbol $|2\pi k+\theta|^{1-s}$. Since $e_{-\theta}\mathcal J_\theta h=\mathcal J_0(e_{-\theta}h)$ and $|e_\theta|=1$,
\[
\mathfrak m_\theta(h,\zeta)=\int_Y\rho\,L_\theta\mathcal J_0(e_{-\theta}h)\;\overline{L_\theta\mathcal J_0(e_{-\theta}\zeta)}\,dy .
\]
By periodicity in $\theta$, choose representatives with $\theta\in[-\pi,\pi]^N$ and $|\theta-\theta'|=|\theta-\theta'|_{\T}$. Then the chosen representative of $\theta'$ lies in the fixed bounded set $[-3\pi,3\pi]^N$. There $\|L_\theta p\|_{L^2(Y)}\le C\|p\|_{H^1_\#(Y)}$, and the inequality $\bigl||a|^{1-s}-|b|^{1-s}\bigr|\le|a-b|^{1-s}$ gives $\|(L_\theta-L_{\theta'})p\|_{L^2(Y)}\le|\theta-\theta'|^{1-s}\|p\|_{L^2(Y)}$. Moreover $\|e_{-\theta}h-e_{-\theta'}h\|_{H^1}\le C|\theta-\theta'|\,\|h\|_{H^1}$ because $Y_0$ is bounded, and $\mathcal J_0:H_0^1(Y_0)\to H^1_\#(Y)$ is bounded. These bounds yield boundedness and \eqref{eq:fiber-holder}. If $\mathfrak m_\theta(h,h)=0$, then $L_\theta\mathcal J_0(e_{-\theta}h)=0$. For $\theta\notin2\pi\Z^N$ all symbols of $L_\theta$ are positive, so $\mathcal J_0(e_{-\theta}h)=0$ and $h=0$; for $\theta\in2\pi\Z^N$ the claim is the injectivity in Theorem~\ref{thm:intro-soft}.

(c) By Poincar\'e's inequality, $\mathfrak e$ is an equivalent scalar product on $H_0^1(Y_0)$. Since $L_\theta$ maps $H^1_\#(Y)$ continuously into $H^s_\#(Y)$, which embeds compactly into $L^2(Y)$, the operator $T_\theta$ defined by $\mathfrak e(T_\theta h,\zeta)=\mathfrak m_\theta(h,\zeta)$ is compact, self-adjoint, positive and injective on $(H_0^1(Y_0),\mathfrak e)$. Its eigenvalues $t_1(\theta)\ge t_2(\theta)\ge\cdots>0$ tend to zero, and $\mu_j(\theta)=t_j(\theta)^{-1}$. By the max--min principle,
\[
t_j(\theta)=\max_{\dim L=j}\ \min_{h\in L\setminus\{0\}}\frac{\mathfrak m_\theta(h,h)}{\mathfrak e(h,h)},
\]
so \eqref{eq:fiber-holder} gives $|t_j(\theta)-t_j(\theta')|\le C|\theta-\theta'|_{\T}^{1-s}$. Thus $t_j$ is continuous and positive on the compact torus, so $\min_{\T^N}t_j>0$. Hence $\mu_j=t_j^{-1}$ is continuous. Since $\T^N$ is compact and connected, $B_j$ is a compact interval.
\end{proof}

The proof of Theorem~\ref{thm:intro-spectral}(iii) relies on the following quasimode criterion in form sense.

\begin{lemma}
\label{lem:quasimode}
Let $\mathscr B\ge0$ be a self-adjoint operator in a Hilbert space $\mathcal H$, generated by a closed form $\mathfrak b$ with domain $\mathcal D(\mathfrak b)$, and set $\|\varphi\|_{\mathfrak b}^2=\mathfrak b(\varphi,\varphi)+\|\varphi\|^2$. Let $\mu\ge0$, $\delta>0$ and $u\in\mathcal D(\mathfrak b)$ with $\|u\|>2\delta$, and assume
\[
|\mathfrak b(u,\varphi)-\mu(u,\varphi)|\le\delta\|\varphi\|_{\mathfrak b}
\qquad\text{for all }\varphi\in\mathcal D(\mathfrak b).
\]
Then $\dist(\mu,\sigma(\mathscr B))\le(2\mu+2)^{1/2}\delta/\|u\|$.
\end{lemma}

\begin{proof}
Let $E$ be the spectral measure of $\mathscr B$ and $g(t)=(t-\mu)(t+1)^{-1/2}$; since $|g(t)|\le(\mu+1)(t+1)^{1/2}$, $g(\mathscr B)u$ is defined for $u\in\mathcal D(\mathfrak b)$. For $\varphi\in\mathcal D(\mathfrak b)$,
\[
\mathfrak b(u,\varphi)-\mu(u,\varphi)=\int_{[0,\infty)}(t-\mu)\,d(E_tu,\varphi)=\bigl(g(\mathscr B)u,(\mathscr B+I)^{1/2}\varphi\bigr).
\]
Since $(\mathscr B+I)^{1/2}$ maps $(\mathcal D(\mathfrak b),\|\cdot\|_{\mathfrak b})$ isometrically onto $\mathcal H$, the assumption gives $\|g(\mathscr B)u\|\le\delta$. Let $d=\dist(\mu,\sigma(\mathscr B))$. For $t\in\sigma(\mathscr B)$ with $t\le2\mu+1$ one has $|g(t)|\ge d(2\mu+2)^{-1/2}$, and for $t>2\mu+1$ one has $t-\mu>(t+1)/2$, hence $|g(t)|\ge1/2$. Therefore $\delta\ge\|g(\mathscr B)u\|\ge\min\{d(2\mu+2)^{-1/2},1/2\}\|u\|$. Since $\|u\|/2>\delta$, the minimum is $d(2\mu+2)^{-1/2}$, and the claim follows.
\end{proof}

\begin{proof}[\normalfont\bfseries Proof of Theorem~\ref{thm:intro-spectral}(iii)]
The properties of $\mu_j$ and $B_j$ are Lemma~\ref{lem:fiber-forms}. The set $\lim_{\eps\to0}\sigma(\mathscr A_\eps)$ is closed: if $\lambda_n\to\lambda$ and each $\lambda_n$ belongs to it, then $\limsup_{\eps\to0}\dist(\lambda,\sigma(\mathscr A_\eps))\le|\lambda-\lambda_n|$ for every $n$. Since $\mu_j$ is continuous and $\T^N\setminus\{0\}$ is dense, it suffices to show that $\mu_j(\theta_0)\in\lim_{\eps\to0}\sigma(\mathscr A_\eps)$ for $\theta_0\in\Theta\setminus\{0\}$. Fix such $\theta_0$, put $\mu=\mu_j(\theta_0)$ and $\varrho=|\theta_0|/2>0$, and note that $|\theta|_\T=|\theta|$ on $\Theta$. Let $h\in H_0^1(Y_0)$ satisfy $\mathfrak m_{\theta_0}(h,h)=1$ and
\begin{equation}
\mathfrak e(h,\zeta)=\mu\,\mathfrak m_{\theta_0}(h,\zeta)\qquad\text{for all }\zeta\in H_0^1(Y_0).
\label{eq:bloch-eigen}
\end{equation}
Below, $C$ denotes constants independent of $\eps$ and of the test function $\varphi$.

\emph{Construction of the quasimode.} Fix a real $\eta\in C_c^\infty(\Omega)$, $\eta\not\equiv0$, and open sets $\supp\eta\subset\Omega''\Subset\Omega'\Subset\Omega$. Let $a_k=\eta(\eps k)e^{i\theta_0\cdot k}$. Only finitely many $a_k$ are nonzero, and for small $\eps$ these satisfy $k\in\mathcal I_\eps$ and $\eps(k+Y)\subset\Omega''$. Set
\[
Z=\sum_ka_kh(\cdot-k),
\qquad
z_\eps(x)=\eps^{1-s}Z(x/\eps)\in H_0^1(\Omega_{0,\eps}),
\qquad
d_\eps=(-\Delta)^{(1-s)/2}z_\eps .
\]
By scaling, $d_\eps(x)=[(-\Delta)^{(1-s)/2}Z](x/\eps)$, and by Proposition~\ref{prop:potential-representation}, $\nabla^sd_\eps=\nabla z_\eps=\eps^{-s}(\nabla Z)(x/\eps)$, which vanishes outside $\Omega_{0,\eps}$. Let $\varsigma\in C^\infty(\R^N)$ satisfy $0\le\varsigma\le1$, $\varsigma=0$ on $\Omega'$ and $\varsigma=1$ on $\R^N\setminus\Omega$, and define $u_\eps=(1-\varsigma)d_\eps\in H^s_0(\Omega)$. Let $\widehat a(\theta)=\sum_ka_ke^{-i\theta\cdot k}$. Parseval gives
\begin{equation}
\eps^N\int_\Theta|\widehat a|^2\,d\theta=(2\pi)^N\eps^N\sum_k|\eta(\eps k)|^2\longrightarrow(2\pi)^N\|\eta\|_{L^2}^2 .
\label{eq:A-mass}
\end{equation}
Write $\vartheta=\theta-\theta_0$. Since $(e^{-i\vartheta_l}-1)\widehat a(\theta)=\sum_k[\eta(\eps(k-e_l))-\eta(\eps k)]e^{-i\vartheta\cdot k}$ and $|\vartheta|_\T^2\le\frac{\pi^2}{4}\sum_l|e^{-i\vartheta_l}-1|^2$, Parseval gives
\[
\eps^N\int_\Theta|\widehat a(\theta)|^2|\theta-\theta_0|_\T^2\,d\theta\le C\eps^2,
\]
and H\"older's inequality together with \eqref{eq:A-mass} yields, for $0<\gamma\le1$,
\begin{equation}
\eps^N\int_\Theta|\widehat a(\theta)|^2|\theta-\theta_0|_\T^{2\gamma}\,d\theta\le C\eps^{2\gamma}.
\label{eq:A-moment-gamma}
\end{equation}
Iterating the difference identity $M$ times in a direction $l$ for which the reduction of $\vartheta_l$ modulo $2\pi$ has modulus at least $|\vartheta|_\T/\sqrt N$, one obtains, for every $M\in\mathbb N$, with $C_M$ depending only on $M$, $\eta$ and $\varrho$,
\begin{equation}
|\widehat a(\theta)|\le C_M\eps^{M-N}\qquad\text{whenever }|\theta-\theta_0|_\T\ge\varrho.
\label{eq:A-decay}
\end{equation}

\emph{Exterior correction.} For $x\in\supp\varsigma$, $\dist(x,\supp z_\eps)\ge\dist(\Omega'',\R^N\setminus\Omega')>0$, and the singular-integral representation of $(-\Delta)^{(1-s)/2}$ gives
\[
d_\eps(x)=-c_{N,1-s}\int_{\R^N}\frac{z_\eps(x')}{|x-x'|^{N+1-s}}\,dx' ,
\]
with $c_{N,1-s}$ as in Remark~\ref{rem:constant-density}.
Since $\|z_\eps\|_{L^1}\le|\Omega|^{1/2}\|z_\eps\|_{L^2}\le C\eps^{1-s}$, it follows that $|d_\eps(x)|+|\nabla d_\eps(x)|\le C\eps^{1-s}(1+|x|)^{-N-1+s}$ on $\supp\varsigma$. Hence
\begin{equation}
\|\varsigma d_\eps\|_{H^1(\R^N)}\le C\eps^{1-s}.
\label{eq:exterior-correction}
\end{equation}

\emph{Decomposition of the test functions.} For $\varphi\in H^s_0(\Omega)$ put $\|\varphi\|_\eps^2=\mathfrak a_\eps(\varphi,\varphi)+\|\varphi\|_{\rho,\eps}^2$. As in Lemma~\ref{lem:potential-decomp}, let $\psi=I_{1-s}\varphi$, $\widetilde\psi=P_\eps(\psi|_{\mathcal D_\eps})$ and $\zeta=\psi-\widetilde\psi\in H_0^1(\Omega_{0,\eps})$, and set $\widetilde\varphi=(-\Delta)^{(1-s)/2}\widetilde\psi$ and $\varphi_d=(-\Delta)^{(1-s)/2}\zeta$, so that $\varphi=\widetilde\varphi+\varphi_d$ and $\nabla^s\varphi=\nabla\widetilde\psi+\nabla\zeta$. Lemma~\ref{lem:potential-L2} and Lemma~\ref{lem:extension}(b) give
\begin{equation}
\|\widetilde\psi\|_{H^1(\R^N)}\le C\|\varphi\|_\eps .
\label{eq:test-regular}
\end{equation}
Write
\[
\zeta(x)=\eps^{1-s}Z'(x/\eps),
\qquad
Z'=\sum_{k\in\mathcal I_\eps}\widehat\zeta_k(\cdot-k),
\qquad
\widehat\zeta_k\in H_0^1(Y_0).
\] Then $\varphi_d=[(-\Delta)^{(1-s)/2}Z'](x/\eps)$. Since $\eps^N\sum_k\|\nabla\widehat\zeta_k\|_{L^2}^2=\eps^{2s}\|\nabla\zeta\|_{L^2}^2\le C\eps^{2s}\bigl(\|\nabla^s\varphi\|^2_{L^2(\Omega_{0,\eps})}+\|\nabla\widetilde\psi\|_{L^2}^2\bigr)$, Poincar\'e's inequality in $H_0^1(Y_0)$ gives
\begin{equation}
\eps^N\sum_k\|\widehat\zeta_k\|_{H^1(Y_0)}^2\le C\|\varphi\|_\eps^2 .
\label{eq:test-soft}
\end{equation}

\emph{Estimate of the residual.} Evaluate $\mathfrak a_\eps$ by its defining formula \eqref{eq:intro-form}, which makes sense on $H^s(\R^N)$. Since $\varphi=\varphi_d+\widetilde\varphi=0$ outside $\Omega$, the two mass terms involving $d_\eps$ may be extended simultaneously from $\Omega$ to $\R^N$: their exterior contributions cancel. Moreover $\nabla^sd_\eps=0$ outside $\Omega_{0,\eps}$. Hence
\[
\mathfrak a_\eps(u_\eps,\varphi)-\mu(u_\eps,\varphi)_{\rho,\eps}=J_1+J_2+J_3+J_4,
\]
where
\begin{align*}
J_1&=\eps^{2s}\int_{\Omega_{0,\eps}}A_0^\eps\nabla^sd_\eps\cdot\overline{\nabla\zeta}\,dx-\mu\int_{\R^N}\rho^\eps d_\eps\overline{\varphi_d}\,dx,\\
J_2&=\eps^{2s}\int_{\Omega_{0,\eps}}A_0^\eps\nabla^sd_\eps\cdot\overline{\nabla\widetilde\psi}\,dx,
\qquad
J_3=-\mu\int_{\R^N}\rho^\eps d_\eps\overline{\widetilde\varphi}\,dx,\\
J_4&=-\mathfrak a_\eps(\varsigma d_\eps,\varphi)+\mu(\varsigma d_\eps,\varphi)_{\rho,\eps}.
\end{align*}

By \eqref{eq:exterior-correction} and $\|\nabla^s(\varsigma d_\eps)\|_2\le C\|\varsigma d_\eps\|_{H^1(\R^N)}$, $|J_4|\le C(1+\mu)\eps^{1-s}\|\varphi\|_\eps$. Since $\|(\nabla Z)(\cdot/\eps)\|_2^2=\eps^N\sum_k|a_k|^2\|\nabla h\|^2_{L^2}\le C$, \eqref{eq:test-regular} gives $|J_2|\le C\eps^s\|\varphi\|_\eps$.

For $J_1$, change variables $x=\eps y$. By periodicity of $A_0$, the first term equals $\eps^N\sum_ka_k\mathfrak e(h,\widehat\zeta_k)$, and the second equals $\mu\eps^N\int_{\R^N}\rho\,(-\Delta)^{(1-s)/2}Z\,\overline{(-\Delta)^{(1-s)/2}Z'}\,dy$. Let $\Xi(\theta)=\sum_ke^{-i\theta\cdot k}\widehat\zeta_k$. Parseval and Lemma~\ref{lem:gelfand}, with $\mathcal GZ(\theta)=\widehat a(\theta)\mathcal J_\theta h$ and $\mathcal GZ'(\theta)=\mathcal J_\theta\Xi(\theta)$, give
\[
J_1=\frac{\eps^N}{(2\pi)^N}\int_\Theta \widehat a(\theta)\bigl[\mathfrak e(h,\Xi(\theta))-\mu\,\mathfrak m_\theta(h,\Xi(\theta))\bigr]d\theta
=\frac{\mu\eps^N}{(2\pi)^N}\int_\Theta \widehat a(\theta)\bigl[\mathfrak m_{\theta_0}-\mathfrak m_\theta\bigr](h,\Xi(\theta))\,d\theta,
\]
where \eqref{eq:bloch-eigen} was used. By \eqref{eq:fiber-holder}, Cauchy--Schwarz, $\int_\Theta\|\Xi(\theta)\|_{H^1}^2d\theta=(2\pi)^N\sum_k\|\widehat\zeta_k\|_{H^1}^2$, \eqref{eq:A-moment-gamma} with $\gamma=1-s$, and \eqref{eq:test-soft},
\[
|J_1|\le C\mu\Bigl(\eps^N\int_\Theta|\widehat a|^2|\theta-\theta_0|_\T^{2(1-s)}d\theta\Bigr)^{1/2}\Bigl(\eps^N\sum_k\|\widehat\zeta_k\|_{H^1}^2\Bigr)^{1/2}\le C\mu\eps^{1-s}\|\varphi\|_\eps .
\]

For $J_3$ we use that $d_\eps$ oscillates at the nonzero quasi-momentum $\theta_0$, whereas $\widetilde\varphi$ is slowly varying. Let $Q=\rho(-\Delta)^{(1-s)/2}Z$, so that $\rho^\eps d_\eps=Q(\cdot/\eps)$. Plancherel and $|\nabla^s\widetilde\varphi|=|\nabla\widetilde\psi|$ give
\[
|J_3|\le C\mu\,\bigl\||\xi|^{-s}\widehat{\rho^\eps d_\eps}\bigr\|_{L^2}\|\nabla\widetilde\psi\|_{L^2},
\qquad
\bigl\||\xi|^{-s}\widehat{\rho^\eps d_\eps}\bigr\|_{L^2}^2=\eps^{N+2s}\int_{\R^N}|\xi|^{-2s}|\widehat Q(\xi)|^2d\xi .
\]
Since $|2\pi k+\theta|\ge|\theta|$ for $\theta\in\Theta$, Lemma~\ref{lem:gelfand}(b) and $\|\mathcal GQ(\theta)\|_{L^2(Y)}^2\le\rho^*|\widehat a(\theta)|^2\mathfrak m_\theta(h,h)\le C|\widehat a(\theta)|^2$ give
\[
\int_{\R^N}|\xi|^{-2s}|\widehat Q|^2d\xi\le\int_\Theta|\theta|^{-2s}\|\mathcal GQ(\theta)\|^2_{L^2(Y)}d\theta\le C\int_\Theta|\theta|^{-2s}|\widehat a(\theta)|^2d\theta .
\]
On $\{|\theta|\ge\varrho\}$ we use $|\theta|^{-2s}\le\varrho^{-2s}$ and \eqref{eq:A-mass}. On $\{|\theta|<\varrho\}$ we have $|\theta-\theta_0|_\T\ge\varrho$ and use \eqref{eq:A-decay} with $M=N$; here $N\ge2$ and $s<1$ imply $N>2s$, so $|\theta|^{-2s}\in L^1_{\rm loc}(\R^N)$. Hence $\eps^{N+2s}\int_\Theta|\theta|^{-2s}|\widehat a|^2d\theta\le C\eps^{2s}$, and \eqref{eq:test-regular} yields $|J_3|\le C\mu\eps^s\|\varphi\|_\eps$.

Altogether,
\[
|\mathfrak a_\eps(u_\eps,\varphi)-\mu(u_\eps,\varphi)_{\rho,\eps}|\le\delta_\eps\|\varphi\|_\eps,
\qquad
\delta_\eps=C(\eps^s+\eps^{1-s})\to0 .
\]

\emph{Lower bound and conclusion.} By Lemma~\ref{lem:gelfand},
\[
\|d_\eps\|^2_{L^2(\R^N)}
=\frac{\eps^N}{(2\pi)^N}\int_\Theta|\widehat a|^2\bigl\|(-\Delta_\theta)^{(1-s)/2}\mathcal J_\theta h\bigr\|^2_{L^2(Y)}d\theta
\ge\frac{\eps^N}{\rho^*(2\pi)^N}\int_\Theta|\widehat a|^2\mathfrak m_\theta(h,h)\,d\theta .
\]
By \eqref{eq:fiber-holder}, $\mathfrak m_\theta(h,h)\ge1-C|\theta-\theta_0|_\T^{1-s}$. Hence \eqref{eq:A-mass}, together with \eqref{eq:A-moment-gamma} for $\gamma=(1-s)/2$, yields $\liminf_{\eps\to0}\|d_\eps\|_{L^2}^2\ge\|\eta\|^2_{L^2}/\rho^*$. Together with \eqref{eq:exterior-correction},
\[
\liminf_{\eps\to0}\|u_\eps\|_{\rho,\eps}
\ge\rho_*^{1/2}\liminf_{\eps\to0}\bigl(\|d_\eps\|_{L^2(\R^N)}-\|\varsigma d_\eps\|_{L^2(\R^N)}\bigr)
\ge(\rho_*/\rho^*)^{1/2}\|\eta\|_{L^2}>0 .
\]
Lemma~\ref{lem:quasimode}, applied to $\mathscr A_\eps$ in $L^2_{\rho^\eps}(\Omega)$, gives $\dist(\mu,\sigma(\mathscr A_\eps))\le(2\mu+2)^{1/2}\delta_\eps/\|u_\eps\|_{\rho,\eps}\to0$. Since $\|u_\eps\|_{\rho,\eps}$ is bounded below, this gives the rate $\dist(\mu_j(\theta_0),\sigma(\mathscr A_\eps))\le C(\eps^s+\eps^{1-s})$ for small $\eps$, with $C$ depending on $j$, $\theta_0$ and the data.

Finally, $\sigma(\mathscr A_s^{\rm lim})$ is countable by Proposition~\ref{prop:limit-spectrum-structure}. If $\mu_j$ is not constant, $B_j$ is a nondegenerate interval contained in $\lim_{\eps\to0}\sigma(\mathscr A_\eps)$. The last sentence of Theorem~\ref{thm:intro-spectral}(iii) is proved below: the band for every $s$ in Proposition~\ref{prop:band-all-s}, and the first band near $s=1$ in Proposition~\ref{prop:nondegenerate-band}\textup{(c)}.
\end{proof}

\begin{remark}[The periodic fiber]
\label{rem:theta-zero}
Only the estimate of $J_3$ uses $\theta_0\ne0$: periodic soft states have a nonzero weak limit after multiplication by $\rho^\eps$ whenever \eqref{eq:coupling-scales} holds, and then couple to the macroscopic field through $\beta_s$. The points $\mu_j(0)$ are nevertheless recovered by continuity.
\end{remark}

\subsection{A nondegenerate band near the local limit}
\label{subsec:nondegenerate}

For an explicit class of densities and inclusion geometries, the first band is nondegenerate when $s$ is close to $1$. The proof compares the periodic fiber $\theta=0$, where the soft states keep zero cell average, with a fixed nonzero fiber, whose mass converges to $\int_{Y_0}\rho|h|^2\,dy$ as $s\uparrow1$.

To display the dependence on the fractional order, we write $\mathfrak m_{\theta,s}$ for the mass form in \eqref{eq:fiber-mass}, $\mu_{1,s}(\theta)$ for the first eigenvalue of $\mathfrak e(h,\zeta)=\mu\,\mathfrak m_{\theta,s}(h,\zeta)$, and $B_{1,s}:=\mu_{1,s}(\T^N)$. For $h\in H_0^1(Y_0)$, extended by zero to $Y$, set $c_h=\int_{Y_0}h\,dy$, and define
\[
\lambda_1^D(Y_0)
:=\min_{h\in H_0^1(Y_0)\setminus\{0\}}
\frac{\mathfrak e(h,h)}{\int_{Y_0}\rho|h|^2\,dy},
\qquad
\Lambda_1(Y_0)
:=\min_{h\in H_0^1(Y_0)\setminus\{0\}}
\frac{\mathfrak e(h,h)}
{\int_{Y}\rho\,|h-c_h|^2\,dy};
\]
thus $\lambda_1^D(Y_0)$ is the first weighted Dirichlet eigenvalue of $-\div(A_0\nabla\cdot)$ in $Y_0$.

\begin{proposition}
\label{prop:nondegenerate-band}
\begin{enumerate}[label=\textup{(\alph*)}]
\item For every fixed $\theta_*\in\T^N\setminus\{0\}$,
\begin{equation}
\mu_{1,s}(\theta_*)\longrightarrow\lambda_1^D(Y_0),
\qquad
\mu_{1,s}(0)\longrightarrow\Lambda_1(Y_0)
\qquad\text{as }s\uparrow1.
\label{eq:band-local-limits}
\end{equation}
\item If $\Lambda_1(Y_0)\ne\lambda_1^D(Y_0)$, then for every fixed $\theta_*\ne0$ there exists $s_*(\theta_*)<1$ such that $\mu_{1,s}(0)\ne\mu_{1,s}(\theta_*)$ for $s\in(s_*(\theta_*),1)$. In particular $B_{1,s}$ is nondegenerate for all such $s$, and
\[
\liminf_{s\uparrow1}\operatorname{diam}B_{1,s}
\ge \bigl|\Lambda_1(Y_0)-\lambda_1^D(Y_0)\bigr|>0.
\]
\item Assume that $\rho$ is equal to a constant $\rho_0$ on $Y_0$. If $\int_{Y_1}\rho\,dy<\rho_0(1+|Y_1|)$ and the first Dirichlet eigenvalue of $-\div(A_0\nabla\cdot)$ in $Y_0$ is simple (for instance, if $Y_0$ is connected), then $\Lambda_1(Y_0)>\lambda_1^D(Y_0)$. If $\int_{Y_1}\rho\,dy>\rho_0(1+|Y_1|)$, then $\Lambda_1(Y_0)<\lambda_1^D(Y_0)$. In both cases \textup{(b)} applies. The first condition holds, in particular, if $\rho\le\rho_0$ a.e. on $Y_1$, hence for every constant density.
\end{enumerate}
\end{proposition}

\begin{proof}
(a) For fixed $\theta_*\ne0$, let $L_{\theta_*,s}$ be the periodic multiplier with symbol $|2\pi k+\theta_*|^{1-s}$. Since the frequencies $2\pi k+\theta_*$ stay away from zero, splitting into finitely many low modes and the remaining high modes gives
\[
\sup_{k\in\Z^N}
\frac{\bigl||2\pi k+\theta_*|^{1-s}-1\bigr|}{(1+|2\pi k|^2)^{1/2}}
\longrightarrow0
\qquad(s\uparrow1).
\]
Indeed, convergence is uniform on every finite set of modes, whereas for $s\ge1/2$ and $|k|$ large the quotient is bounded by $C|k|^{-1/2}$. Hence $L_{\theta_*,s}\to I$ in operator norm from $H_\#^1(Y)$ to $L^2(Y)$. Using the representation in the proof of Lemma~\ref{lem:fiber-forms}\textup{(b)}, the boundedness of $\mathcal J_0:H_0^1(Y_0)\to H_\#^1(Y)$, $|e_{\theta_*}|=1$ and $\rho\in L^\infty$, we obtain, uniformly on bounded subsets of $H_0^1(Y_0)$,
\begin{equation}
\mathfrak m_{\theta_*,s}(h,h)\longrightarrow\int_{Y_0}\rho|h|^2\,dy.
\label{eq:mass-local-limit-nonzero}
\end{equation}
At $\theta=0$ the zero Fourier mode is annihilated for every $s<1$. If $\Pi_0p:=\int_Yp\,dy$, the same argument on the nonzero Fourier modes gives $L_{0,s}\to I-\Pi_0$ in $\mathcal L(H_\#^1(Y),L^2(Y))$. Therefore, again uniformly on bounded subsets of $H_0^1(Y_0)$,
\begin{equation}
\mathfrak m_{0,s}(h,h)
\longrightarrow
\int_Y\rho\,|h-c_h|^2\,dy.
\label{eq:mass-local-limit-zero}
\end{equation}
Both limits are positive for $h\ne0$: since $|Y|=1$ and $|c_h|^2\le|Y_0|\,\|h\|_{L^2(Y_0)}^2<\|h\|_{L^2(Y_0)}^2$,
\[
\int_Y\rho\,|h-c_h|^2\,dy\ge\rho_*\bigl(\|h\|_{L^2(Y_0)}^2-|c_h|^2\bigr)>0.
\]
The form $\mathfrak e$ is an equivalent scalar product on $H_0^1(Y_0)$, so \eqref{eq:mass-local-limit-nonzero}--\eqref{eq:mass-local-limit-zero} are uniform on the $\mathfrak e$-unit sphere, and both minima defining $\lambda_1^D(Y_0)$ and $\Lambda_1(Y_0)$ are attained by compactness. The max--min formula for the first reciprocal eigenvalue,
\[
\frac1{\mu_{1,s}(\theta)}
=\max_{h\ne0}\frac{\mathfrak m_{\theta,s}(h,h)}{\mathfrak e(h,h)},
\]
then yields \eqref{eq:band-local-limits}.

(b) This follows from \eqref{eq:band-local-limits} and the continuity of $\theta\mapsto\mu_{1,s}(\theta)$, since $B_{1,s}$ contains both $\mu_{1,s}(0)$ and $\mu_{1,s}(\theta_*)$.

(c) The forms $\mathfrak e$ and $h\mapsto\int_Y\rho|h-c_h|^2\,dy$ are real, so the minima defining $\lambda_1^D(Y_0)$ and $\Lambda_1(Y_0)$ may be computed over real functions. For real $h\in H_0^1(Y_0)$, extended by zero, $|Y|=1$ and $\rho=\rho_0$ on $Y_0$ give
\begin{equation}
\int_Y\rho\,|h-c_h|^2\,dy
=\rho_0\|h\|_{L^2(Y_0)}^2+c_h^2\Bigl(\int_{Y_1}\rho\,dy-\rho_0(1+|Y_1|)\Bigr).
\label{eq:mass-identity}
\end{equation}
Assume first $\int_{Y_1}\rho\,dy<\rho_0(1+|Y_1|)$. Then \eqref{eq:mass-identity} gives $\int_Y\rho|h-c_h|^2\,dy\le\rho_0\|h\|_{L^2(Y_0)}^2$, so $\Lambda_1(Y_0)\ge\lambda_1^D(Y_0)$. If equality held and a real $h\ne0$ minimized $\Lambda_1(Y_0)$, then
\[
\lambda_1^D(Y_0)
=\frac{\mathfrak e(h,h)}{\int_Y\rho|h-c_h|^2\,dy}
\ge\frac{\mathfrak e(h,h)}{\rho_0\|h\|_{L^2(Y_0)}^2}
\ge\lambda_1^D(Y_0),
\]
hence $c_h=0$ by \eqref{eq:mass-identity}, and $h$ is a first Dirichlet eigenfunction of $-\div(A_0\nabla\cdot)$ in $Y_0$ with weight $\rho_0$. As this eigenvalue is simple, it is attained on a single component of $Y_0$, and by \cite[Theorem~8.38]{GilbargTrudinger1983} $h$ is a multiple of an eigenfunction which is positive on that component and vanishes elsewhere. Then $c_h\ne0$, a contradiction. Hence $\Lambda_1(Y_0)>\lambda_1^D(Y_0)$.

Assume now $\int_{Y_1}\rho\,dy>\rho_0(1+|Y_1|)$. Let $Y_0'$ be a component of $Y_0$ on which $\lambda_1^D(Y_0)$ is attained, and let $h_1$ be a first Dirichlet eigenfunction in $Y_0'$, positive there by \cite[Theorem~8.38]{GilbargTrudinger1983} and extended by zero. Then $c_{h_1}>0$, and \eqref{eq:mass-identity} gives $\int_Y\rho|h_1-c_{h_1}|^2\,dy>\rho_0\|h_1\|_{L^2(Y_0)}^2$, so that
\[
\Lambda_1(Y_0)\le\frac{\mathfrak e(h_1,h_1)}{\int_Y\rho|h_1-c_{h_1}|^2\,dy}<\frac{\mathfrak e(h_1,h_1)}{\rho_0\|h_1\|_{L^2(Y_0)}^2}=\lambda_1^D(Y_0).
\]
\end{proof}

In the first case of \textup{(c)}, the simplicity assumption serves to exclude first Dirichlet eigenfunctions with zero mean; in the borderline case $\int_{Y_1}\rho\,dy=\rho_0(1+|Y_1|)$, the comparison of $\Lambda_1(Y_0)$ and $\lambda_1^D(Y_0)$ through \eqref{eq:mass-identity} is inconclusive. If $Y_0$ consists of two congruent components and $\rho$ is constant, the difference of the two first Dirichlet eigenfunctions has zero mean, so that $\Lambda_1(Y_0)=\lambda_1^D(Y_0)$, and the comparison of the two fibers in \textup{(b)} is inconclusive; Proposition~\ref{prop:band-all-s} nevertheless yields a nondegenerate band for every $s$. If $\rho\equiv\rho_0$ on $Y$, Remark~\ref{rem:constant-density} gives $\beta_s(\lambda)=\rho_0\lambda$, so $\sigma(\mathscr A_s^{\rm lim})=\sigma(\mathcal A_{0,s}^0)\cup\{\nu_k/\rho_0\}_{k\ge1}$ is an explicit countable set, whereas, by \textup{(b)}, the spectral limit set contains for $s$ close to $1$ an interval of length at least $\Lambda_1(Y_0)-\lambda_1^D(Y_0)-\delta$, for any prescribed $\delta>0$.

\begin{remark}[Non-uniformity of the local limit in the quasi-momentum]
\label{rem:fiber-noncommuting}
Combining Proposition~\ref{prop:nondegenerate-band} with the continuity of $\theta\mapsto\mu_{1,s}(\theta)$ for each fixed $s<1$ gives
\[
\lim_{s\uparrow1}\lim_{\theta\to0}\mu_{1,s}(\theta)
=
\Lambda_1(Y_0),
\qquad
\lim_{\substack{\theta\to0\\ \theta\ne0}}\lim_{s\uparrow1}\mu_{1,s}(\theta)
=
\lambda_1^D(Y_0).
\]
Thus, whenever $\Lambda_1(Y_0)\ne\lambda_1^D(Y_0)$, for instance under the assumptions of Proposition~\ref{prop:nondegenerate-band}(c), the limits $s\uparrow1$ and $\theta\to0$ do not commute, and the first band does not shrink as $s\uparrow1$, although the formal local fibers of Remark~\ref{rem:fibers} are independent of $\theta$. Under this condition the fiber-level non-commutation is rigorous; it is distinct from the comparison of the limits $\eps\to0$ and $s\uparrow1$ in Remark~\ref{rem:noncommuting}, which is formal, but it has the same structure. For the mode $k=0$ the symbol is $|\theta|^{1-s}$, so the transition is expected when $(1-s)|\log|\theta||\sim1$, the analogue of the crossover scale of Remark~\ref{rem:noncommuting}.
\end{remark}

\subsection{A nondegenerate band for every fractional order}
\label{subsec:band-all-s}

When the density does not couple the scales, a nondegenerate band exists for every $s\in(0,1)$. The mechanism is the zero Fourier mode of the quasi-periodic soft state, whose symbol $|\theta|^{1-s}$ is not smooth at $\theta=0$.

\begin{proposition}
\label{prop:band-all-s}
Let $s\in(0,1)$ and assume $q_s=0$, for instance $\rho$ constant. Let $\mu$ be an eigenvalue of $\mathcal A_{0,s}^0$, let $j$ be the smallest index with $\mu_j(0)=\mu$, and let $h\in H_0^1(Y_0)$ be real-valued, with $\mathfrak e(h,h)=1$, $c_h=\int_{Y_0}h\,dy\ne0$ and $(-\Delta_\#)^{(1-s)/2}h$ an eigenfunction of $\mathcal A_{0,s}^0$ for $\mu$. Then
\begin{equation}
\liminf_{\substack{\theta\to0\\ \theta\ne0}}\frac{\mu_j(\theta)^{-1}-\mu^{-1}}{|\theta|^{2-2s}}\ge\mean{\rho}\,c_h^2>0.
\label{eq:cusp}
\end{equation}
In particular $\mu_j(\theta)<\mu_j(0)$ for small $\theta\ne0$, and $B_j$ is nondegenerate. Such $\mu$ and $h$ exist for every $s\in(0,1)$; consequently $\lim_{\eps\to0}\sigma(\mathscr A_\eps)$ contains a nondegenerate interval and the inclusion in Theorem~\ref{thm:intro-spectral}\textup{(ii)} is strict.
\end{proposition}

\begin{proof}
For $F\in H_0^1(Y_0)$ extended by zero, Lemma~\ref{lem:gelfand}\textup{(b)},\textup{(c)} gives $\widehat{\mathcal J_\theta F}(k)=\widehat F(2\pi k+\theta)$, hence
\[
(-\Delta_\theta)^{(1-s)/2}\mathcal J_\theta F
=e_\theta\bigl(|\theta|^{1-s}\widehat F(\theta)+N_\theta F\bigr),
\qquad
N_\theta F=\sum_{k\ne0}|2\pi k+\theta|^{1-s}\widehat F(2\pi k+\theta)e^{2\pi ik\cdot y}.
\]
For $|\theta|<\pi$ and $k\ne0$ one has $|2\pi k+\theta|\ge\pi$, so $|\partial_\theta^\alpha|2\pi k+\theta|^{1-s}|\le C|2\pi k+\theta|^{1-s}$ for $|\alpha|\le2$, while $\partial_\theta^\alpha\widehat F=\widehat{(-iy)^\alpha F}$ with $y^\alpha F\in H_0^1(Y_0)$. For $G\in H_0^1(Y_0)$, the function $\mathcal J_\theta G$ coincides with $G$ on $Y$, so $\sum_k(1+|2\pi k+\theta|^2)|\widehat G(2\pi k+\theta)|^2=\|G\|_{H^1(Y_0)}^2$; hence the tails $\sum_{|k|>K}|2\pi k+\theta|^{2-2s}|\widehat G(2\pi k+\theta)|^2$ are bounded by $CK^{-2s}\|G\|_{H^1(Y_0)}^2$, uniformly in $\theta$. Therefore the series for $N_\theta F$ and its $\theta$-derivatives up to order two converge in $L^2(Y)$ uniformly for $|\theta|<\pi$, and $\theta\mapsto N_\theta F\in L^2(Y)$ is of class $C^2$, with $N_0F=(-\Delta_\#)^{(1-s)/2}F$. If $F$ is real, $\widehat F(-\xi)=\overline{\widehat F(\xi)}$, and the change $k\mapsto-k$ gives $N_{-\theta}F=\overline{N_\theta F}$.

Since $|e_\theta|=1$, for $F,G\in H_0^1(Y_0)$,
\begin{multline*}
\mathfrak m_\theta(F,G)
=\mean{\rho}|\theta|^{2-2s}\widehat F(\theta)\overline{\widehat G(\theta)}
\\
+|\theta|^{1-s}\Bigl(\widehat F(\theta)\int_Y\rho\,\overline{N_\theta G}\,dy+\overline{\widehat G(\theta)}\int_Y\rho\,N_\theta F\,dy\Bigr)
+\int_Y\rho\,N_\theta F\,\overline{N_\theta G}\,dy .
\end{multline*}
By Remark~\ref{rem:constant-density}, $q_s=0$ means that
\[
\int_Y\rho\,(-\Delta_\#)^{(1-s)/2}F\,dy=0\qquad\text{for every }F\in H_0^1(Y_0),
\]
so $\int_Y\rho\,N_\theta F\,dy=O(|\theta|)$. For real $F$, the function $\theta\mapsto\int_Y\rho|N_\theta F|^2\,dy$ is even and of class $C^2$, hence equal to $\mathfrak m_0(F,F)+O(|\theta|^2)$; moreover $\widehat F(\theta)=c_F+O(|\theta|)$. Since $\mathfrak m_0(h,h)=\mu^{-1}\mathfrak e(h,h)=\mu^{-1}$, we obtain
\begin{equation}
\mathfrak m_\theta(h,h)=\frac1\mu+\mean{\rho}c_h^2|\theta|^{2-2s}+O(|\theta|^{2-s}),
\qquad
\mathfrak m_\theta(F,G)-\mathfrak m_0(F,G)=O(|\theta|^{\min(1,2-2s)})
\label{eq:mass-expansion}
\end{equation}
for fixed $F,G\in H_0^1(Y_0)$.

Let $h_1,\dots,h_{j-1}$ be real eigenvectors of $\mathfrak e=\mu\,\mathfrak m_0$ for $\mu_1(0),\dots,\mu_{j-1}(0)$ with $\mathfrak e(h_i,h_l)=\delta_{il}$, and let $L$ be the span of $h_1,\dots,h_{j-1},h$. Since $\mu_i(0)<\mu$ for $i<j$, the vectors $h_1,\dots,h_{j-1},h$ are $\mathfrak e$-orthonormal and $\mathfrak m_0$-orthogonal. By \eqref{eq:mass-expansion}, the Hermitian matrix of $\mathfrak m_\theta$ on $L$ in this basis has diagonal entries $1/\mu_i(0)+o(1)$, $i<j$, and $\mathfrak m_\theta(h,h)$, and off-diagonal entries $O(\delta)$, $\delta=|\theta|^{\min(1,2-2s)}$. Since $1/\mu_i(0)>1/\mu$ for $i<j$, its smallest eigenvalue is at least $\mathfrak m_\theta(h,h)-C\delta^2$, and $\delta^2=o(|\theta|^{2-2s})$ because $s<1$. The max--min formula
\[
\frac1{\mu_j(\theta)}=\max_{\dim M=j}\ \min_{F\in M\setminus\{0\}}\frac{\mathfrak m_\theta(F,F)}{\mathfrak e(F,F)}
\]
gives \eqref{eq:cusp}.

For the existence, the forms $\mathfrak e$ and $\mathfrak m_0$ are real, and $\mathfrak m_0(F,F)=0$ implies $F=0$, as in the proof of Theorem~\ref{thm:intro-soft}. Hence the real eigenvectors of $\mathfrak e=\mu\,\mathfrak m_0$ form an $\mathfrak e$-orthonormal basis of $H_0^1(Y_0)$. The functional $F\mapsto c_F$ is continuous and nonzero on $H_0^1(Y_0)$, so it does not vanish on some eigenvector $h$. The last assertions follow from Theorem~\ref{thm:intro-spectral}\textup{(iii)}.
\end{proof}

Proposition~\ref{prop:band-all-s} does not identify which band is nondegenerate: it applies to $\mu_1(0)$ only if some eigenvector for $\mu_1(0)$ has nonzero mean, which is not guaranteed, for instance when $Y_0$ consists of two congruent components and the eigenvectors for $\mu_1(0)$ are odd under their exchange.

\subsection{An upper bound and boundary concentration}
\label{subsec:upper-bound}

We now prove Theorem~\ref{thm:intro-spectral}(iv) and (v). The soft states near $\partial\Omega$ have exterior tails, so no soft operator on $\Omega$ is used. Instead, the interior part of the eigenfunctions is compared with the soft operator of the whole space, whose fibers are the forms \eqref{eq:fiber-mass}. For every $\eps>0$ the operator $\mathscr A_\eps$ has compact resolvent, since its form is equivalent to the norm of $H^s_0(\Omega)$, so $\sigma(\mathscr A_\eps)$ consists of eigenvalues.

\emph{The whole-space soft operator.} For $\eps>0$ let $\mathcal Z_\eps=H^1_0\bigl(\bigcup_{k\in\Z^N}\eps(k+Y_0)\bigr)$, extended by zero to $\R^N$. Cellwise Poincar\'e gives $\|\zeta\|_{L^2}\le C\eps\|\nabla\zeta\|_{L^2}$ on $\mathcal Z_\eps$, so $\Ds$ maps $\mathcal Z_\eps$ injectively into $H^s(\R^N)$. Let $\mathscr S_\eps$ be the self-adjoint operator, in the closure of $\Ds\mathcal Z_\eps$ in $L^2_{\rho^\eps}(\R^N)$, with scalar product $(d,d')_{\rho^\eps}=\int_{\R^N}\rho^\eps d\,\overline{d'}\,dx$, associated with the form
\[
\mathfrak s_\eps(\Ds\zeta,\Ds\xi)=\eps^{2s}\int_{\R^N}A_0^\eps\nabla\zeta\cdot\nabla\overline\xi\,dx,
\qquad \zeta,\xi\in\mathcal Z_\eps,
\]
where $A_0^\eps=A_0(\cdot/\eps)$ and $\rho^\eps=\rho(\cdot/\eps)$ on $\R^N$. The form is closed: if $\mathfrak s_\eps(\Ds(\zeta_n-\zeta_m))\to0$ and $\Ds\zeta_n\to d$ in $L^2$, then $\zeta_n\to\zeta$ in $H^1$ by Poincar\'e, and $d=\Ds\zeta$. The dilation $\zeta(x)=Z(x/\eps)$ multiplies the form and the mass by the same factor $\eps^{N+2s-2}$, so $\sigma(\mathscr S_\eps)=\sigma(\mathscr S_1)$.

\begin{lemma}
\label{lem:whole-soft}
$\sigma(\mathscr S_1)=\bigcup_{j\ge1}B_j$, and this set is closed.
\end{lemma}

\begin{proof}
Let $V=H_0^1(Y_0)$ with the scalar product $\mathfrak e$, and let $T_\theta$ be the compact operator of Lemma~\ref{lem:fiber-forms}(c), so that $\sigma(T_\theta)\setminus\{0\}=\{t_j(\theta)\}_j$ with $t_j=\mu_j^{-1}$. Since $\mathfrak e$ is equivalent to the norm of $H^1$, \eqref{eq:fiber-holder} gives $\|T_\theta-T_{\theta'}\|_{\mathcal L(V)}\le C|\theta-\theta'|_{\T}^{1-s}$.

\emph{Reduction to a fixed fiber.} Each $\zeta\in\mathcal Z_1$ is the sum $\sum_kb_k(\cdot-k)$ of its restrictions to the cells, with $b_k\in V$ and $\mathfrak s_1(\Ds\zeta,\Ds\zeta)=\sum_k\mathfrak e(b_k,b_k)$. Hence $U\colon\Ds\zeta\mapsto b$, $b(\theta)=\sum_ke^{-i\theta\cdot k}b_k$, is a unitary map from the form domain $D(\mathfrak s_1)=\Ds\mathcal Z_1$, normed by $\mathfrak s_1$, onto $\mathcal X=L^2(\Theta,(2\pi)^{-N}d\theta;V)$. For finite sums, Lemma~\ref{lem:gelfand}(a)--(c) gives
\[
\|\Ds\zeta\|_{L^2_\rho}^2=(2\pi)^{-N}\int_\Theta\mathfrak m_\theta\bigl(b(\theta),b(\theta)\bigr)\,d\theta=(\mathsf Mb,b)_{\mathcal X},
\qquad(\mathsf Mb)(\theta)=T_\theta b(\theta).
\]
Both sides are continuous on $D(\mathfrak s_1)$, since $\|\Ds\zeta\|_{L^2}\le\|\zeta\|_{L^2}^s\|\nabla\zeta\|_{L^2}^{1-s}\le C\|\nabla\zeta\|_{L^2}$ and $\|T_\theta\|$ is bounded, so the identity holds on $D(\mathfrak s_1)$. The operator $\mathsf M$ is bounded and self-adjoint on $\mathcal X$, because $\theta\mapsto T_\theta$ is norm continuous.

\emph{Spectrum of $\mathscr S_1$.} Let $\mathcal H$ be the Hilbert space of $\mathscr S_1$ and $J\colon D(\mathfrak s_1)\to\mathcal H$ the inclusion. By the last identity, $\mathfrak s_1\ge c\|\cdot\|_{L^2_\rho}^2$, so $\mathscr S_1^{-1}$ is bounded; by the Riesz representation theorem, $\mathscr S_1^{-1}=JJ^*$, where $J^*$ is the adjoint for the scalar product $\mathfrak s_1$. Moreover $J^*J=U^{-1}\mathsf MU$. Since $\sigma(JJ^*)\setminus\{0\}=\sigma(J^*J)\setminus\{0\}$,
\[
\sigma(\mathscr S_1)=\bigl\{t^{-1}:t\in\sigma(\mathsf M)\setminus\{0\}\bigr\}.
\]
We claim that $\sigma(\mathsf M)$ and the closure of $\bigcup_\theta\sigma(T_\theta)$ have the same nonzero points. If $\dist(t,\sigma(T_\theta))\ge\gamma>0$ for all $\theta$, then $\theta\mapsto(T_\theta-t)^{-1}$ is norm continuous with norm at most $\gamma^{-1}$, and multiplication by it inverts $\mathsf M-t$. Conversely, let $t\in\sigma(T_{\theta_0})\setminus\{0\}$, let $v\in V$ be a unit eigenvector, which exists since $T_{\theta_0}$ is compact, and let $b_n=\phi_nv$, where $\phi_n\ge0$ is supported in $\{|\theta-\theta_0|_{\T}<1/n\}$ and normalized in $L^2(\Theta,(2\pi)^{-N}d\theta)$. Then $\|(\mathsf M-t)b_n\|_{\mathcal X}\le Cn^{-(1-s)}$, so $t\in\sigma(\mathsf M)$; the claim follows because $\sigma(\mathsf M)$ is closed.

\emph{The bands.} For $f\in V$, H\"older's inequality on the Fourier coefficients gives $\mathfrak m_\theta(f,f)\le C\|f\|_{L^2}^{2s}\|\nabla f\|_{L^2}^{2(1-s)}$, hence $\mathfrak e(f,f)/\mathfrak m_\theta(f,f)\ge c(\|\nabla f\|/\|f\|)^{2s}$. The min-max principle gives $\mu_j(\theta)\ge c\,\lambda_j(-\Delta_{Y_0})^s$ uniformly in $\theta$, where $\lambda_j(-\Delta_{Y_0})$ are the Dirichlet eigenvalues of $-\Delta$ in $Y_0$; equivalently $t_j(\theta)\le C\lambda_j(-\Delta_{Y_0})^{-s}$. Hence, for every $a>0$, only finitely many of the compact sets $t_j(\T^N)$ meet $[a,\infty)$, and the nonzero points of the closure of $\bigcup_\theta\sigma(T_\theta)=\{0\}\cup\bigcup_jt_j(\T^N)$ lie in $\bigcup_jt_j(\T^N)$. Therefore $\sigma(\mathscr S_1)=\bigcup_j\mu_j(\T^N)=\bigcup_jB_j$. Only finitely many bands meet any bounded set, and each band is compact, so $\bigcup_jB_j$ is closed.
\end{proof}

\begin{lemma}
\label{lem:commutator-tail}
Let $\chi\in C_c^\infty(\R^N)$.
\begin{enumerate}[label=\textup{(\alph*)}]
\item $[\Ds,\chi]$ is bounded on $L^2(\R^N)$.
\item Let $g\in H^1(\R^N)$ be supported in a compact set $F$, let $\delta>0$, and let $\eta\in C^\infty(\R^N)$ have bounded gradient and equal $1$ on the $\delta$-neighborhood of $F$. Then $\|(1-\eta)\Ds g\|_{H^1}\le C(\delta,\eta)\|g\|_{L^1}$, and $\|\Ds g\|_{L^2(\{\dist(\cdot,F)\ge R\})}\le C(F)R^{-N/2-1+s}\|g\|_{L^1}$ for $R\ge1$.
\item Let $0<h\le1$ and $c_\star\ge1$. If $0\le\chi\le1$ and $h\|\nabla\chi\|_{L^\infty}\le c_\star$, then the norm of $[\Ds,\chi]$ on $L^2(\R^N)$ is at most $Ch^{-(1-s)}$. If $g\in H^1(\R^N)$ is supported in a compact set $F$, and $\eta\in C^\infty(\R^N)$ satisfies $0\le\eta\le1$, $h\|\nabla\eta\|_{L^\infty}\le c_\star$ and $\eta=1$ on the $h/8$-neighborhood of $F$, then
\[
\|(1-\eta)\Ds g\|_{L^2}\le Ch^{-(1-s)}\|g\|_{L^2},
\qquad
\|\nabla^s\bigl((1-\eta)\Ds g\bigr)\|_{L^2}\le Ch^{-1}\|g\|_{L^2}.
\]
Here $C$ depends only on $N$, $s$ and $c_\star$.
\end{enumerate}
\end{lemma}

\begin{proof}
(a) For $f\in C_c^\infty(\R^N)$, $[\Ds,\chi]f(x)=c_{N,1-s}\int(\chi(x)-\chi(y))f(y)|x-y|^{-N-1+s}\,dy$. The kernel is bounded by $C\min(|x-y|^{-N+s},|x-y|^{-N-1+s})$, which is integrable in $x-y$; the Schur test applies.
(b) For $\dist(x,F)>0$, $\Ds g(x)=-c_{N,1-s}\int_Fg(y)|x-y|^{-N-1+s}\,dy$, so $|\partial^\alpha\Ds g(x)|\le C\dist(x,F)^{-N-1+s-|\alpha|}\|g\|_{L^1}$ for $|\alpha|\le1$. These bounds are square integrable on $\{\dist(\cdot,F)\ge\delta\}$, and $1-\eta$ vanishes on the complement.
(c) The kernel of $[\Ds,\chi]$ in (a) is bounded by $Cc_\star\min(|x-y|/h,1)|x-y|^{-N-1+s}$, and $\int_{\R^N}\min(|z|/h,1)|z|^{-N-1+s}\,dz=Ch^{-(1-s)}$; the Schur test gives the first bound. If $\eta(x)<1$, then $\dist(x,F)\ge h/8$, so with $K_h(z)=|z|^{-N-1+s}\mathbf 1_{\{|z|\ge h/8\}}$ the formula in (b) gives $|(1-\eta)\Ds g|\le CK_h*|g|$. Likewise $\nabla\eta$ vanishes on the $h/8$-neighborhood of $F$, and $\nabla\bigl((1-\eta)\Ds g\bigr)=-\nabla\eta\,\Ds g+(1-\eta)\nabla\Ds g$ is bounded by $C(c_\star h^{-1}K_h+K'_h)*|g|$ with $K'_h(z)=|z|^{-N-2+s}\mathbf 1_{\{|z|\ge h/8\}}$. Since $\|K_h\|_{L^1}=Ch^{-(1-s)}$ and $\|K'_h\|_{L^1}=Ch^{-(2-s)}$, Young's inequality gives $\|f\|_{L^2}\le Ch^{-(1-s)}\|g\|_{L^2}$ and $\|\nabla f\|_{L^2}\le Ch^{-(2-s)}\|g\|_{L^2}$ for $f=(1-\eta)\Ds g$. By Plancherel and H\"older's inequality, $\|\nabla^sf\|_{L^2}\le\|f\|_{L^2}^{1-s}\|\nabla f\|_{L^2}^s$, and $(1-s)^2+s(2-s)=1$.
\end{proof}

\begin{lemma}
\label{lem:form-quasimode}
Let $T\ge0$ be self-adjoint with closed form $\mathfrak t$, let $\|d\|_{\mathfrak t}^2=\mathfrak t(d,d)+\|d\|^2$, and let $M>0$ and $\delta>0$. There is $C=C(M,\delta)$ such that, if $|\mu|\le M$, $\dist(\mu,\sigma(T))\ge\delta$, $w\in D(\mathfrak t)$ and $|\mathfrak t(w,d)-\mu(w,d)|\le\omega\|d\|_{\mathfrak t}$ for all $d\in D(\mathfrak t)$, then $\|w\|\le C\omega$.
\end{lemma}

\begin{proof}
Let $H_1=D(\mathfrak t)$ with the norm $\|\cdot\|_{\mathfrak t}$ and let $H_{-1}$ be its antidual. The functional $\ell(d)=\mathfrak t(w,d)-\mu(w,d)$ belongs to $H_{-1}$ with norm at most $\omega$. The operator $T-\mu$ extends to a bounded operator from $H_1$ to $H_{-1}$, defined by $\langle(T-\mu)w,d\rangle=\mathfrak t(w,d)-\mu(w,d)$; it is an isomorphism since $\mu\notin\sigma(T)$, and $(T-\mu)w=\ell$. By the spectral theorem, $\|w\|\le\sup_{t\in\sigma(T)}(t+1)^{1/2}|t-\mu|^{-1}\,\|\ell\|_{H_{-1}}\le C(M,\delta)\omega$.
\end{proof}

The first step shows that the regular part of the eigenfunctions vanishes in the limit, inside and outside $\Omega$.

\begin{proposition}
\label{prop:vanishing-regular}
Let $\eps_k\to0$, $\lambda_k\in\sigma(\mathscr A_{\eps_k})$ with $\lambda_k\to\lambda$, and assume that $\lambda$ is not an eigenvalue of $\mathscr A_s^{\rm lim}$. Let $u_k$ be eigenfunctions for $\lambda_k$, normalized in $L^2_{\rho^{\eps_k}}(\Omega)$, and let $u_k=\widetilde u_k+d_k$ be the decomposition of Lemma~\ref{lem:potential-decomp}. Then the limits $(u,v,[u_1])$ of Theorem~\ref{thm:intro-compact} vanish, and $\widetilde u_k\to0$ in $L^2(B_R)$ for every $R>0$. In particular $\|u_k-d_k\|_{L^2(\Omega)}\to0$ and $d_k\to0$ in $L^2(B_R\setminus\Omega)$.
\end{proposition}

\begin{proof}
Write $\eps$ for $\eps_k$. The eigenvalue equation is \eqref{eq:general-micro} with $g_\eps=(\lambda_k+1)u_k$, which is bounded in $L^2(\Omega)$, so $(u_k)$ satisfies \eqref{eq:HC-bound}. Along a subsequence, Theorem~\ref{thm:intro-compact} provides $(u,v,[u_1])$, and $g_\eps\twoweak(\lambda+1)U$ with $U=u+v$. Proposition~\ref{prop:three-field} gives \eqref{eq:three-field} with $G=(\lambda+1)U$, and eliminating $u_1$ as in Proposition~\ref{prop:reduced} yields $\mathfrak a_s^{\rm lim}(U,\Phi)=\lambda(U,\Phi)_\rho$ for all $\Phi$ in the form domain. Thus $U\in D(\mathscr A_s^{\rm lim})$ and $\mathscr A_s^{\rm lim}U=\lambda U$, so $U=0$, hence $u=0$, $v=0$, and $[u_1]=0$ by the cell problem. Since the limit does not depend on the subsequence, the whole sequence converges.

By Lemma~\ref{lem:potential-decomp}, $(\widetilde u_k)$ is bounded in $H^s(\R^N)$, hence relatively compact in $L^2(B_R)$, and $d_k\weakto0$ in $L^2(\R^N)$. Since $u_k\weakto u=0$ in $L^2(\Omega)$ and $u_k=0$ outside $\Omega$, $\widetilde u_k=u_k-d_k\weakto0$ in $L^2(B_R)$, and therefore $\widetilde u_k\to0$ strongly in $L^2(B_R)$. Outside $\Omega$ one has $d_k=-\widetilde u_k$.
\end{proof}

\begin{proof}[\normalfont\bfseries Proof of Theorem~\ref{thm:intro-spectral}(iv)]
The set $\bigcup_jB_j$ is closed by Lemma~\ref{lem:whole-soft}, and $\lim_{\eps\to0}\sigma(\mathscr A_\eps)\subset\Lambda^+$ by definition. Let $\lambda\in\Lambda^+$, with $\lambda_k\in\sigma(\mathscr A_{\eps_k})$, $\lambda_k\to\lambda$, and assume that $\lambda\notin\sigma(\mathscr A_s^{\rm lim})\cup\bigcup_jB_j$. Set $2\delta=\dist(\lambda,\bigcup_jB_j)>0$, write $\eps$ for $\eps_k$, and let $u_k=\widetilde u_k+d_k$, $d_k=\Ds z_k$, be as in Proposition~\ref{prop:vanishing-regular}. By \eqref{eq:z-estimates}, $\|z_k\|_{L^2}\le C\eps^{1-s}$ and $\eps^s\|\nabla z_k\|_{L^2}\le C$.

Fix a compact set $K\subset\Omega$, a function $\chi\in C_c^\infty(\Omega)$ with $0\le\chi\le1$ and $\chi=1$ on $K$, let $3\delta_0=\dist(\supp\chi,\partial\Omega)$, and let $\eta\in C_c^\infty(\Omega)$ equal $1$ on the $\delta_0$-neighborhood of $\supp\chi$. For small $\eps$, the inclusions $\eps(m+Y_0)$, $m\in\Z^N$, meeting $\supp\chi$ lie in $\Omega_{0,\eps}$. Set
\[
w_k=\Ds(\chi z_k)\in D(\mathfrak s_\eps).
\]
Then $\|w_k\|_{\mathfrak s_\eps}\le C$, and Lemma~\ref{lem:commutator-tail}(a) gives $w_k=\chi d_k+O_{L^2}(\eps^{1-s})$; by Proposition~\ref{prop:vanishing-regular}, $\|w_k\|_{L^2}\ge\|u_k\|_{L^2(K)}-o(1)$.

Let $d'=\Ds\zeta'$ with $\zeta'\in\mathcal Z_\eps$, and $N_\eps(d')=\eps^s\|\nabla\zeta'\|_{L^2}+\|d'\|_{L^2}$, which is equivalent to $\|d'\|_{\mathfrak s_\eps}$; note $\|\zeta'\|_{L^2}\le C\eps\|\nabla\zeta'\|_{L^2}\le C\eps^{1-s}N_\eps(d')$. Set $d''=\Ds(\chi\zeta')$ and $\varphi=\eta d''$, which belongs to $H^s_0(\Omega)$ since $\supp\eta\Subset\Omega$. Since $\nabla^s\Ds=\nabla$, Lemma~\ref{lem:commutator-tail}(b) with $\|\chi\zeta'\|_{L^1}\le C\|\zeta'\|_{L^2}$ gives
\[
\nabla^s\varphi=\nabla(\chi\zeta')+r,
\qquad
\|r\|_{L^2(\R^N)}\le C\eps^{1-s}N_\eps(d'),
\]
and $\nabla(\chi\zeta')$ vanishes on $\Omega_{1,\eps}$ and outside $\Omega$. Test the eigenvalue equation $\mathfrak a_\eps(u_k,\varphi)=\lambda_k(u_k,\varphi)_{\rho,\eps}$; constants below depend on $\chi$, $\eta$ and $\sup_k\lambda_k$, and \eqref{eq:HC-bound} is used for $u_k$.

The stiff and exterior terms reduce to their $r$ parts and are bounded by $C\eps^{1-s}N_\eps(d')$. In the soft term, $\nabla^su_k=\nabla^s\widetilde u_k+\nabla z_k$ on $\Omega_{0,\eps}$; the part with $\widetilde u_k$ is bounded by $C\eps^{2s}\|\nabla^s\widetilde u_k\|_{L^2}\|\nabla(\chi\zeta')\|_{L^2}\le C\eps^sN_\eps(d')$, the part with $r$ by $C\eps^s\|r\|_{L^2}$, and
\[
\eps^{2s}\int A_0^\eps\nabla z_k\cdot\nabla(\chi\overline{\zeta'})\,dx
-\mathfrak s_\eps(w_k,d')
=\eps^{2s}\int\bigl(\overline{\zeta'}A_0^\eps\nabla z_k-z_kA_0^{\eps,T}\nabla\overline{\zeta'}\bigr)\cdot\nabla\chi\,dx,
\]
which is bounded by $C\eps^{2s}\bigl(\|\zeta'\|_{L^2}\|\nabla z_k\|_{L^2}+\|z_k\|_{L^2}\|\nabla\zeta'\|_{L^2}\bigr)\le C\eps N_\eps(d')$. For the mass, since $u_k=0$ outside $\Omega$ and $\rho^\eps$ is defined on $\R^N$,
\[
(u_k,\varphi)_{\rho,\eps}=\int_{\R^N}\rho^\eps(\widetilde u_k+d_k)\overline{d''}\,dx-\int_{\R^N}\rho^\eps u_k(1-\eta)\overline{d''}\,dx .
\]
The last integral is $O(\eps^{1-s}N_\eps(d'))$ by Lemma~\ref{lem:commutator-tail}(b). The term with $\widetilde u_k$ tends to zero uniformly in $d'$ with $N_\eps(d')\le1$. Indeed, for $R\ge1$ let $E_R=\{x:\dist(x,\supp\chi)<R\}$. By Lemma~\ref{lem:commutator-tail}(a), $\|d''\|_{L^2}\le\|d'\|_{L^2}+C\|\zeta'\|_{L^2}\le CN_\eps(d')$, and Lemma~\ref{lem:commutator-tail}(b) with $g=\chi\zeta'$ gives $\|d''\|_{L^2(\R^N\setminus E_R)}\le CR^{-N/2-1+s}\|\zeta'\|_{L^2}$. Hence, with constants independent of $k$ and $R$,
\[
\sup_{N_\eps(d')\le1}\Bigl|\int_{\R^N}\rho^\eps\widetilde u_k\overline{d''}\,dx\Bigr|
\le C\|\widetilde u_k\|_{L^2(E_R)}+CR^{-N/2-1+s}\sup_k\|\widetilde u_k\|_{L^2(\R^N)} .
\]
Letting $k\to\infty$, by Proposition~\ref{prop:vanishing-regular} since $E_R$ is bounded, and then $R\to\infty$ proves the claim. Two applications of Lemma~\ref{lem:commutator-tail}(a) move $\chi$ from $\zeta'$ to $z_k$:
\[
\int_{\R^N}\rho^\eps d_k\overline{d''}\,dx=(w_k,d')_{\rho^\eps}+O\bigl((\|z_k\|_{L^2}+\|\zeta'\|_{L^2})N_\eps(d')\bigr)=(w_k,d')_{\rho^\eps}+O(\eps^{1-s}N_\eps(d')).
\]
Collecting the estimates, $|\mathfrak s_\eps(w_k,d')-\lambda_k(w_k,d')_{\rho^\eps}|\le\omega_kN_\eps(d')$ for all $d'\in D(\mathfrak s_\eps)$, with $\omega_k\to0$.

For large $k$, $\dist(\lambda_k,\sigma(\mathscr S_\eps))=\dist(\lambda_k,\bigcup_jB_j)\ge\delta$ by Lemma~\ref{lem:whole-soft}. Lemma~\ref{lem:form-quasimode} gives $\|w_k\|_{L^2}\to0$, hence $\|u_k\|_{L^2(K)}\to0$. Since $K$ and the eigenfunctions were arbitrary, $\lambda\in\Sigma_\partial$.
\end{proof}

\begin{proof}[\normalfont\bfseries Proof of Theorem~\ref{thm:intro-spectral}(v)]
Replacing $h_k$ by $\min(h_k,\eps_k^{(1-s)/2})$ enlarges the sets $\{\dist(\cdot,\partial\Omega)\ge h_k\}$ and preserves $h_k\eps_k^{-(1-s)}\to\infty$, so we may assume $h_k\to0$. Write $\eps$ for $\eps_k$ and $h$ for $h_k$; then $\eps/h\le\eps^{1-s}/h\to0$. Mollifying indicator functions at scale $h/16$, choose $\chi_k,\eta_k\in C_c^\infty(\Omega)$ with values in $[0,1]$ such that $\chi_k=1$ on $\{\dist(\cdot,\partial\Omega)\ge h\}$, $\supp\chi_k\subset\{\dist(\cdot,\partial\Omega)\ge h/2\}$, $\eta_k=1$ on the $h/8$-neighborhood of $\supp\chi_k$, $\supp\eta_k\subset\{\dist(\cdot,\partial\Omega)\ge h/4\}$, and $h(\|\nabla\chi_k\|_{L^\infty}+\|\nabla\eta_k\|_{L^\infty})\le c_\star$ with $c_\star$ independent of $k$. For large $k$, the inclusions $\eps(m+Y_0)$, $m\in\Z^N$, meeting $\supp\eta_k$ lie in $\Omega_{0,\eps}$.

We repeat the proof of (iv) with $(\chi,\eta)$ replaced by $(\chi_k,\eta_k)$, using Lemma~\ref{lem:commutator-tail}(c) for the commutators and the tails; constants below are independent of $k$. Let $w_k=\Ds(\chi_kz_k)\in D(\mathfrak s_\eps)$. Since $\eps^s\|\nabla(\chi_kz_k)\|_{L^2}\le\eps^s\|\nabla z_k\|_{L^2}+C\eps^sh^{-1}\|z_k\|_{L^2}\le C(1+\eps/h)$ by \eqref{eq:z-estimates}, and $\|w_k\|_{L^2}$ is bounded by the next estimate, one has $\|w_k\|_{\mathfrak s_\eps}\le C$, as in the proof of (iv). Moreover, $\|w_k-\chi_kd_k\|_{L^2}\le Ch^{-(1-s)}\|z_k\|_{L^2}\le C(\eps/h)^{1-s}$, and $\chi_kd_k=\chi_k(u_k-\widetilde u_k)$, so Proposition~\ref{prop:vanishing-regular} gives
\[
\|w_k\|_{L^2}\ge\|u_k\|_{L^2(\{\dist(\cdot,\partial\Omega)\ge h\})}-o(1).
\]
Let $d'=\Ds\zeta'$, $N_\eps(d')$, $d''=\Ds(\chi_k\zeta')$ and $\varphi=\eta_kd''\in H^s_0(\Omega)$ be as before, and recall $\|\zeta'\|_{L^2}\le C\eps^{1-s}N_\eps(d')$. Now $\nabla^s\varphi=\nabla(\chi_k\zeta')+r$ with $r=-\nabla^s\bigl((1-\eta_k)d''\bigr)$, and
\[
\|r\|_{L^2}\le Ch^{-1}\|\zeta'\|_{L^2}\le C\frac{\eps^{1-s}}{h}N_\eps(d').
\]
The stiff and exterior terms are bounded by $C\|r\|_{L^2}$. In the soft term, $\|\nabla(\chi_k\zeta')\|_{L^2}\le\|\nabla\zeta'\|_{L^2}+Ch^{-1}\|\zeta'\|_{L^2}\le C\|\nabla\zeta'\|_{L^2}$, so the part with $\widetilde u_k$ is $O(\eps^sN_\eps(d'))$, the part with $r$ is $O(\eps^s\|r\|_{L^2})$, and the commutator identity for $\nabla\chi_k$ gives a remainder bounded by $C\eps^{2s}h^{-1}\bigl(\|\zeta'\|_{L^2}\|\nabla z_k\|_{L^2}+\|z_k\|_{L^2}\|\nabla\zeta'\|_{L^2}\bigr)\le C(\eps/h)N_\eps(d')$. In the mass, $\|(1-\eta_k)d''\|_{L^2}\le Ch^{-(1-s)}\|\zeta'\|_{L^2}$, which is at most $C(\eps/h)^{1-s}N_\eps(d')$, and moving $\chi_k$ from $\zeta'$ to $z_k$ costs
\[
Ch^{-(1-s)}\bigl(\|\zeta'\|_{L^2}\|d_k\|_{L^2}+\|z_k\|_{L^2}\|d'\|_{L^2}\bigr)\le C(\eps/h)^{1-s}N_\eps(d').
\]
For the term with $\widetilde u_k$, fix $R_0$ with $\Omega\subset B_{R_0}$ and let $R\ge R_0$. If $|x|\ge2R$, then $\dist(x,\supp\chi_k)\ge|x|/2$, so the formula in the proof of Lemma~\ref{lem:commutator-tail}(b) gives $\|d''\|_{L^2(\R^N\setminus B_{2R})}\le CR^{-N/2-1+s}\|\chi_k\zeta'\|_{L^1}$, hence $\|d''\|_{L^2(\R^N\setminus B_{2R})}\le CR^{-N/2-1+s}N_\eps(d')$, while $\|d''\|_{L^2}\le\|d'\|_{L^2}+Ch^{-(1-s)}\|\zeta'\|_{L^2}\le CN_\eps(d')$. Hence
\[
\sup_{N_\eps(d')\le1}\Bigl|\int_{\R^N}\rho^\eps\widetilde u_k\overline{d''}\,dx\Bigr|
\le C\|\widetilde u_k\|_{L^2(B_{2R})}+CR^{-N/2-1+s}\sup_k\|\widetilde u_k\|_{L^2(\R^N)},
\]
which tends to zero as $k\to\infty$ and then $R\to\infty$. Collecting the estimates, $|\mathfrak s_\eps(w_k,d')-\lambda_k(w_k,d')_{\rho^\eps}|\le\omega_kN_\eps(d')$ for all $d'\in D(\mathfrak s_\eps)$, with
\[
\omega_k\le C\Bigl(\frac{\eps^{1-s}}{h}+\eps^s+\sup_{N_\eps(d')\le1}\Bigl|\int_{\R^N}\rho^\eps\widetilde u_k\overline{d''}\,dx\Bigr|\Bigr)\to0,
\]
since $h\le1$ gives $(\eps/h)^{1-s}\le\eps^{1-s}/h$ and $\eps\le1$ gives $\eps/h\le\eps^{1-s}/h$. As in the proof of (iv), Lemmas~\ref{lem:whole-soft} and~\ref{lem:form-quasimode} give $\|w_k\|_{L^2}\to0$, which proves (v).
\end{proof}

The condition $h_k\gg\eps_k^{1-s}$ is used only for the remainder $r$, that is, for the stiff and exterior terms; the other estimates require only $h_k\gg\eps_k$.

\section{Off-critical contrasts}
\label{sec:other-contrasts}

We determine the limits obtained when the contrast $\eps^{2s}$ in \eqref{eq:intro-coeff} is replaced by $\eps^\alpha$, $\alpha\ne2s$.

The analysis uses two additional tools. The first is a fractional Poincar\'e estimate on the inclusions, which replaces the cellwise $H^1$ Poincar\'e inequality of Lemma~\ref{lem:potential-decomp} in the supercritical case $\alpha>2s$.

\begin{lemma}
\label{lem:fractional-cell-poincare}
There exists $c>0$, depending only on $N,s$ and $Y_0$, such that for every $\eps\in(0,1)$ and every $z\in H^1(\R^N)$ satisfying $z=0$ a.e. on $\mathcal D_\eps=\R^N\setminus\overline{\Omega_{0,\eps}}$,
\begin{equation}
\|(-\Delta)^{(1-s)/2}z\|_{L^2(\R^N)}^2
\ge c\eps^{-2(1-s)}\|z\|_{L^2(\R^N)}^2.
\label{eq:fractional-cell-poincare-lemma}
\end{equation}
\end{lemma}

\begin{proof}
The homogeneous $H^{1-s}$ seminorm is equivalent to $\|(-\Delta)^{(1-s)/2}z\|_2$. Since each soft inclusion $\eps(k+Y_0)$, $k\in\mathcal I_\eps$, lies in its own cell $\eps(k+Y)$, whose stiff part $\eps(k+Y_1)$ belongs to $\mathcal D_\eps$, and $z=0$ on $\mathcal D_\eps$, restricting the Gagliardo integral to pairs in the same cell gives
\[
[z]_{H^{1-s}(\R^N)}^2
\ge c\sum_{k\in\mathcal I_\eps}
\int_{\eps(k+Y_0)}|z(x)|^2
\int_{\eps(k+Y_1)}\frac{dy}{|x-y|^{N+2(1-s)}}\,dx.
\]
Writing $x=\eps(k+\hat x)$ and $y=\eps(k+\hat y)$,
\[
\int_{\eps(k+Y_1)}\frac{dy}{|x-y|^{N+2(1-s)}}
=
\eps^{-2(1-s)}\int_{Y_1}\frac{d\hat y}{|\hat x-\hat y|^{N+2(1-s)}}
\ge c\eps^{-2(1-s)},
\]
uniformly in $\hat x\in Y_0$, because $Y_1$ has positive measure and $Y$ is bounded. Summation over $k\in\mathcal I_\eps$ yields \eqref{eq:fractional-cell-poincare-lemma}.
The constant $c$ contains the normalization constant of the Gagliardo representation of $\|(-\Delta)^{(1-s)/2}\cdot\|_2$, which degenerates as $s\uparrow1$; the estimate is therefore not uniform in $s$, consistently with the degeneration of the rate $\eps^{1-s}$ noted in Remark~\ref{rem:noncommuting}.
\end{proof}

The second tool is the scalar counterpart of Lemma~\ref{lem:oscillating-gradient} for the multiplier $(-\Delta)^{t/2}$, without a zero-mean condition and with a bounded remainder.

\begin{lemma}
\label{lem:scalar-oscillating-multiplier}
Let $t\in(0,1)$ and $\psi\in C_c^\infty(\Omega;C_\#^\infty(Y))$. Then
\begin{equation}
(-\Delta)^{t/2}\psi^\eps
=
\eps^{-t}\bigl(( -\Delta_{\#,y})^{t/2}\psi\bigr)^\eps
+S_\eps[\psi],
\qquad
\|S_\eps[\psi]\|_{L^2(\R^N)}\le C_\psi,
\label{eq:scalar-oscillating-multiplier}
\end{equation}
with a constant independent of $\eps$.
\end{lemma}

\begin{proof}
Expand $\psi(x,y)=\sum_{k\in\Z^N}\psi_k(x)e^{2\pi i k\cdot y}$. For one Fourier mode, the remainder multiplier is
\[
\left|\xi+\frac{2\pi k}{\eps}\right|^{t}
-\eps^{-t}|2\pi k|^{t}.
\]
Since $0<t<1$ and $\bigl||a+b|^{t}-|a|^{t}\bigr|\le |b|^{t}$, its absolute value is bounded by $|\xi|^{t}$, uniformly in $k$ and $\eps$; this also covers $k=0$, for which the periodic leading term vanishes. Hence the $k$th remainder has $L^2$ norm bounded by $\|(-\Delta_x)^{t/2}\psi_k\|_2$. The rapid decay of the smooth periodic Fourier coefficients makes the series $\sum_k\|(-\Delta_x)^{t/2}\psi_k\|_{L^2}$ convergent, which proves \eqref{eq:scalar-oscillating-multiplier} with $C_\psi$ equal to its sum.
\end{proof}

\begin{proposition}
\label{prop:other-contrasts}
Replace the coefficient $\eps^{2s}A_0^\eps$ in \eqref{eq:intro-coeff} by $\eps^\alpha A_0^\eps$, $\alpha>0$, and let $u_\eps^{(\alpha)}$ solve the corresponding version of \eqref{eq:intro-micro}. Let $A^{\rm hom}$ be given by \eqref{eq:Ahom-classical}, let $q_s=\Pi_s1$ be the projection introduced in Section~\ref{subsec:beta}, and set $r_s=\mean{\rho}-\|q_s\|_\rho^2$ as in Lemma~\ref{lem:beta-monotone}. Then the following hold.

\smallskip
\noindent\emph{(i) Subcritical contrast, $0<\alpha<2s$.}
The whole family satisfies $u_\eps^{(\alpha)}\twoweak u$, where $u\in H^s_0(\Omega)$ is the unique solution of
\begin{multline}
\int_\Omega A^{\rm hom}\nabla^su\cdot\nabla^s\varphi\,dx
+\int_{\R^N\setminus\Omega}A_{\rm ext}\nabla^su\cdot\nabla^s\varphi\,dx
+\mean{\rho}\int_\Omega u\varphi\,dx
\\*
=\int_\Omega f\varphi\,dx
\qquad\forall\varphi\in H^s_0(\Omega).
\label{eq:subcritical-limit}
\end{multline}
Moreover $u_\eps^{(\alpha)}\to u$ strongly in $L^2(\Omega)$, and the soft part $d_\eps$ of the decomposition of Lemma~\ref{lem:potential-decomp} satisfies $\|d_\eps\|_{L^2(\R^N)}\le C\eps^{s-\alpha/2}$.

\smallskip
\noindent\emph{(ii) Supercritical contrast, $\alpha>2s$.}
The whole family satisfies
\[
u_\eps^{(\alpha)}\twoweak u+v=u(1-q_s),
\qquad
v(x,y)=-u(x)q_s(y)\in L^2(\Omega;\mathcal H_s),
\]
where $u\in H^s_0(\Omega)$ is the unique solution of
\begin{multline}
\int_\Omega A^{\rm hom}\nabla^su\cdot\nabla^s\varphi\,dx
+\int_{\R^N\setminus\Omega}A_{\rm ext}\nabla^su\cdot\nabla^s\varphi\,dx
+r_s\int_\Omega u\varphi\,dx
\\*
=\int_\Omega f\varphi\,dx
\qquad\forall\varphi\in H^s_0(\Omega).
\label{eq:supercritical-limit}
\end{multline}
In particular, if $\rho$ is constant, then $q_s=0$ and the supercritical limit coincides with \eqref{eq:subcritical-limit}.
\end{proposition}

\begin{proof}
Testing the $\alpha$-contrast problem with $u_\eps^{(\alpha)}$ gives
\begin{equation}
\|u_\eps^{(\alpha)}\|_{L^2(\Omega)}
+\|\nabla^su_\eps^{(\alpha)}\|_{L^2(\Omega_{1,\eps})}
+\eps^{\alpha/2}\|\nabla^su_\eps^{(\alpha)}\|_{L^2(\Omega_{0,\eps})}
+\|\nabla^su_\eps^{(\alpha)}\|_{L^2(\R^N\setminus\Omega)}
\le C.
\label{eq:alpha-HC}
\end{equation}
Set $w_\eps=I_{1-s}u_\eps^{(\alpha)}$ and repeat the stiff extension construction of Lemma~\ref{lem:potential-decomp}:
\[
w_\eps=\widetilde w_\eps+z_\eps,
\qquad
u_\eps^{(\alpha)}=\widetilde u_\eps+d_\eps,
\qquad
d_\eps=(-\Delta)^{(1-s)/2}z_\eps,
\]
with $z_\eps\in H_0^1(\Omega_{0,\eps})$. The stiff extension is uniformly bounded in $H^1$, hence $(\widetilde u_\eps)_\eps$ is bounded in $H^s(\R^N)$; therefore $(d_\eps)_\eps$ is bounded in $L^2(\R^N)$. Moreover, \eqref{eq:alpha-HC} gives $\|\nabla z_\eps\|_{L^2}\le C\eps^{-\alpha/2}$.

\emph{Subcritical case.} If $\alpha<2s$, the cellwise $H^1$ Poincar\'e inequality yields $\|z_\eps\|_{L^2}\le C\eps^{1-\alpha/2}$. The interpolation estimate of Proposition~\ref{prop:potential-representation} then gives
\[
\|d_\eps\|_{L^2}
\le C\|z_\eps\|_{L^2}^s\|\nabla z_\eps\|_{L^2}^{1-s}
\le C\eps^{s-\alpha/2}\longrightarrow0.
\]
Thus the soft state disappears strongly, and $v=0$. The stiff compactness of Section~\ref{sec:soft-compactness} only uses the bounds on the stiff phase and in the exterior, so it is unchanged. We test with the recovery sequences $\varphi+\eps^s\varphi_1^\eps$ of Proposition~\ref{prop:recovery} with $z=0$, where $\varphi\in H^s_0(\Omega)$ and $\varphi_1\in C_c^\infty(\Omega;C_\#^\infty(Y)\cap\dot H_\#^s(Y))$. Lemma~\ref{lem:oscillating-gradient} shows that $\nabla^s(\varphi+\eps^s\varphi_1^\eps)$ is bounded in $L^2$, so by \eqref{eq:alpha-HC} the soft energy term is bounded by $C\eps^{\alpha/2}\to0$. The stiff and exterior terms pass to the limit as in Section~\ref{sec:homogenization}, and eliminating the stiff corrector as in Section~\ref{subsec:effective-tensor} gives \eqref{eq:subcritical-limit}. Its coercivity gives uniqueness and therefore convergence of the whole family. Finally, since $(\widetilde u_\eps)_\eps$ is bounded in $H^s(\R^N)$, it is relatively compact in $L^2(\Omega)$; its limit points are weak $L^2$ limits of $u_\eps^{(\alpha)}=\widetilde u_\eps+d_\eps$, hence equal to $u$. Together with $\|d_\eps\|_{L^2}\le C\eps^{s-\alpha/2}\to0$, this gives $u_\eps^{(\alpha)}\to u$ strongly in $L^2(\Omega)$ for the whole family.

\emph{Supercritical case.} Assume now $\alpha>2s$. The interpolation bound no longer controls the soft state, and we use Lemma~\ref{lem:fractional-cell-poincare} instead. Since $(d_\eps)_\eps$ is bounded in $L^2$, it gives
\[
\|z_\eps\|_{L^2}
\le C\eps^{1-s}\|d_\eps\|_{L^2}
\le C\eps^{1-s}.
\]
Hence $p_\eps=\eps^{-(1-s)}z_\eps$ is bounded in $L^2$, and, along a subsequence, $p_\eps\twoweak p$ and $d_\eps\twoweak v$. Since $p_\eps$ vanishes on the stiff phase, Proposition~\ref{prop:twoscale}(iv) and Lemma~\ref{lem:boundary-cells} give $\chi_1p=0$, that is, $p(x,\cdot)=0$ a.e. in $Y_1$. Apply Lemma~\ref{lem:scalar-oscillating-multiplier} with $t=1-s$. Using the self-adjointness of $(-\Delta)^{(1-s)/2}$ and $z_\eps=\eps^{1-s}p_\eps$, we obtain, for $\psi\in C_c^\infty(\Omega;C_\#^\infty(Y))$,
\[
\int_{\R^N}d_\eps \psi^\eps\,dx
=
\int_{\R^N}p_\eps\bigl(( -\Delta_{\#,y})^{(1-s)/2}\psi\bigr)^\eps\,dx+O(\eps^{1-s}).
\]
Passing to the limit yields $v=(-\Delta_{\#,y})^{(1-s)/2}p$ in the sense of distributions in $y$. In terms of Fourier coefficients in $y$, this means $\widehat v(x,0)=0$ and $\widehat v(x,k)=|2\pi k|^{1-s}\widehat p(x,k)$ for $k\ne0$. Since $v\in L^2(\Omega\times Y)$, it follows that $p(x,\cdot)\in H_\#^{1-s}(Y)$ for a.e. $x$, with $\|(-\Delta_\#)^{(1-s)/2}p(x,\cdot)\|_{L^2(Y)}=\|v(x,\cdot)\|_{L^2(Y)}$. Thus $p(x,\cdot)$ belongs to $H_\#^{1-s}(Y)$ and vanishes on $Y_1$; since $Y_0$ is Lipschitz, such functions belong to the $H^{1-s}$-closure of $C_c^\infty(Y_0)$ \cite[Theorem~3.29]{McLean2000}. This Euclidean support characterization applies here because $\overline{Y_0}\subset Y$: one localizes $p(x,\cdot)$ in one copy of $Y$ and periodizes the approximating functions. Hence $p\in L^2(\Omega;\widetilde H^{1-s}(Y_0))$, with $\widetilde H^{1-s}(Y_0)$ the closure of $H_0^1(Y_0)$ in $H_\#^{1-s}(Y)$, and the characterization of $\mathcal H_s$ in Section~\ref{subsec:operators} gives
\begin{equation}
v\in L^2(\Omega;\mathcal H_s).
\label{eq:supercritical-Hs}
\end{equation}
Moreover $z_\eps\to0$ strongly in $L^2$, so $d_\eps\rightharpoonup0$ in $L^2(\R^N)$ and the macroscopic limit is again the stiff extension limit $u$.

It remains to identify $v$. Use the recovery tests $\varphi+z^\eps+\eps^s\varphi_1^\eps$ of Proposition~\ref{prop:recovery}. In the soft term, \eqref{eq:alpha-HC} and the oscillating-gradient expansion give, for the only potentially singular part $z^\eps$,
\[
\left|
\eps^\alpha\int_{\Omega_{0,\eps}}A_0^\eps\nabla^su_\eps^{(\alpha)}\cdot\nabla^sz^\eps\,dx
\right|
\le C\eps^{\alpha/2-s}\longrightarrow0,
\]
and the remaining parts are of order $\eps^{\alpha/2}$. On the stiff phase and in the exterior the leading term $\eps^{-s}(\nabla_y^sz)^\eps$ vanishes, but the nonlocal remainder from \eqref{eq:recovery-gradient-expansion} remains. By \eqref{eq:osc-remainder}, $\|R_\eps[z]\|_{L^2(\R^N)}\le C\eps^{1-s}$, so the bounds in \eqref{eq:alpha-HC} give
\[
\left|\int_{\Omega_{1,\eps}}A_1^\eps\nabla^su_\eps^{(\alpha)}\cdot R_\eps[z]\,dx\right|
+
\left|\int_{\R^N\setminus\Omega}A_{\rm ext}^\eps\nabla^su_\eps^{(\alpha)}\cdot R_\eps[z]\,dx\right|
\le C\eps^{1-s}\to0.
\]
Thus $z$ does not contribute to the stiff or exterior limits. As in the subcritical case, the stiff compactness of Section~\ref{sec:soft-compactness} uses only the stiff and exterior bounds in \eqref{eq:alpha-HC}, so these terms pass to the same limits as in Section~\ref{sec:homogenization}, and the stiff corrector is eliminated as in Section~\ref{subsec:effective-tensor}. The load term converges to $\int_\Omega f\varphi\,dx$, because $z$ has zero cell average. Hence
\begin{align}
&\int_\Omega A^{\rm hom}\nabla^su\cdot\nabla^s\varphi\,dx
+\int_{\R^N\setminus\Omega}A_{\rm ext}\nabla^su\cdot\nabla^s\varphi\,dx
\notag\\
&\qquad
+\int_{\Omega\times Y}\rho(y)(u+v)(\varphi+z)\,dx\,dy
=\int_\Omega f\varphi\,dx
\label{eq:supercritical-twofield}
\end{align}
for $\varphi\in H^s_0(\Omega)$ and $z\in L^2(\Omega;\mathcal V_s^0)$. By \eqref{eq:supercritical-Hs} and the density of $\mathcal V_s^0$ in $\mathcal H_s$, the identity with $\varphi=0$ extends to every $z\in L^2(\Omega;\mathcal H_s)$, so $\Pi_s(u+v)=u q_s+v=0$. Thus $v=-uq_s$. Taking $z=0$ in \eqref{eq:supercritical-twofield} and using
$(1-q_s,1)_\rho=\|1-q_s\|_\rho^2=r_s$ gives \eqref{eq:supercritical-limit}. Again uniqueness of the scalar limit equation removes the subsequence. If $\rho\equiv\rho_0$, Remark~\ref{rem:constant-density} gives $q_s=0$ and $r_s=\rho_0$, which proves the last statement.
\end{proof}

By Lemma~\ref{lem:beta-monotone} and $\|q_s\|_\rho^2\ge0$, the supercritical mass satisfies
\[
\Bigl(\int_Y\rho^{-1}\,dy\Bigr)^{-1}\le r_s\le\mean{\rho},
\]
with equality on the left if and only if $\rho^{-1}-\int_Y\rho^{-1}\,dy\in\mathcal H_s$ and on the right if and only if $q_s=0$: it lies between the harmonic and the arithmetic mean of $\rho$.

\begin{remark}[The two masses as limits of $\beta_s$]
\label{rem:contrast-beta}
The two off-critical masses are the limits of the Zhikov-type function at the balanced contrast. Replacing $\eps^{2s}$ by $\eps^\alpha$ multiplies the soft stiffness, hence every cell eigenvalue $\mu_j$, by $\eps^{\alpha-2s}$. In \eqref{eq:beta-rewrite}, $\lambda\mu_j/(\mu_j-\lambda)\to\lambda$ as $\mu_j\to\infty$ and $\to0$ as $\mu_j\to0$. Formally, $\beta_s(\lambda)$ therefore tends to $(r_s+\|q_s\|_\rho^2)\lambda=\mean{\rho}\lambda$ for $\alpha<2s$ and to $r_s\lambda$ for $\alpha>2s$, which are the masses in \eqref{eq:subcritical-limit} and \eqref{eq:supercritical-limit}. The balanced contrast $\alpha=2s$ is the only one at which the cell eigenvalues stay of order one and the mass depends on the frequency.

In the local model, the off-critical contrasts were treated by Zhikov \cite[Section~6]{Zhikov2000}, with soft coefficient $\delta(\eps)$. If $\delta(\eps)/\eps^2\to\infty$, the limit is the usual homogenized equation. If $\delta(\eps)/\eps^2\to0$, the soft phase decouples: the limit satisfies the pointwise relation $\lambda u_0=f$ there, and the stiff equation carries only the mass and the load of the stiff phase \cite[Theorem~6.3]{Zhikov2000}. In the fractional supercritical regime the soft state does not decouple: it is determined by $u$ through $v=-uq_s$, and the mass $r_s$ involves the density on the whole cell.
\end{remark}

\section{Concluding remarks}
\label{sec:conclusion}

By Theorem~\ref{thm:intro-spectral}, the spectral limit set contains $\sigma(\mathscr A_s^{\rm lim})$ and the soft Bloch bands $B_j$, and every further point of $\Lambda^+$ is carried by eigenfunctions whose $L^2$-mass vanishes outside boundary layers of every width $h\gg\eps^{1-s}$. The main question left open is whether such points exist, that is, whether $\Lambda^+$ strictly contains $\sigma(\mathscr A_s^{\rm lim})\cup\bigcup_jB_j$; if it does not, the spectra converge in the sense of Kuratowski. For local periodic operators at frequencies of order $\eps^{-2}$, Allaire and Conca showed that a boundary-layer spectrum, carried by eigenfunctions decaying away from $\partial\Omega$ on the scale $\eps$, does occur \cite[Theorem~3.1]{AllaireConca1998}, and Castro and Zuazua showed that it fills the gaps of the Bloch spectrum when $\eps$ takes all values in an interval \cite{CastroZuazua1996}; for high-contrast convolution operators, Cherdantsev, Piatnitski and Vel\v{c}i\'c showed that a boundary-layer spectrum persists in a bounded domain \cite{CherdantsevPiatnitskiVelcic2026}.

In the whole space no boundary is present, and the corresponding question is whether
\[
\lim_{\eps\to0}\sigma(\mathscr A_\eps^{\R^N})=\{\lambda\notin\sigma(\mathcal A_{0,s}^0):\beta_s(\lambda)\ge0\}\cup\bigcup_{j\ge1}B_j ,
\]
where $\mathscr A_\eps^{\R^N}$ is the self-adjoint operator in $L^2_{\rho^\eps}(\R^N)$ associated with $\int_{\R^N}A_\eps^\#\nabla^su\cdot\nabla^s\overline\varphi\,dx$ on $H^s(\R^N)$, with $A_\eps^\#=\eps^{2s}A_0(x/\eps)$ in $\bigcup_{k\in\Z^N}\eps(k+Y_0)$ and $A_\eps^\#=A_1(x/\eps)$ elsewhere.

Finally, it is not known whether the lacunae of Proposition~\ref{prop:limit-spectrum-structure}(c) are free of the spectral limit set or partly filled by soft Bloch bands or by points of $\Sigma_\partial$.

\section*{Declarations}

\noindent\textbf{Data availability.} Data sharing is not applicable to this article, as no datasets were generated or analyzed during the current study.

\medskip
\noindent\textbf{Funding.} This research received no specific grant from any funding agency in the public, commercial, or not-for-profit sectors.

\medskip
\noindent\textbf{Declaration of competing interest.} The authors declare that they have no known competing financial interests or personal relationships that could have appeared to influence the work reported in this paper.


\begin{thebibliography}{99}

\bibitem{AcerbiChiadoPiatDalMasoPercivale1992}
E.~Acerbi, V.~Chiad\`o Piat, G.~Dal Maso and D.~Percivale,
\emph{An extension theorem from connected sets, and homogenization in general periodic domains},
Nonlinear Anal. \textbf{18} (1992), 481--496.
\href{https://doi.org/10.1016/0362-546X(92)90015-7}{doi:10.1016/0362-546X(92)90015-7}.

\bibitem{Allaire1992}
G.~Allaire,
\emph{Homogenization and two-scale convergence},
SIAM J. Math. Anal. \textbf{23} (1992), 1482--1518.
\href{https://doi.org/10.1137/0523084}{doi:10.1137/0523084}.

\bibitem{AllaireConca1998}
G.~Allaire and C.~Conca,
\emph{Bloch wave homogenization and spectral asymptotic analysis},
J. Math. Pures Appl. \textbf{77} (1998), 153--208. DOI: 10.1016/S0021-7824(98)80068-8.

\bibitem{ArbogastDouglasHornung1990}
T.~Arbogast, J.~Douglas, Jr. and U.~Hornung,
\emph{Derivation of the double porosity model of single phase flow via homogenization theory},
SIAM J. Math. Anal. \textbf{21} (1990), 823--836.
\href{https://doi.org/10.1137/0521046}{doi:10.1137/0521046}.

\bibitem{ArmstrongKuusi2025}
S.~Armstrong and T.~Kuusi,
\emph{Renormalization group and elliptic homogenization in high contrast},
Invent. Math. \textbf{242} (2025), 895--1086.
\href{https://doi.org/10.1007/s00222-025-01370-9}{doi:10.1007/s00222-025-01370-9}.

\bibitem{BalilescuGhoshGhosh2019}
L.~B\u{a}lilescu, A.~Ghosh and T.~Ghosh,
\emph{$H$-convergence and homogenization of non-local elliptic operators in both perforated and non-perforated domains},
Z. Angew. Math. Phys. \textbf{70} (2019), Paper No.~171.
\href{https://doi.org/10.1007/s00033-019-1213-0}{doi:10.1007/s00033-019-1213-0}.

\bibitem{BellidoCuetoMoraCorral2021}
J.~C.~Bellido, J.~Cueto and C.~Mora-Corral,
\emph{$\Gamma$-convergence of polyconvex functionals involving $s$-fractional gradients to their local counterparts},
Calc. Var. Partial Differential Equations \textbf{60} (2021), Paper No.~7.
\href{https://doi.org/10.1007/s00526-020-01868-5}{doi:10.1007/s00526-020-01868-5}.

\bibitem{BellidoEvgrafov2021}
J.~C.~Bellido and A.~Evgrafov,
\emph{A simple characterization of $H$-convergence for a class of nonlocal problems},
Rev. Mat. Complut. \textbf{34} (2021), 175--183.
\href{https://doi.org/10.1007/s13163-020-00349-9}{doi:10.1007/s13163-020-00349-9}.

\bibitem{BonhommeDuerinckxGloria2025}
E.~Bonhomme, M.~Duerinckx and A.~Gloria,
\emph{Homogenization of the stochastic double-porosity model},
Arch. Ration. Mech. Anal., to appear (2026); arXiv:2502.02847.

\bibitem{BruscaEtAl2026}
G.~C.~Brusca, M.~Caponi, A.~Carbotti, A.~Maione and F.~Paronetto,
\emph{$H$-convergence and $\Gamma$-convergence in the Riesz fractional setting: the nonlinear case},
arXiv:2607.06725, 2026.
\href{https://doi.org/10.48550/arXiv.2607.06725}{doi:10.48550/arXiv.2607.06725}.

\bibitem{BuchingerEtAl2026}
A.~Buchinger, K.~Burazin, I.~Crnjac, M.~Erceg, M.~Joli\'c and M.~Waurick,
\emph{Characterisation of homogenisation for nonlocal diffusion by local topologies},
arXiv:2601.17579, 2026.
\href{https://doi.org/10.48550/arXiv.2601.17579}{doi:10.48550/arXiv.2601.17579}.

\bibitem{CamarEddinePater2013}
M.~Camar-Eddine and L.~Pater,
\emph{Homogenization of high-contrast and non symmetric conductivities for non periodic columnar structures},
Netw. Heterog. Media \textbf{8} (2013), 913--941.
\href{https://doi.org/10.3934/nhm.2013.8.913}{doi:10.3934/nhm.2013.8.913}.

\bibitem{CaponiCarbottiMaione2025}
M.~Caponi, A.~Carbotti and A.~Maione,
\emph{$H$-compactness for nonlocal linear operators in fractional divergence form},
Calc. Var. Partial Differential Equations \textbf{64} (2025), Paper No.~290.
\href{https://doi.org/10.1007/s00526-025-03139-7}{doi:10.1007/s00526-025-03139-7}.

\bibitem{CastroZuazua1996}
C.~Castro and E.~Zuazua,
\emph{Une remarque sur l'analyse asymptotique spectrale en homog\'en\'eisation},
C. R. Acad. Sci. Paris S\'er. I Math. \textbf{322} (1996), 1043--1048.

\bibitem{CherdantsevCherednichenkoVelcic2026}
M.~Cherdantsev, K.~D.~Cherednichenko and I.~Vel\v{c}i\'c,
\emph{High-contrast random composites: homogenisation framework and spectral convergence},
Comm. Math. Phys. \textbf{407} (2026), Paper No.~113.
\href{https://doi.org/10.1007/s00220-026-05601-9}{doi:10.1007/s00220-026-05601-9}.

\bibitem{CherdantsevPiatnitskiVelcic2026}
M.~Cherdantsev, A.~Piatnitski and I.~Vel\v{c}i\'c,
\emph{Homogenisation and spectral convergence of high-contrast convolution type operators},
J. Differential Equations \textbf{465} (2026), Paper No.~114247.
\href{https://doi.org/10.1016/j.jde.2026.114247}{doi:10.1016/j.jde.2026.114247}.

\bibitem{CherednichenkoCooper2016}
K.~D.~Cherednichenko and S.~Cooper,
\emph{Resolvent estimates for high-contrast elliptic problems with periodic coefficients},
Arch. Ration. Mech. Anal. \textbf{219} (2016), 1061--1086.
\href{https://doi.org/10.1007/s00205-015-0916-4}{doi:10.1007/s00205-015-0916-4}.

\bibitem{CherednichenkoErshovaKiselev2020}
K.~D.~Cherednichenko, Y.~Yu.~Ershova and A.~V.~Kiselev,
\emph{Effective behaviour of critical-contrast PDEs: micro-resonances, frequency conversion, and time dispersive properties. I},
Comm. Math. Phys. \textbf{375} (2020), 1833--1884.
\href{https://doi.org/10.1007/s00220-020-03696-2}{doi:10.1007/s00220-020-03696-2}.

\bibitem{CherednichenkoKiselevVelcicZubrinic2025}
K.~D.~Cherednichenko, A.~V.~Kiselev, I.~Vel\v{c}i\'c and J.~\v{Z}ubrini\'c,
\emph{Effective behaviour of critical-contrast PDEs: micro-resonances, frequency conversion, and time dispersive properties. II},
Comm. Math. Phys. \textbf{406} (2025), Paper No.~72.
\href{https://doi.org/10.1007/s00220-024-05221-1}{doi:10.1007/s00220-024-05221-1}.

\bibitem{CioranescuDonato1999}
D.~Cioranescu and P.~Donato,
\emph{An Introduction to Homogenization},
Oxford Lecture Series in Mathematics and its Applications, vol.~17,
Oxford University Press, Oxford, 1999.

\bibitem{CioranescuSaintJeanPaulin1979}
D.~Cioranescu and J.~Saint Jean Paulin,
\emph{Homogenization in open sets with holes},
J. Math. Anal. Appl. \textbf{71} (1979), 590--607.
\href{https://doi.org/10.1016/0022-247X(79)90211-7}{doi:10.1016/0022-247X(79)90211-7}.

\bibitem{ComiStefani2019}
G.~E.~Comi and G.~Stefani,
\emph{A distributional approach to fractional Sobolev spaces and fractional variation: existence of blow-up},
J. Funct. Anal. \textbf{277} (2019), 3373--3435.
\href{https://doi.org/10.1016/j.jfa.2019.03.011}{doi:10.1016/j.jfa.2019.03.011}.

\bibitem{ComiStefani2022}
G.~E.~Comi and G.~Stefani,
\emph{Leibniz rules and Gauss--Green formulas in distributional fractional spaces},
J. Math. Anal. Appl. \textbf{514} (2022), Paper No.~126312.
\href{https://doi.org/10.1016/j.jmaa.2022.126312}{doi:10.1016/j.jmaa.2022.126312}.

\bibitem{Cooper2018}
S.~Cooper,
\emph{Quasi-periodic two-scale homogenisation and effective spatial dispersion in high-contrast media},
Calc. Var. Partial Differential Equations \textbf{57} (2018), Paper No.~76.
\href{https://doi.org/10.1007/s00526-018-1365-3}{doi:10.1007/s00526-018-1365-3}.

\bibitem{CuetoKreisbeckSchoenberger2023}
J.~Cueto, C.~Kreisbeck and H.~Sch\"onberger,
\emph{A variational theory for integral functionals involving finite-horizon fractional gradients},
Fract. Calc. Appl. Anal. \textbf{26} (2023), 2001--2056.
\href{https://doi.org/10.1007/s13540-023-00196-7}{doi:10.1007/s13540-023-00196-7}.

\bibitem{DavoliGavioliPagliari2025}
E.~Davoli, C.~Gavioli and V.~Pagliari,
\emph{Homogenization of high-contrast media in finite-strain elastoplasticity},
Nonlinear Anal. Real World Appl. \textbf{81} (2025), Paper No.~104198.
\href{https://doi.org/10.1016/j.nonrwa.2024.104198}{doi:10.1016/j.nonrwa.2024.104198}.

\bibitem{DavoliKruzikPagliari2024}
E.~Davoli, M.~Kru\v{z}\'{\i}k and V.~Pagliari,
\emph{Homogenization of high-contrast composites under differential constraints},
Adv. Calc. Var. \textbf{17} (2024), 277--318.
\href{https://doi.org/10.1515/acv-2022-0009}{doi:10.1515/acv-2022-0009}.

\bibitem{Douanla2026TwoScaleRiesz}
H.~Douanla,
\emph{Two-scale calculus for Riesz fractional gradients: compactness, realization, and periodic homogenization},
arXiv:2611.24209, 2026.
\href{https://doi.org/10.48550/arXiv.2611.24209}{doi:10.48550/arXiv.2611.24209}.

\bibitem{FernandezBonderRitortoSalort2017}
J.~Fern\'andez Bonder, A.~Ritorto and A.~M.~Salort,
\emph{$H$-convergence result for nonlocal elliptic-type problems via Tartar's method},
SIAM J. Math. Anal. \textbf{49} (2017), 2387--2408.
\href{https://doi.org/10.1137/16M1080215}{doi:10.1137/16M1080215}.

\bibitem{FigotinKuchment1996}
A.~Figotin and P.~Kuchment,
\emph{Band-gap structure of spectra of periodic dielectric and acoustic media. I. Scalar model},
SIAM J. Appl. Math. \textbf{56} (1996), 68--88.
\href{https://doi.org/10.1137/S0036139994263859}{doi:10.1137/S0036139994263859}.

\bibitem{FigotinKuchment1998}
A.~Figotin and P.~Kuchment,
\emph{Spectral properties of classical waves in high-contrast periodic media},
SIAM J. Appl. Math. \textbf{58} (1998), 683--702.
\href{https://doi.org/10.1137/S0036139996297249}{doi:10.1137/S0036139996297249}.

\bibitem{Friedlander2002}
L.~Friedlander,
\emph{On the density of states of periodic media in the large coupling limit},
Comm. Partial Differential Equations \textbf{27} (2002), 355--380.
\href{https://doi.org/10.1081/PDE-120002790}{doi:10.1081/PDE-120002790}.

\bibitem{GilbargTrudinger1983}
D.~Gilbarg and N.~S.~Trudinger,
\emph{Elliptic Partial Differential Equations of Second Order},
2nd ed., Grundlehren der Mathematischen Wissenschaften, vol.~224, Springer, Berlin, 1983.

\bibitem{KamotskiSmyshlyaev2019}
I.~V.~Kamotski and V.~P.~Smyshlyaev,
\emph{Two-scale homogenization for a general class of high contrast PDE systems with periodic coefficients},
Appl. Anal. \textbf{98} (2019), 64--90.
\href{https://doi.org/10.1080/00036811.2018.1441994}{doi:10.1080/00036811.2018.1441994}.

\bibitem{KreisbeckSchoenberger2022}
C.~Kreisbeck and H.~Sch\"onberger,
\emph{Quasiconvexity in the fractional calculus of variations: characterization of lower semicontinuity and relaxation},
Nonlinear Anal. \textbf{215} (2022), Paper No.~112625.
\href{https://doi.org/10.1016/j.na.2021.112625}{doi:10.1016/j.na.2021.112625}.

\bibitem{Kuchment2016}
P.~Kuchment,
\emph{An overview of periodic elliptic operators},
Bull. Amer. Math. Soc. (N.S.) \textbf{53} (2016), 343--414.
\href{https://doi.org/10.1090/bull/1528}{doi:10.1090/bull/1528}.

\bibitem{Kuratowski1966}
K.~Kuratowski,
\emph{Topology. Vol.~I},
new edition, revised and augmented, translated from the French by J.~Jaworowski,
Academic Press, New York--London; PWN, Warsaw, 1966.

\bibitem{LukkassenNguetsengWall2002}
D.~Lukkassen, G.~Nguetseng and P.~Wall,
\emph{Two-scale convergence},
Int. J. Pure Appl. Math. \textbf{2} (2002), no.~1, 35--86.

\bibitem{McLean2000}
W.~McLean,
\emph{Strongly Elliptic Systems and Boundary Integral Equations},
Cambridge University Press, Cambridge, 2000.

\bibitem{Nguetseng1989}
G.~Nguetseng,
\emph{A general convergence result for a functional related to the theory of homogenization},
SIAM J. Math. Anal. \textbf{20} (1989), 608--623.
\href{https://doi.org/10.1137/0520043}{doi:10.1137/0520043}.

\bibitem{PiatnitskiZhizhina2017}
A.~Piatnitski and E.~Zhizhina,
\emph{Periodic homogenization of non-local operators with a convolution type kernel},
SIAM J. Math. Anal. \textbf{49} (2017), 64--81.
\href{https://doi.org/10.1137/16M1072292}{doi:10.1137/16M1072292}.

\bibitem{PiatnitskiZhizhina2025}
A.~Piatnitski and E.~Zhizhina,
\emph{Homogenization of convolution type semigroups in high contrast media},
Anal. Math. Phys. \textbf{15} (2025), Paper No.~36.
\href{https://doi.org/10.1007/s13324-025-01034-0}{doi:10.1007/s13324-025-01034-0}.

\bibitem{ShiehSpector2015}
T.-T.~Shieh and D.~E.~Spector,
\emph{On a new class of fractional partial differential equations},
Adv. Calc. Var. \textbf{8} (2015), 321--336.
\href{https://doi.org/10.1515/acv-2014-0009}{doi:10.1515/acv-2014-0009}.

\bibitem{ShiehSpector2018}
T.-T.~Shieh and D.~E.~Spector,
\emph{On a new class of fractional partial differential equations II},
Adv. Calc. Var. \textbf{11} (2018), 289--307.
\href{https://doi.org/10.1515/acv-2016-0056}{doi:10.1515/acv-2016-0056}.

\bibitem{Silhavy2020}
M.~\v{S}ilhav\'y,
\emph{Fractional vector analysis based on invariance requirements (critique of coordinate approaches)},
Contin. Mech. Thermodyn. \textbf{32} (2020), 207--228.
\href{https://doi.org/10.1007/s00161-019-00797-9}{doi:10.1007/s00161-019-00797-9}.

\bibitem{Waurick2018}
M.~Waurick,
\emph{Nonlocal $H$-convergence},
Calc. Var. Partial Differential Equations \textbf{57} (2018), Paper No.~159.
\href{https://doi.org/10.1007/s00526-018-1436-5}{doi:10.1007/s00526-018-1436-5}.

\bibitem{Zhikov2000}
V.~V.~Zhikov,
\emph{On an extension of the method of two-scale convergence and its applications},
Sb. Math. \textbf{191} (2000), 973--1014.
\href{https://doi.org/10.1070/SM2000v191n07ABEH000491}{doi:10.1070/SM2000v191n07ABEH000491}.

\bibitem{Zhikov2005}
V.~V.~Zhikov,
\emph{On spectrum gaps of some divergent elliptic operators with periodic coefficients},
St. Petersburg Math. J. \textbf{16} (2005), no.~5, 773--790.
\href{https://doi.org/10.1090/S1061-0022-05-00878-2}{doi:10.1090/S1061-0022-05-00878-2}.

\end{thebibliography}
\end{document}